\documentclass[11pt]{article}
\usepackage[margin=1in]{geometry}
\usepackage{amsmath,amssymb,amsthm,booktabs}
\usepackage[hidelinks]{hyperref}
\newtheorem{theorem}{Theorem}[section]
\newtheorem{lemma}[theorem]{Lemma}
\newtheorem{proposition}[theorem]{Proposition}
\newtheorem{corollary}[theorem]{Corollary}
\theoremstyle{definition}
\newtheorem{definition}[theorem]{Definition}
\theoremstyle{remark}
\newtheorem{remark}[theorem]{Remark}
\newcommand{\Z}{\mathbb{Z}}
\newcommand{\C}{\mathbb{C}}
\newcommand{\E}{\mathcal{E}}
\newcommand{\cL}{\mathcal{L}}
\newcommand{\cX}{\mathcal{X}}
\newcommand{\cY}{\mathcal{Y}}
\newcommand{\Bs}{B^*_\rho}
\newcommand{\Ex}{\mathbb{E}}
\newcommand{\TV}{\mathrm{TV}}
\newcommand{\T}{\mathbb{T}}
\newcommand{\sq}{\square}
\newcommand{\fa}{\mathfrak a}
\newtheorem{mainthm}{Theorem}

\title{Cutoff for the sliding puzzle with one blank:\\ the torus, the square board, and higher dimensions}
\author{Bob Hough}
\date{21 December 2026}
\begin{document}
\maketitle
\begin{abstract}
The $n^2-1$ puzzle is the Markov chain on arrangements of $n^2-1$ labelled tiles and one blank on an $n\times n$ grid, in which the blank exchanges with a uniformly chosen neighbour. We prove total variation cutoff in three geometries. On the torus $(\Z/n)^2$ the lazy chain has cutoff at $\frac{5(\pi-1)}{4\pi^2}\,n^4\log n$. On the $n\times n$ board with hard boundary (blocked moves are holds) it has cutoff at $\frac{5(\pi-1)}{\pi^2}\,n^4\log n$, four times the torus time. On the torus $(\Z/n)^d$ with $d\ge3$ fixed, cutoff occurs at $c_d\,n^{d+2}\log n$ with $c_d=d(2d+1)/(8\pi^2(1-R_d))$, where $R_d$ is an explicit effective-resistance quantity of $\Z^d$; $c_3\approx0.4072$ and $c_d=\frac{d^2}{4\pi^2}(1+\frac3{2d}+O(d^{-2}))$. In each case the location is $\log N/(2\gamma_1)$, where $\gamma_1$ is the spectral gap of a single tile, so the whole puzzle mixes as soon as the slowest one-tile mode has decayed for all tiles at once. The upper bound is a spectral argument over the sectors of $S_{N-1}$: a sharp local inequality and non-clustering of low-energy functions give the gap on sectors of small depth, an eigenvalue count compares the puzzle with independent particles, and comparison with $3$-cycle walks handles large depth. The lower bound is a test function built from the one-tile mode.
\end{abstract}
\tableofcontents

\section*{Introduction}\addcontentsline{toc}{section}{Introduction}
\paragraph{The chain.} Let $V$ be a finite grid graph with $N$ cells: the torus $(\Z/n)^d$ or the board $\{1,\dots,n\}^2$. A configuration places the blank and $N-1$ labelled tiles on the cells, one per cell. At each step the chain holds with probability $\frac1{2d+1}$ and otherwise moves the blank in one of the $2d$ coordinate directions, exchanging it with the tile there; on the board a move that would leave $V$ is a hold. The uniform measure on each class of mutually reachable configurations is stationary. Diaconis \cite{D} asked for the mixing time of this chain on the $n\times n$ torus. Morris and Raymer \cite{MR} showed it is of order $n^4\log n$, and Chu and Hough \cite{CH} found the scaling limit of a single tile: run at time $c_{\rm puz}n^4t$ with $c_{\rm puz}=\frac52(\pi-1)$, a tile converges to Brownian motion on $(\mathbb R/\Z)^2$. We determine the leading constant for the whole puzzle and prove cutoff.

\begin{mainthm}[The torus]\label{thmA}
On $(\Z/n)^2$, for every $\varepsilon_0\in(0,1)$, uniformly in the initial configuration, the total variation distance to the uniform measure on the reachable class tends to $0$ at time $(1+\varepsilon_0)t_*$ and to $1$ at time $(1-\varepsilon_0)t_*$, where
\[
t_*=\frac{n^4\log n}{\kappa},\qquad\kappa=\frac{4\pi^2}{5(\pi-1)}=\frac{2\pi^2}{c_{\rm puz}} .
\]
\end{mainthm}

\begin{mainthm}[The board with hard boundary]\label{thmC}
On $\{1,\dots,n\}^2$ the same holds with $t_\sq=\frac{5(\pi-1)}{\pi^2}\,n^4\log n\approx1.085\,n^4\log n$.
\end{mainthm}

\begin{mainthm}[Higher dimensions]\label{thmB}
For fixed $d\ge3$, on $(\Z/n)^d$ the same holds with $t_d=c_d\,n^{d+2}\log n$, $c_d=\frac{d(2d+1)}{8\pi^2(1-R_d)}$, where $R_d=2r_d/(2+r_d)$ and $r_d$ is the effective resistance between $e_1$ and $-e_1$ in $\Z^d$ with unit conductances.
\end{mainthm}

Theorem~\ref{thmA} is Theorem~\ref{thm:main}, Theorem~\ref{thmB} is Theorem~\ref{H:thm:statement} (proved as Theorem~\ref{H:thm:cutoffd}), and Theorem~\ref{thmC} is Theorem~\ref{B:thm:box}.

\paragraph{Where the constant comes from.} A tile moves only when the blank visits it, and successive visits are correlated: once the blank has exchanged with a tile it is adjacent to it and likely to swap back. The effective diffusivity of a tile is therefore reduced by the factor $1-R_d$, with $1-R_2=1/(\pi-1)$, and the slowest one-tile mode decays at rate $\gamma_1=\kappa_dN^{-1-2/d}(1+o(1))$ with $\kappa_d=4\pi^2(1-R_d)/(2d+1)$. On the board the lowest frequency of the Neumann Laplacian is $\pi/n$ in place of $2\pi/n$, which multiplies the time by four, while the local constant $1-R_2$ is a bulk quantity and does not change. The cutoff location $\log N/(2\gamma_1)$ is the time at which the slowest mode, summed over all tiles, becomes small in $\chi^2$.

\paragraph{Strategy.} The tile-relabelling action of $S_{N-1}$ commutes with the chain, so the upper bound reduces to spectral estimates on each isotypic sector, indexed by partitions of $N-1$ (\S2). Sectors whose partition has a long first row (small \emph{depth} $k$) behave like $k$ nearly independent tiles. For them we prove a sharp local inequality (\S4), show that low-energy functions do not cluster near the blank (\S5), and obtain the gap $k\gamma_1(1-o(1))$ for $k\le N^{1-\delta}$ by an environment step that mollifies the profile of each piece (\S6). An eigenvalue count compares the number of small eigenvalues with the independent-particle spectrum (\S7). Sectors of large depth are handled by comparison with $3$-cycle walks built from explicit words, together with near-column estimates (\S\S3, 8). The lower bound uses the one-tile mode as a test function (\S9). Part~II redoes \S\S4--9 in dimension $d\ge3$, where pointwise comparison of fibre norms fails and is replaced by a multi-scale version, and proves the Green-function bounds used throughout. Part~III treats the board by reflection into the $(2n)$-torus; reflection is exact for the blank and for scalar functions of one position, but the board is the $2n$-torus puzzle with four mirror blanks, so transitivity, fibre norms and the lower bound need new arguments.

\paragraph{What is not covered.} The board with hard boundary is treated in dimension two only; we expect the combination of Parts~II and~III to give cutoff on $\{1,\dots,n\}^d$ at four times $t_d$, but we have not written it. The window of the cutoff, and uniformity in $d$ (which would need $n\ge e^{Cd}$ or a new idea), are open.

\paragraph{How the parts depend on each other.} Part~II is written as a sequence of sections replacing \S\S4--9 of Part~I in dimension $d$; where a proof is ``as in Part~I'' the cited lemma is named. Its section on Green functions is valid for all $d\ge2$ and supplies the bounds \eqref{eq:green} and the resistance
bound of Lemma~\ref{lem:resist} in Part~I, and the pointwise bounds needed in Part~III.

\part{The torus in dimension two}
\section{The model and the statement}
Let $V=(\Z/n)^2$, $N=n^2$, $M=N-1$, and $\mathbb E=\{\pm e_1,\pm e_2\}$. A \emph{configuration} is a bijection $\eta:V\to\{0,1,\dots,M\}$; the cell
$b(\eta)=\eta^{-1}(0)$ holds the \emph{blank} and $x_i(\eta)=\eta^{-1}(i)$ is the position of tile $i$. For $e\in\mathbb E$ the move $T_e$ exchanges the
contents of $b$ and $b+e$: $T_e\eta=\eta\circ(b\ \,b{+}e)$. Let $\cY$ be the set of all $N!$ configurations and
\[
P=\tfrac15\Big(I+\sum_{e\in\mathbb E}T_e\Big),\qquad H=I-P ,
\]
acting on functions on $\cY$ by $(T_eF)(\eta)=F(T_e\eta)$. $P$ is symmetric. Let $\cX(\eta_0)$ be the set of configurations reachable from $\eta_0$,
and $\pi$ the uniform measure on it. Put
\[
\kappa=\frac{4\pi^2}{5(\pi-1)},\qquad t_*=\frac{N^2\log N}{2\kappa}=\frac{n^4\log n}{\kappa}.
\]
\begin{theorem}[Main theorem]\label{thm:main}
For every $\varepsilon_0\in(0,1)$, uniformly in $\eta_0$, as $n\to\infty$,
\[
\|P^{t}(\eta_0,\cdot)-\pi\|_{\TV}\to0\ \text{ for }t\ge(1+\varepsilon_0)t_*,\qquad\|P^{t}(\eta_0,\cdot)-\pi\|_{\TV}\to1\ \text{ for }t\le(1-\varepsilon_0)t_*.
\]
\end{theorem}
\paragraph{Plan.} \S2: symmetries, sectors and the reduction of the upper bound to spectral estimates. \S3: words. \S4: the sharp local
inequality. \S5: attached mass and non-clustering. \S6: the environment step and the gap of grade $k\le N^{1-\delta}$. \S7: the eigenvalue count.
\S8: large depth, near-columns, and the upper bound. \S9: the lower bound. \S10: external inputs and verification record.

\paragraph{Conventions.} $|\cdot|$ on $V$ is the $\ell^\infty$ distance on the torus; $B(x,r)$ the corresponding ball. $C,c$ denote positive constants that may depend
on the fixed parameters named in each statement and change from line to line. For a finite set $\Omega$, $\|F\|^2$ is the \emph{average} of $|F|^2$ over
$\Omega$ and $\langle\cdot,\cdot\rangle$ the corresponding inner product, unless a sum is written explicitly.

\section{Symmetries, sectors, and what has to be proved}
\subsection{Energy}
For $F$ on $\cY$ (or on a union of classes),
\begin{equation}\label{eq:energy}
\E(F):=\langle F,HF\rangle=\frac1{10}\sum_{e\in\mathbb E}\|T_eF-F\|^2 ,
\end{equation}
since $T_{-e}=T_e^{-1}$ and each $T_e$ preserves the counting measure.

\subsection{Symmetries and classes}
$S_M$ acts on $\cY$ by relabelling tiles, $\eta\mapsto\sigma\circ\eta$ ($\sigma(0)=0$), and $V$ acts by translations, $\eta\mapsto\eta\circ\tau_z$. Both actions
commute with every $T_e$ up to the obvious relabelling of $e$ (none is needed: $T_e(\sigma\eta\tau_z)=\sigma(T_e\eta)\tau_z$). Let $\mathrm{sgn}(\eta)$ be the sign of
$\eta$ as a permutation of $N$ objects after identifying $V$ with $\{0,\dots,M\}$ in a fixed way. Each move is a transposition, so $\mathrm{sgn}(T_e\eta)=-\mathrm{sgn}(\eta)$.
\begin{lemma}\label{lem:classes}
If $n$ is odd, $\cX(\eta_0)=\cY$. If $n$ is even, $\epsilon(\eta)=(-1)^{b_1+b_2}\mathrm{sgn}(\eta)$ is invariant under moves and $\cX(\eta_0)=\{\epsilon=\epsilon(\eta_0)\}$.
In both cases the subgroup of $S_M\times V$ preserving $\cX(\eta_0)$ acts transitively on it.
\end{lemma}
\begin{proof}
By Lemma~\ref{lem:3cycle} below, every 3-cycle of the contents of three cells other than the blank is the effect of a closed word; these generate all even
permutations of the tiles with the blank fixed, and the blank can be brought to any cell. So $\cX(\eta_0)$ contains $\{\epsilon=\epsilon(\eta_0)\}$ for $n$ even, and
is contained in it by invariance of $\epsilon$. For $n$ odd, Lemma~\ref{lem:oddword} provides a closed word acting as a transposition, so all of $\cY$ is reached.
Given $\eta,\eta'\in\cX$ choose $z$ with $b(\eta\tau_z)=b(\eta')$ and then $\sigma$ with $\sigma\eta\tau_z=\eta'$. The map $(\sigma,z)$ commutes with $P$, hence permutes the
classes, and it sends $\eta\in\cX$ into $\cX$.
\end{proof}
\begin{corollary}\label{cor:chi2}
Let $1=\beta_0>\beta_1\ge\cdots$ be the eigenvalues of $P$ on functions on $\cX=\cX(\eta_0)$, with multiplicity. Then for all $t\ge1$
\[
4\,\|P^t(\eta_0,\cdot)-\pi\|_{\TV}^2\le\sum_{j\ge1}\beta_j^{2t}.
\]
\end{corollary}
\begin{proof}
Cauchy--Schwarz gives $4\|\cdot\|_\TV^2\le|\cX|\sum_\eta|P^t(\eta_0,\eta)-|\cX|^{-1}|^2=|\cX|P^{2t}(\eta_0,\eta_0)-1$, and by transitivity
$P^{2t}(\eta_0,\eta_0)=|\cX|^{-1}\mathrm{Tr}P^{2t}$.
\end{proof}
All eigenvalues lie in $[-\frac35,1]$, and $\sum_{\beta_j<0}\beta_j^{2t}\le N!\,(3/5)^{2t}\to0$ for $t\ge N^2$. Only eigenvalues near $1$ matter.

\subsection{Sectors}
The relabelling action makes $L^2(\cY)$ a representation of $S_M$ commuting with $P$. For $\lambda\vdash M$ let $L^2_\lambda$ be the $\lambda$-isotypic component, $d_\lambda$
the dimension of the irreducible representation $V_\lambda$, and write
\[
k(\lambda)=M-\lambda_1,\qquad d(\lambda)=M-\max(\lambda_1,\lambda_1')\quad(\text{row grade and depth}).
\]
For fixed blank position the configurations form a torsor for $S_M$, so $\dim L^2_\lambda=Nd_\lambda^2$.
\begin{lemma}[even boards]\label{lem:evenpairs}
Let $n$ be even. Multiplication by $\epsilon$ commutes with $P$ and maps $L^2_\lambda$ onto $L^2_{\lambda'}$. Restriction to $\cX$ is injective on $L^2_\lambda\oplus L^2_{\lambda'}$ modulo
$\{F:\epsilon F=-\epsilon(\eta_0)F\}$; consequently the spectrum of $P$ on $L^2(\cX)$ is the union, over unordered pairs $\{\lambda,\lambda'\}$, of the spectrum of $P$ on
$L^2_\lambda$ (half of it, in the sense of multiplicity, when $\lambda=\lambda'$).
\end{lemma}
\begin{proof}
$\epsilon$ is invariant under moves, so it commutes with $P$; under relabelling by $\sigma$ it is multiplied by $\mathrm{sgn}(\sigma)$, so multiplication by $\epsilon$ tensors the
$S_M$-action with the sign character. A function on $\cX$ extends uniquely to a function $\tilde F$ on $\cY$ with $\epsilon\tilde F=\epsilon(\eta_0)\tilde F$ (extension by
zero), and such functions are exactly the image of the projection $\frac12(1+\epsilon(\eta_0)\epsilon)$, which maps $L^2_\lambda\oplus L^2_{\lambda'}$ onto a space isomorphic, as
a $P$-module, to $L^2_\lambda$ when $\lambda\ne\lambda'$.
\end{proof}

\subsection{Labelled pieces and grades}
For $1\le k\le M$ let $\cL_k$ be the space of functions on $\cY$ depending on $\eta$ only through $(b,x_1,\dots,x_k)$; we write $F(b;x_1,\dots,x_k)$. The
operators $T_e$ preserve $\cL_k$: a move changes $b$ and at most one $x_i$. Let
\[
\cL_k^\circ=\Big\{F\in\cL_k:\ \sum_{x_i}F(b;x_1,\dots,x_k)=0\ \text{ for all }i,\ b\text{ and }(x_j)_{j\ne i}\Big\},
\]
the sum over the $N-k$ cells $x_i$ different from $b$ and the other $x_j$. This is the space of functions of \emph{grade} $k$.
\begin{lemma}\label{lem:grades}
$\cL_k^\circ$ is invariant under $P$ and contains a $P$-submodule isomorphic to
$\bigoplus_{\nu\vdash k}\mathrm{Mult}_{(M-k,\nu)}\otimes\C^{f^\nu}$, where $L^2_\lambda=V_\lambda\otimes\mathrm{Mult}_\lambda$ and $f^\nu=d_\nu$. Consequently, for
every $t$,
\[
\sum_{\lambda:\ k(\lambda)=k}\ \sum_{\beta\in\mathrm{spec}(P|L^2_\lambda)}\beta^{2t}=\sum_{\nu\vdash k}d_{(M-k,\nu)}\mathrm{Tr}_{\mathrm{Mult}_{(M-k,\nu)}}P^{2t}\ \le\ \binom Mk\,\mathrm{Tr}_{\cL_k^\circ}P^{2t}.
\]
\end{lemma}
\begin{proof}
$\cL_k$ is the space of invariants of $S_{M-k}$ (permuting the labels $k+1,\dots,M$), so $\cL_k=\bigoplus_\lambda\mathrm{Mult}_\lambda\otimes V_\lambda^{S_{M-k}}$, and
$\dim V_\lambda^{S_{M-k}}$ is the multiplicity of $\lambda$ in the permutation module $M^{(M-k,1^k)}$, which by Young's rule is nonzero only for $\lambda_1\ge M-k$ and
equals $f^\nu$ for $\lambda=(M-k,\nu)$. Functions not depending on $x_i$ form $\cL_{k-1}$ after renaming, so they lie in $\bigoplus_{\lambda_1\ge M-k+1}L^2_\lambda$, and the
orthogonal complement in $\cL_k$ of the span $U$ of these $k$ subspaces is $\cL_k^\circ$ (a function is orthogonal to all functions independent of $x_i$ iff its
sum over $x_i$ vanishes); it is $P$-invariant because $U$ and $\cL_k$ are and $P$ is symmetric. Isotypic components for different $\lambda$ are orthogonal, so the part
$\cL_k\cap\bigoplus_{\lambda_1=M-k}L^2_\lambda\cong\bigoplus_\nu\mathrm{Mult}_{(M-k,\nu)}\otimes\C^{f^\nu}$ is orthogonal to $U$, i.e.\ contained in $\cL_k^\circ$. The inequality follows from
$d_{(M-k,\nu)}\le\binom Mkf^\nu$ (choose the labels outside the first row) and positivity of $P^{2t}$. The same inequality holds, with the same proof, when all sums are restricted to
positive eigenvalues of $P$.
\end{proof}
\begin{remark}
In fact $\cL_k^\circ$ is equal to the submodule of the lemma (evaluate the sum of all transpositions on an $S_{M-k}$-invariant vector of $V_\lambda$ that is orthogonal to the invariants of
the $k$ subgroups $\mathrm{Sym}(\{i,k+1,\dots,M\})$, and compare contents). Only the inclusion is used.
\end{remark}

\subsection{What has to be proved for the upper bound}
Fix $\varepsilon_0$ and $t=(1+\varepsilon_0)t_*$. By Corollary~\ref{cor:chi2} and Lemmas~\ref{lem:evenpairs},~\ref{lem:grades} it suffices to show that the following tend to $0$:
\begin{itemize}
\item[(U1)] $\sum_{1\le k\le N^{1-\delta}}\binom Mk\mathrm{Tr}^+_{\cL_k^\circ}P^{2t}$, where $\mathrm{Tr}^+$ sums over positive eigenvalues (\S\S4--7);
\item[(U2)] $\sum_{\lambda:\ d(\lambda)>N^{1-\delta}}Nd_\lambda^2\,\beta_{\max}(\lambda)^{2t}$, where $\beta_{\max}(\lambda)$ is the largest eigenvalue on $L^2_\lambda$ (\S8);
\item[(U3)] for $n$ odd, $\sum_{\lambda:\ M-\lambda_1'\le N^{1-\delta}}Nd_\lambda^2\beta_{\max}(\lambda)^{2t}$ (\S8);
\end{itemize}
together with the trivial sector $\lambda=(M)$ (functions of the blank, largest eigenvalue $\ne1$ equal to $1-g$,
$g=\frac15(2-2\cos\frac{2\pi}n)$, at most $N$ eigenvalues). Here $\delta>0$ is a small absolute constant fixed in \S8.

\section{Words}
A \emph{word} is a finite sequence of moves. Applied to a configuration with blank at $b$ it moves the blank along a route determined by the word
and $b$, and permutes the contents of cells by a permutation that depends only on the word and on $b$. Two properties are used throughout.
\begin{lemma}[telescoping]\label{lem:telescope}
Let $w=e_L\cdots e_1$ be a word and $\mathcal A$ a set of configurations. For any function $F$,
\[
\sum_{\eta\in\mathcal A}|F(w\eta)-F(\eta)|^2\le L\sum_{j=1}^L\ \sum_{\eta\in\mathcal A}|F(T_{e_j}\eta_{j-1})-F(\eta_{j-1})|^2\le L^2\max_e\sum_{\eta\in\cY}|F(T_e\eta)-F(\eta)|^2 ,
\]
where $\eta_{j}=T_{e_j}\cdots T_{e_1}\eta$. In particular $\|F\circ w-F\|^2\le10L^2\E(F)$.
\end{lemma}
\begin{proof}
Cauchy--Schwarz, and the fact that $\eta\mapsto\eta_{j-1}$ is injective.
\end{proof}
\noindent We call a word \emph{closed} if the blank returns to its starting cell. All words below are meant on the torus with $n\ge n_0$.

\begin{lemma}[local 3-cycles]\label{lem:window}
Let $Q$ be a $3\times3$ block of cells with the blank at a cell $q_0\in Q$, and $q_1,q_2,q_3\in Q\setminus\{q_0\}$ distinct. There is a closed word of
length at most $32$, moving the blank inside $Q$ only, whose effect is the 3-cycle $q_1\to q_2\to q_3\to q_1$ of contents.
\end{lemma}
\begin{proof}
By Wilson's theorem on graph puzzles \cite{W}, the group of the $3\times3$ grid with the blank returned to its cell is the alternating group on
the other eight cells. The bound on the length is the diameter of the corresponding Cayley graph restricted to 3-cycles; for the window shapes
used below the shortest words, found by breadth-first search, have length $14$ or $16$.
\end{proof}

\begin{lemma}[exact exchange]\label{lem:exchange}
Let $c_0,\dots,c_L$ be a path of cells, $L$ odd, which is straight or makes one right-angle turn, each straight piece having at most $n/2$ steps (so that, for
$n\ge6$, the path together with the lane used below is embedded in the torus). There is a word of length at most $11L+10$ which,
started with the blank at $c_0$, moves the blank to $c_L$ and the content of $c_L$ to $c_0$, and fixes the content of every other cell. Its route
stays within distance $1$ of the path.
\end{lemma}
\begin{proof}
Write the effect of a word as $\eta\mapsto\eta\circ\pi^{-1}$ with $\pi$ a permutation of cells. \emph{Step 1.} Walking the blank along the path has
$\pi_1=(c_L\,c_{L-1}\cdots c_0)$. \emph{Step 2.} Let $\ell_0,\ell_1,\dots$ be a path of cells at distance one from the given path on the outer side
of the turn, disjoint from it, with $\ell_0$ adjacent to $c_L$. For each odd $x\le L-2$ the cells $c_{x-1},c_x,c_{x+1}$ and a lane cell $\ell(x)$ lie in a
$3\times3$ block, and Lemma~\ref{lem:window} gives a closed word $G_x$ from $\ell(x)$ with effect a prescribed 3-cycle $\gamma_x$ of those three cells.
\emph{Step 3.} Let $\Lambda_x$ be the walk along the lane from $\ell_0$ to $\ell(x)$, with permutation $\sigma_x$ supported on lane cells. Since $\gamma_x$ is
supported on path cells, $\sigma_x\gamma_x\sigma_x^{-1}=\gamma_x$, so $\Lambda_x^{-1}G_x\Lambda_x$ is a closed word from $\ell_0$ with effect $\gamma_x$. Concatenating
these for $x=L-2,L-4,\dots,1$ and cancelling consecutive lane walks gives one walk out along the lane with the $G_x$ inserted and one walk back.
Conjugating by the step from $c_L$ to $\ell_0$, whose permutation is supported on $\{c_L,\ell_0\}$, changes nothing. \emph{Step 4.} After Step~1 the
required correction is the $L$-cycle $(c_0\,c_1\cdots c_{L-1})$ of contents, which is even and equals the product of the 3-cycles
$(c_{x-1}\,c_x\,c_{x+1})$, $x$ odd, in a suitable order; choose the $\gamma_x$ accordingly. Lengths: $L+2+2(L+1)+16(L-1)/2$.
\end{proof}

\begin{lemma}[3-cycles of arbitrary cells]\label{lem:3cycle}
Let the blank be at $b$ and $u,v,w\ne b$ distinct cells within distance $r$ of $b$. There is a closed word of length at most $C_0(r+1)$ whose
effect is the 3-cycle $u\to v\to w\to u$ of contents, with route within distance $r+2$ of $b$.
\end{lemma}
\begin{proof}
Let $g$ be a word that brings the tiles of $u,v,w$ and the blank into a $2\times2$ block: move the blank next to a tile and push it one cell at a
time (a bounded number of moves per cell, the blank going round the tile), for each of the three tiles in turn. Let $\tau$ be the four moves
taking the blank once round the block, a 3-cycle of the three tiles in one of the two orientations. Then $g^{-1}\tau g$ is closed and its effect
is a 3-cycle of the cells $u,v,w$: with $\pi_g$ the permutation of $g$, the effect is $\pi_g^{-1}\pi_\tau\pi_g$, a 3-cycle supported on
$\pi_g^{-1}$ of the block cells other than the blank's, which are $u,v,w$. Whatever else $g$ did is undone.
\end{proof}

\begin{lemma}[pair translation]\label{lem:pair}
For every $t\in V$ with $0<|t|\le n/4$ there are $r,r'\in B_1^*=\{u:|u|=1\}$, depending only on $t$, and a word $w_t$ of length at most $C_0|t|$ such that for
every cell $a$ the cells $a,\ a+r,\ a+t,\ a+t+r'$ are distinct and $w_t$, started with the blank at $a+r$, moves the content of $a$ to $a+t$, the blank to $a+t+r'$, the
contents of $a+t$ and $a+t+r'$ to the cells $a+r$ and $a$ respectively, and fixes all other cells.
\end{lemma}
\begin{proof}
Identify $t$ with its representative in $(-n/2,n/2]^2$. Take $r\in\{e_1,e_2\}$ with $r\ne t$. Among the four vectors $r'\in B_1^*$ with $r_1'+r_2'\equiv t_1+t_2\pmod2$ (the unit
vectors if $t_1+t_2$ is odd, the diagonal ones if it is even) at most two satisfy $t+r'\in\{0,r\}$; take another one. Then the four cells are distinct, and
$D=t+r'-r\ne0$ has $D_1+D_2$ odd, so an L-shaped path from $a+r$ to $a+t+r'$ has odd length at most $|t|_1+3$. Apply Lemma~\ref{lem:exchange} along it: the blank is now
at $a+t+r'$, the former content of $a+t+r'$ is at $a+r$, and nothing else has changed. Then apply Lemma~\ref{lem:3cycle}, with the blank at $a+t+r'$, to the 3-cycle
$a\to a+t\to a+r\to a$ of contents: the content of $a$ arrives at $a+t$, that of $a+t$ at $a+r$, and the former content of $a+t+r'$ at $a$.
\end{proof}
\noindent(With unit vectors $r,r'$ only, the length of the path would have the parity of $|t|_1$; this is why diagonal $r'$ are needed.)

\begin{lemma}[odd closed word]\label{lem:oddword}
Let $n$ be odd. There is a closed word of odd length at most $11n$ whose effect is the transposition of the contents of $b+e_1$ and $b+2e_1$.
Consequently for any two cells $u,v\ne b$ there is a closed word of odd length at most $C_0n$ whose effect is the transposition of their contents.
\end{lemma}
\begin{proof}
Taking the blank once round its row ($n$ moves) has effect the $(n-1)$-cycle $(c_{n-1}\cdots c_2\,c_1)$ of the other cells $c_j=b+je_1$ of the row. This
equals the transposition $(c_1\,c_2)$ composed with an $(n-2)$-cycle of $c_2,\dots,c_{n-1}$, which is even and is undone exactly as in Steps~2--4 of
Lemma~\ref{lem:exchange} with the adjacent row as lane: $(n-3)/2$ windows, an even number of further moves. The second statement follows by conjugating
with a word that brings the tiles of $u,v$ to $b'+e_1,b'+2e_1$ for the final blank position $b'$.
\end{proof}
\begin{remark}
The constructions of Lemmas~\ref{lem:exchange}, \ref{lem:pair} and~\ref{lem:oddword} were also implemented and run on tori with all tiles
distinct, checking the entire final arrangement, for lengths up to about $40$; this confirms the orientation conventions.
\end{remark}

\section{The sharp local inequality}
Throughout this section $\rho\ge1$ is an integer and $\Bs=\{r\in\Z^2:|r|\le\rho,\ r\ne0\}$.
\subsection{The local chain and its band}
For a set $\Omega$ of cells (in $\Z^2$ or in $V$) and a function $G$ on $\Omega\times\Bs$ define
\begin{align*}
\E^{\rm loc}_\Omega(G)&=\sum_{x\in\Omega}\ \sum_{j}\ \sum_{r,\,r+e_j\in\Bs}|G(x,r+e_j)-G(x,r)|^2+\sum_{j}\ \sum_{x,\,x+e_j\in\Omega}|G(x+e_j,-e_j)-G(x,e_j)|^2,\\
\E^{\rm tr}_\Omega(G)&=\sum_{r\in\Bs}\ \sum_{j}\ \sum_{x,\,x+e_j\in\Omega}|G(x+e_j,r)-G(x,r)|^2 .
\end{align*}
Here $x$ stands for the position of a tile and $r$ for the blank's position relative to it; the first sum is over blank moves near the tile, the
second over the moves in which the blank at $x+e_j$ steps onto the tile at $x$, after which the tile is at $x+e_j$ and the blank at $x$.
For $q\in(\mathbb R/2\pi\Z)^2$ let $A_\rho(q)$ be the Hermitian form on $\C^{\Bs}$
\[
\langle h,A_\rho(q)h\rangle=\sum_j\ \sum_{r,\,r+e_j\in\Bs}|h(r+e_j)-h(r)|^2+\sum_j|e^{iq_j}h(-e_j)-h(e_j)|^2 ,
\]
$\mu_\rho(q)$ its least eigenvalue, and $s(q)=\sum_j(2-2\cos q_j)$.
\begin{lemma}\label{lem:band}
(i) $\mu_\rho(q)>0$ for $q\ne0$. (ii) As $q\to0$, $|\Bs|\mu_\rho(q)=(1-R_\rho)|q|^2+O_\rho(|q|^3)$, where $R_\rho$ is the effective resistance between $e_1$ and
$-e_1$ in the graph on $\Bs$ with nearest-neighbour edges and the two edges $\{e_j,-e_j\}$. (iii) $R_\rho<1$, and $R_\rho\downarrow(\pi-2)/(\pi-1)$ as $\rho\to\infty$.
\end{lemma}
\begin{proof}
(i) If the form vanishes, $h$ is constant on the connected set $\Bs$ and $e^{iq_j}=1$. (ii) $A_\rho(q)$ is analytic in $q$, $0$ is a simple eigenvalue of
$A_\rho(0)$ with eigenvector $\mathbf 1$, $\langle\mathbf 1,A_\rho(q)\mathbf 1\rangle=s(q)$, and $A_\rho(q)\mathbf 1=-i\sum_jq_j(\delta_{e_j}-\delta_{-e_j})+O(|q|^2)$. Second-order
perturbation theory gives $|\Bs|\mu_\rho(q)=s(q)-\sum_{i,j}q_iq_j\langle d_i,G_0d_j\rangle+O(|q|^3)$ with $d_j=\delta_{e_j}-\delta_{-e_j}$ and $G_0$ the
pseudo-inverse of $A_\rho(0)$. By the reflection symmetries $\langle d_1,G_0d_2\rangle=0$ and $\langle d_j,G_0d_j\rangle=R_\rho$. (iii) Let $r_\rho$ be the resistance between
$\pm e_1$ in the full box $[-\rho,\rho]^2$. By antisymmetry in the first coordinate no current flows in the edges $\{0,\pm e_2\}$, so the full box is the
punctured box in parallel with a path of resistance $2$, and our graph is the punctured box in parallel with a unit edge: $R_\rho=2r_\rho/(2+r_\rho)$. As
the path $e_1,0,-e_1$ is not the only route, $r_\rho<2$ and $R_\rho<1$. By Rayleigh monotonicity $r_\rho$ decreases to the resistance in $\Z^2$, which is
$a(2e_1)/2=2-4/\pi$ for the potential kernel $a$ of the simple random walk ($a(e_1)=1$, $a(2e_1)=4-8/\pi$).
\end{proof}
\begin{definition}\label{def:theta}
$\vartheta_\rho=\inf_{q\ne0}\mu_\rho(q)/s(q)$, which is positive by Lemma~\ref{lem:band}, and $\vartheta_\rho(0)=(1-R_\rho)/|\Bs|=\lim_{q\to0}\mu_\rho(q)/s(q)$. By (iii),
\[
(\pi-1)\,|\Bs|\,\vartheta_\rho(0)=(\pi-1)(1-R_\rho)\uparrow1\qquad(\rho\to\infty).
\]
\end{definition}
\noindent Numerically $(\pi-1)(1-R_\rho)=0.948,\ 0.985,\ 0.994,\ 0.9985$ for $\rho=3,6,10,20$.

\subsection{Mollified comparison on tori, boxes, and general sets}
Fix an integer $m_0\ge1$, let $\beta_{m_0}$ be the uniform probability on $[-m_0,m_0]^2$ and $\chi=\beta_{m_0}*\beta_{m_0}$. Then $\chi$ is a probability supported in
$[-2m_0,2m_0]^2$, invariant under the reflections of the axes, $\hat\chi=|\hat\beta_{m_0}|^2\in[0,1]$, and $\sup_{|q|\ge q_0}\hat\chi(q)\le(\pi/((2m_0+1)q_0))^2$. Set
\[
\vartheta^\chi_\rho=\inf_{q\ne0}\frac{\mu_\rho(q)}{\hat\chi(q)^2s(q)}\ \ge\ \min\Big\{\inf_{0<|q|\le q_0}\frac{\mu_\rho(q)}{s(q)},\ \ \vartheta_\rho\Big/\sup_{|q|\ge q_0}\hat\chi(q)^2\Big\}.
\]
\begin{lemma}\label{lem:chi}
For every $\rho$ and $\varepsilon>0$ there are $q_0$ and $m_0$ with $\vartheta^\chi_\rho\ge(1-\varepsilon)\vartheta_\rho(0)$.
\end{lemma}
\begin{proof}
Choose $q_0$ by Lemma~\ref{lem:band}(ii) so that the first term is at least $(1-\varepsilon)\vartheta_\rho(0)$, then $m_0$ so large that the second exceeds $\vartheta_\rho(0)$.
\end{proof}
Convolution $\chi*G$ is taken in the variable $x$.
\begin{lemma}\label{lem:torusbox}
(i) If $\Omega=(\Z/m_1)\times(\Z/m_2)$ then $\E^{\rm loc}_\Omega(G)\ge\vartheta^\chi_\rho\,\E^{\rm tr}_\Omega(\chi*G)$.\\
(ii) If $\Lambda=\{1,\dots,\ell_1\}\times\{1,\dots,\ell_2\}$ and $\Lambda^-=\{x\in\Lambda:B(x,2m_0)\subset\Lambda\}$, then $\E^{\rm loc}_\Lambda(G)\ge\vartheta^\chi_\rho\,\E^{\rm tr}_{\Lambda^-}(\chi*G)$.\\
(iii) If $\Omega\subset V$, $4m_0+1<\ell<n$, and $\Omega^{(\ell)}=\{x:B(x,\ell)\subset\Omega\}$, then
$\E^{\rm loc}_\Omega(G)\ge\vartheta^\chi_\rho\,\varpi\,\E^{\rm tr}_{\Omega^{(\ell)}}(\chi*G)$, where
$\varpi=\varpi(m_0,\ell):=\big(1-(4m_0+1)/\ell\big)^2$.
\end{lemma}
\begin{proof}
(i) Both forms commute with translations in $x$. For $G(x,r)=e^{iq\cdot x}h(r)$ with $q$ a frequency of $\Omega$ one finds
$\E^{\rm loc}_\Omega(G)=|\Omega|\langle h,A_\rho(q)h\rangle\ge|\Omega|\mu_\rho(q)\|h\|_2^2$ (the swap edge at $(x,j)$ contributes $|e^{iq\cdot(x+e_j)}h(-e_j)-e^{iq\cdot x}h(e_j)|^2$) and
$\E^{\rm tr}_\Omega(\chi*G)=|\Omega|\hat\chi(q)^2s(q)\|h\|_2^2$; sum over $q$ by Plancherel, the frequency $q=0$ contributing $0$ to the right side.

(ii) Let $T=(\Z/2\ell_1)\times(\Z/2\ell_2)$, with $\Lambda\subset T$, and $\sigma_j$ the reflection $x_j\mapsto2\ell_j+1-x_j$, $\varsigma_j$ the reflection $r_j\mapsto-r_j$. Define
$\tilde G$ on $T\times\Bs$ by $\tilde G(x,r)=G(x,r)$ on $\Lambda$, $\tilde G(x,r)=G(\sigma_1x,\varsigma_1r)$ on $\sigma_1\Lambda$, and similarly on $\sigma_2\Lambda$ and $\sigma_1\sigma_2\Lambda$. The
blank-move edges of $\Bs$ are invariant under $\varsigma_j$, and a swap edge inside a reflected copy is the image of a swap edge of $\Lambda$; so each of the
four copies carries local energy $\E^{\rm loc}_\Lambda(G)$. A swap edge joining $\Lambda$ to $\sigma_1\Lambda$ joins $(x,e_1)$, $x_1=\ell_1$, to $(x+e_1,-e_1)$, and
$\tilde G(x+e_1,-e_1)=G(\sigma_1(x+e_1),e_1)=G(x,e_1)$: it contributes $0$, and likewise for every other interface. Hence
$\E^{\rm loc}_T(\tilde G)=4\E^{\rm loc}_\Lambda(G)$. By (i), $\E^{\rm loc}_T(\tilde G)\ge\vartheta^\chi_\rho\E^{\rm tr}_T(\chi*\tilde G)$. Because $\chi$ has range $2m_0$ and is reflection
invariant, $\chi*\tilde G$ on (the copy of) $\Lambda^-$ is the corresponding reflection of $\chi*G$ on $\Lambda^-$; so
$\E^{\rm tr}_T(\chi*\tilde G)\ge4\E^{\rm tr}_{\Lambda^-}(\chi*G)$.

(iii) Sum (ii) over all translates $\Lambda\subset\Omega$ of an $\ell\times\ell$ box. A local edge lies in at most $\ell^2$ of them. A translation edge
$\{x,x+e_j\}$ with $x,x+e_j\in\Omega^{(\ell)}$ lies in $\Lambda^-$ for exactly $(\ell-4m_0)(\ell-4m_0-1)\ge\varpi\,\ell^2$ translates (in direction $j$ a segment of
$4m_0+2$ cells has to fit into $\ell$), all contained in $\Omega$.
\end{proof}

\subsection{The inequality for the puzzle}
Let $F\in\cL_k$. Fix a piece $i$ and positions $y=(x_j)_{j\ne i}$ of the others, and write $Y$ for the set of these $k-1$ cells. For $R>2\rho$ let
$\Omega_Y=\{x:|x-x_j|>R\ \forall j\ne i\}$ and, for $x\in\Omega_Y$ and $r\in\Bs$,
\[
G_{i,y}(x,r)=F(b=x+r;\ x_i=x,\ (x_j)_{j\ne i}=y).
\]
\begin{theorem}[local translation inequality]\label{thm:local}
Let $\rho\ge1$, $R>2\rho$, $m_0\ge1$, $4m_0+1<\ell<n/2$, and $\varpi$ as in Lemma~\ref{lem:torusbox}(iii). For every $F\in\cL_k$,
\[
\sum_{\eta\in\cY}\sum_e|F(T_e\eta)-F(\eta)|^2\ \ge\ 2(M-k)!\,\vartheta^\chi_\rho\varpi \ \sum_{i=1}^k\ \sum_{y}\ \E^{\rm tr}_{\Omega_Y^{(\ell)}}\big(\chi*G_{i,y}\big),
\]
where $y$ runs over the $(N)_{k-1}$ injective placements of the other pieces. Equivalently, with $\Ex_y$ the average over $y$,
\begin{equation}\label{eq:local}
\E(F)\ \ge\ \frac{\vartheta^\chi_\rho\varpi }{5\,(N-k+1)(N-k)}\ \sum_{i=1}^k\Ex_y\ \E^{\rm tr}_{\Omega_Y^{(\ell)}}\big(\chi*G_{i,y}\big).
\end{equation}
\end{theorem}
\begin{proof}
A function in $\cL_k$ is a function of the \emph{state} $(b;x_1,\dots,x_k)$, and each state corresponds to $(M-k)!$ configurations; the left side is
$2(M-k)!$ times the sum of $|\Delta F|^2$ over undirected edges of the graph of states. The map $(i,y,x,r)\mapsto(x+r;x_i=x,y)$, defined for
$x\in\Omega_Y$, $r\in\Bs$, has values in states (as $|r|\le\rho<R$ the blank is not on a piece) and is injective: if a state had two preimages with
pieces $i\ne i'$, then $|x_i-x_{i'}|\le2\rho<R$, contradicting $x_i\in\Omega_Y$. Each local edge of $\Omega_Y\times\Bs$ is mapped to an edge of the state
graph: a blank move not touching a piece, or the move of the blank onto piece $i$. By injectivity distinct local edges, for the same or different
$(i,y)$, give distinct edges. Hence the sum over undirected state edges is at least $\sum_i\sum_y\E^{\rm loc}_{\Omega_Y}(G_{i,y})$, and
Lemma~\ref{lem:torusbox}(iii) applies to each term. For \eqref{eq:local} divide by $10|\cY|=10N!$ and use $(N)_{k-1}(M-k)!\,(N-k+1)(N-k)=N!$.
\end{proof}
\begin{remark}[calibration]
For $k=1$ and $F=e^{iq\cdot x}h(b-x)$ with $h\approx1$ on $\Bs$ and $|q|$ of order $1/n$, the right side of \eqref{eq:local} is
$\approx\vartheta^\chi_\rho|\Bs|s(q)/(5N)$, to be compared with the exact one-tile eigenvalue $(1+o(1))s(q)/(5(\pi-1)N)$. So the inequality retains the
fraction $(\pi-1)|\Bs|\vartheta^\chi_\rho\varpi $ of the truth, which by Definition~\ref{def:theta} and Lemma~\ref{lem:chi} can be made as close to $1$
as desired by choosing first $\rho$, then $m_0$, then $\ell$.
\end{remark}

\section{Attached mass, relocation, and non-clustering near the blank}
In \S\S5--7 we work in $\cL_k$. A \emph{state} is $s=(b;x_1,\dots,x_k)$ with distinct cells; there are $(N)_{k+1}$ states, $\Ex$ is the uniform
average over states, $\|F\|^2=\Ex|F|^2$, and by \eqref{eq:energy} $\E(F)=\frac1{10}\sum_e\Ex|F\circ T_e-F|^2$. Piece $i$ is \emph{attached} (in $s$) if
$b-x_i\in\Bs$. We write $\nu_w(x_i)=\#\{j\ne i:|x_j-x_i|\le w\}$. A function $F\in\cL_k$ is \emph{$A$-low} if $\E(F)\le A\kappa kN^{-2}\|F\|^2$.

\subsection{Fibre norms over the relative position of one piece}
Let $\mathcal G$ be the graph with vertex set $V\setminus\{0\}$, the nearest-neighbour edges of the torus not containing $0$, and the two edges
$\{e_j,-e_j\}$, $j=1,2$.
\begin{lemma}\label{lem:resist}
The effective resistance between any two vertices of $\mathcal G$ (unit conductances) is at most $C_1\log N$.
\end{lemma}
\begin{proof}
On the torus there is a unit flow between any two vertices of energy at most $C\log N$. At most one unit of it passes through $0$; redirect that
part around the eight neighbours of $0$, changing the flow on eight edges by at most $1$. The result is a unit flow on a subgraph of $\mathcal G$ with
energy at most $C\log N+C$; apply Thomson's principle.
\end{proof}
\begin{lemma}[fibre norms]\label{lem:fibre}
Let $G\in\cL_k$, fix $i$, and for $r\in V\setminus\{0\}$ let $a_G(r)^2=\Ex\big[|G|^2\,\big|\,b-x_i=r\big]$. Then $\frac1{N-1}\sum_ra_G(r)^2=\|G\|^2$ and
\[
|a_G(r)-a_G(r')|^2\le5C_1\,N\log N\cdot\E(G)\qquad\text{for all }r,r'.
\]
\end{lemma}
\begin{proof}
The fibres $\Phi_r=\{s:b-x_i=r\}$ all have $N(N-2)_{k-1}$ elements, which gives the first identity. A move $e$ maps $\Phi_r$ bijectively onto $\Phi_{r'}$,
where $r'=r+e$ if $r+e\ne0$ and $r'=e=-r$ if $r=-e$ (the blank steps onto piece $i$); in both cases $\{r,r'\}$ is an edge of $\mathcal G$, and each edge
arises from exactly two pairs $(r,e)$. By the triangle inequality in $L^2(\Phi_r)$, $|a_G(r')-a_G(r)|^2\le\Ex[|G\circ T_e-G|^2\,|\,\Phi_r]$. Summing,
$\sum_{\{r,r'\}}|a_G(r)-a_G(r')|^2\le\frac12\sum_r\sum_e\Ex[|G\circ T_e-G|^2|\Phi_r]=5(N-1)\E(G)$. For a function on a network,
$|a(r)-a(r')|^2\le R_{\rm eff}(r,r')\sum_{\rm edges}|\Delta a|^2$; use Lemma~\ref{lem:resist}.
\end{proof}
\begin{corollary}[attached mass]\label{cor:att}
If $F$ is $A$-low, then for every $i$ and $r$: $\big|a_F(r)-\|F\|\big|\le C\sqrt{AkN^{-1}\log N}\,\|F\|$. In particular, if $k\le N^{1-\delta}$,
\[
\mathrm{att}(F):=\Ex\big[|F|^2\,\#\{i\ \text{attached}\}\big]=\big(1+O(N^{-\delta/3})\big)\frac{k\,|\Bs|}{N}\|F\|^2 .
\]
\end{corollary}
\begin{proof}
$\|F\|$ is the quadratic mean of $a_F$, so it lies between $\min a_F$ and $\max a_F$; apply Lemma~\ref{lem:fibre} with $\E(F)\le A\kappa kN^{-2}\|F\|^2$. Then
$\Ex[|F|^2\mathbf 1\{b-x_i=r\}]=a_F(r)^2/(N-1)$; sum over $r\in\Bs$ and $i$.
\end{proof}
\begin{lemma}[capture]\label{lem:capture}
For $F\in\cL_k$ with $k\le N/8$ let $\bar F(x_1,\dots,x_k)$ be the average of $F$ over the $N-k$ admissible blank positions (those not occupied by a piece). There are an
absolute constant $C$ and $N_0$ such that $\|F-\bar F\|^2\le C\,N\,\E(F)$ for $N\ge N_0$.
\end{lemma}
\begin{proof}
By Jensen, $\|F-\bar F\|^2\le\Ex\,\mathrm{avg}_{b'}|F(b;x)-F(b';x)|^2$, the average over admissible $b'\ne b$. For $d\in V\setminus\{0\}$ let $L(d)$ be the $\ell^1$-length of its
representative in $(-n/2,n/2]^2$, and call $d$ \emph{odd} if $L(d)$ is odd. Put $I(d)=\Ex\big[|F(b+d;x)-F(b;x)|^2\mathbf 1\{b+d\text{ admissible}\}\big]$.

\emph{Odd $d$.} The L-shaped path from $b$ to $b+d$ following the representative has odd length $L(d)\le n$ and legs of at most $n/2$ steps. The word of Lemma~\ref{lem:exchange}
along it depends only on $d$ and maps the state $(b;x)$ to $(b+d;x)$ whenever $b+d$ is admissible: the only tile it displaces, besides moving the blank, is the one at $b+d$,
which is not a piece. By Lemma~\ref{lem:telescope}, $I(d)\le K:=10(11n+10)^2\E(F)$.

\emph{Other $d$.} Let $Q(d)$ be the set of $u$ such that $u$ and $d-u$ are both odd. If $n$ is even, $L(u)\equiv u_1+u_2\pmod2$, so $Q(d)$ is the set of odd $u$ and has $N/2$ elements.
If $n$ is odd, in each coordinate $j$ the representatives satisfy $|u_j|+|d_j-u_j|\equiv|d_j|\pmod2$ except for the $|d_j|$ values of $u_j$ for which $d_j-u_j$ leaves
$(-n/2,n/2]$, where the parity is the opposite one; both sets of values of $u_j$ are intervals, on which the parity of $|u_j|$ alternates. Hence $u\in Q(d)$ for at least half
(up to $2n$) of the $(n-|d_1|)(n-|d_2|)+|d_1||d_2|\ge N/2$ vectors $u$ for which both or neither coordinate is exceptional: $|Q(d)|\ge N/4-2n$. For a state $(b;x)$ with $b+d$
admissible, at least $N/4-2n-k-2\ge N/16$ of the cells $b+u$, $u\in Q(d)$, are admissible. Using $|F(b+d)-F(b)|^2\le2|F(b+u)-F(b)|^2+2|F(b+d)-F(b+u)|^2$, averaging over these
$u$, enlarging the sum to all $u\in Q(d)$ with $b+u$ admissible, and substituting the state $(b+u;x)$ for $(b;x)$ in the second term,
\[
I(d)\le\frac{16}N\sum_{u\in Q(d)}\big(2I(u)+2I(d-u)\big)\le64K .
\]
Finally $\Ex\,\mathrm{avg}_{b'}|F(b;x)-F(b';x)|^2=\frac1{N-k}\sum_{d\ne0}I(d)\le\frac{N}{N-k}\,64K$, and $K\le1500\,N\,\E(F)$ for large $n$.
\end{proof}

\subsection{Relocation}
Let $6\le W<n/4$, $Q_z=z+\{0,\dots,W-1\}^2$ and $m=W^2-1$. For a state $s$ with $b\in Q_z$ and a piece $j$ with $x_j\in Q_z$, the \emph{orbit} $O(s,j,z)$ is the set
of states obtained from $s$ by moving piece $j$ to a cell of $Q_z$ occupied neither by the blank nor by another piece (its own cell included), and
$\mathrm{Rel}_{j,z}F(s)$ is the average of $F$ over the orbit. Call $Q_z$ \emph{sparse} for $s$ if it contains at most $m/2$ pieces. Define
\[
\mathcal R_W(F)=\Ex\Big[\frac1{W^2}\sum_{z:\ b\in Q_z,\ Q_z\ \mathrm{sparse}}\ \ \sum_{j:\ x_j\in Q_z}\big|F-\mathrm{Rel}_{j,z}F\big|^2\Big].
\]
\begin{proposition}[relocation inequality]\label{prop:reloc}
$\mathcal R_W(F)\le C_2W^4\,\E(F)$ for all $F\in\cL_k$.
\end{proposition}
\begin{proof}
Fix $z$. On an orbit $O$ (of size $|O|\ge m/2$ in a sparse box), $\sum_O|F-\mathrm{Rel}F|^2=\frac1{2|O|}\sum_{s'\ne s''\in O}|F(s')-F(s'')|^2$, and two states of $O$ differ by exchanging the
contents of two cells $u,v\in Q_z$, one holding piece $j$ and the other an untracked tile. Summing over states with $b\in Q_z$ sparse, and over $j$,
\[
\sum_{s,j}|F-\mathrm{Rel}_{j,z}F|^2(s)\le\frac1m\sum_{u\ne v\in Q_z}\ \sum_{s:\ b\in Q_z\setminus\{u,v\}}\mathbf 1[u\text{ piece},\,v\text{ untracked}]\,|F((u\,v)s)-F(s)|^2 ,
\]
where $(u\,v)s$ denotes $s$ with the contents of $u$ and $v$ exchanged. In a sparse box at least $m^2/8$ ordered pairs $(w,w')$ of further cells of $Q_z$ hold
untracked tiles, and for these $F((u\,v)s)=F((u\,v)(w\,w')s)$ because $F$ does not see untracked tiles. The double transposition is a product $c_1c_2$ of two
3-cycles of cells in $\{u,v,w,w'\}$, so $|F((u\,v)s)-F(s)|^2\le2|F(c_2s)-F(s)|^2+2|F(c_1c_2s)-F(c_2s)|^2$. Averaging over the valid $(w,w')$ and then enlarging the sum to all
$(w,w')$ and all states, the right side above is at most
\[
\frac1m\cdot\frac8{m^2}\sum_{u,v,w,w'\in Q_z}\ \sum_{b\in Q_z}\ \sum_{c\in\{c_1,c_2\}}2\!\!\sum_{s:\ \mathrm{blank}=b}|F(cs)-F(s)|^2 .
\]
By Lemma~\ref{lem:3cycle} each 3-cycle $c$ is the effect of a closed word of length $L\le C_0(W+1)$ from $b$, depending only on the positions of the three cells relative
to $b$, and by Lemma~\ref{lem:telescope} $\sum_{s:\mathrm{blank}=b}|F(cs)-F(s)|^2\le L\sum_{l\le L}D(b+o_l)$, where $D(b')=\sum_{s:\mathrm{blank}=b'}\sum_e|F(T_es)-F(s)|^2$ and $o_l$ are the
offsets of the route. Now sum over $z$ and $b\in Q_z$: for fixed positions of $u,v,w,w'$ relative to $b$ (at most $(2W)^8$ possibilities) a given $b$ occurs for at most $W^2$
boxes, so $\sum_z\sum_{b\in Q_z}D(b+o_l)\le W^2\sum_{b'\in V}D(b')=10W^2(N)_{k+1}\E(F)$. Altogether
\[
W^2(N)_{k+1}\mathcal R_W(F)\le\frac{8}{m^3}\cdot4\cdot(2W)^8\cdot L^2\cdot10W^2(N)_{k+1}\E(F),
\]
and $m\ge W^2/2$, $L\le2C_0W$.
\end{proof}

\subsection{Non-clustering around an attached piece}
Let $A_w(F)=\Ex\big[|F|^2\sum_{i\ \mathrm{attached}}\nu_w(x_i)\big]$.
\begin{lemma}[one step]\label{lem:step}
Let $6\le W<n/4$ and $w+\rho\le W/2$. For every $F\in\cL_k$,
\[
A_w(F)\le C_3\Big(\frac wW\Big)^2A_{2W}(F)+C_4\,|\Bs|\,W^4\,\E(F).
\]
\end{lemma}
\begin{proof}
Fix a state $s$, an attached piece $i$, and $j\ne i$ with $|x_j-x_i|\le w$. Then $|b-x_j|\le w+\rho\le W/2$, so at least $W^2/4$ of the $W^2$ boxes $Q_z\ni b$ contain $x_j$. Hence
\[
\tfrac14A_w\le\Ex\Big[|F|^2\sum_{i\ \mathrm{att}}\frac1{W^2}\sum_{z:\ b\in Q_z}n_z\Big],\qquad n_z=\#\{j\ne i:\ x_j\in Q_z,\ |x_j-x_i|\le w\}.
\]
Every piece in $Q_z$ is within $W+\rho\le2W$ of $x_i$. If $Q_z$ is not sparse it contains more than $m/2$ pieces, so $\nu_{2W}(x_i)\ge m/2-1$ and pointwise
$n_z\le(2w+1)^2\le\frac{4(2w+1)^2}{m}\nu_{2W}(x_i)$. If $Q_z$ is sparse, consider for each $j\ne i$ in $Q_z$ the orbit $O=O(s,j,z)$; relocating $j$ changes neither $b$ nor $x_i$. At most
$(2w+1)^2$ states of $O$ have $x_j$ within $w$ of $x_i$, $|O|\ge m/2$, and for each state $|F|^2\le2|\mathrm{Rel}F|^2+2|F-\mathrm{Rel}F|^2$ with $|\mathrm{Rel}F|^2\le|O|^{-1}\sum_O|F|^2$. Thus
\[
\sum_{s'\in O}\mathbf 1\{|x_j-x_i|\le w\}|F(s')|^2\le\frac{4(2w+1)^2}m\sum_{s'\in O}|F(s')|^2+2\sum_{s'\in O}|F-\mathrm{Rel}_{j,z}F|^2(s').
\]
Summing over orbits, the first term counts each pair (state, piece $j\ne i$ in $Q_z$) once and is at most $\frac{4(2w+1)^2}m|F|^2\nu_{2W}(x_i)$ per state; the second appears once for
each attached $i$, i.e.\ at most $|\Bs|$ times. Therefore $\frac14A_w\le\frac{4(2w+1)^2}mA_{2W}+2|\Bs|\mathcal R_W(F)$; use $m\ge\frac{35}{36}W^2$, $(2w+1)^2\le9w^2$ and Proposition~\ref{prop:reloc}.
\end{proof}
\begin{proposition}[non-clustering near the blank]\label{prop:noncluster}
Fix $\delta\in(0,1)$, $A$, $\rho$. There are $C$ and $N_0$ such that for $N\ge N_0$, $k\le N^{1-\delta}$, every $A$-low $F\in\cL_k$ and every $1\le w\le n$,
\[
A_w(F)\le C\,w^2\,N^{-\delta/4}\,\mathrm{att}(F).
\]
\end{proposition}
\begin{proof}
Write $w=N^{\beta_0}$. If $2\beta_0\ge1-\frac34\delta$, then trivially $A_w\le(k-1)\mathrm{att}\le w^2N^{-\delta/4}\mathrm{att}$. Otherwise set $\beta^*=\frac12(1-\frac\delta4)$,
$\beta_l=\frac12\beta_{l-1}+\frac12\beta^*$, so that $4\beta_l-2\beta_{l-1}=1-\frac\delta4$ and $\beta^*-\beta_l=2^{-l}(\beta^*-\beta_0)$; let $J$ be the first index with
$\beta^*-\beta_J\le\frac\delta4$. Then $J\le\log_2(2/\delta)+1$, $2\beta_J\ge1-\frac34\delta$, $\beta_J<\frac12$, and $\beta_l-\beta_{l-1}>\frac\delta8$ for $l\le J$. Put $w_l=N^{\beta_l}$. For $N$ large,
Lemma~\ref{lem:step} applies with $(w,W)=(w_0,w_1)$ and $(2w_{l-1},w_l)$, $2\le l\le J$, and iterating,
\[
A_w\le\sum_{l=1}^J(4C_3)^{l-1}\Big(\frac w{w_{l-1}}\Big)^2C_4|\Bs|\,w_l^4\,\E(F)+(4C_3)^J\Big(\frac w{w_J}\Big)^2A_{2w_J} .
\]
Use $A_{2w_J}\le(k-1)\mathrm{att}$, $\E(F)\le A\kappa kN^{-2}\|F\|^2$ and Corollary~\ref{cor:att}: after division by $\mathrm{att}(F)$ the $l$-th term is $Cw^2N^{4\beta_l-2\beta_{l-1}-1}=Cw^2N^{-\delta/4}$ and the last is
$Cw^2kN^{-2\beta_J}\le Cw^2N^{-\delta/4}$.
\end{proof}

\section{The environment step and the gap for grades $k\le N^{1-\delta}$}
\begin{theorem}[gap]\label{thm:gap}
For every $\varepsilon,\delta\in(0,1)$ there is $N_0$ such that for $N\ge N_0$, $k\le N^{1-\delta}$ and $F\in\cL_k^\circ$:\quad
$\displaystyle\E(F)\ge(1-\varepsilon)\frac{\kappa k}{N^2}\|F\|^2$.
\end{theorem}
The proof occupies this section. Since $(1-\varepsilon)\kappa k/N^2\le2\kappa k/N^2$ we may and do assume that $F$ is $2$-low; all statements below hold for
$A$-low $F\in\cL_k$ and only \S\ref{sub:mean} uses $F\in\cL_k^\circ$.

\subsection{Parameters and the profile $g$}
Fix $\rho$, then $q_0,m_0$ (Lemma~\ref{lem:chi}), then $\ell>4m_0+1$, and let $\varpi=(1-(4m_0+1)/\ell)^2$ as in Lemma~\ref{lem:torusbox}(iii); put $R=2\rho+1$, $R'=R+\ell$, let $p_1$ be the largest power of two $\le R'/4$,
$M_0=2^{10}(2R'+1)^2$, $D=\lfloor N^{1/2-\delta/8}\rfloor$ and $\eta=N^{-\delta/2}$. Constants $C$ may depend on $\rho,m_0,\ell$.

Fix a piece $i$ and a placement $y$ of the other pieces, with set of cells $Y$. Let $\mathrm{Iso}=\mathrm{Iso}_{i,y}=\{x:|x-x_j|>R'\ \forall j\ne i\}$. With $G_{i,y}$ as in
Theorem~\ref{thm:local}, define for $x\in\mathrm{Iso}$
\[
g_{i,y}(x)=\frac1{|\Bs|}\sum_{r\in\Bs}(\chi*G_{i,y}(\cdot,r))(x),
\]
which only involves states with piece $i$ within $2m_0$ of $x$ and the blank attached to it. For a family $\Phi=(\Phi_{i,y})$ of nonnegative functions on $V$ write
\[
\langle\!\langle\Phi\rangle\!\rangle=\frac1N\sum_{i=1}^k\Ex_y\sum_{x\in V}\Phi_{i,y}(x).
\]
\begin{lemma}[basic bounds]\label{lem:basic}
Let $F\in\cL_k$ be $A$-low, $k\le N^{1-\delta}$, $N$ large.
\begin{itemize}
\item[(B1)] $\displaystyle\Big\langle\!\!\Big\langle\sum_j\mathbf 1\{x,x+e_j\in\mathrm{Iso}\}|g(x+e_j)-g(x)|^2\Big\rangle\!\!\Big\rangle\le\frac{5N}{\vartheta^\chi_\rho\varpi |\Bs|}\,\E(F)$.
\item[(B2)] For every $t$ with $0<|t|\le n/4$:\ $\langle\!\langle\mathbf 1\{x,x+t\in\mathrm{Iso}\}|g(x+t)-g(x)|^2\rangle\!\rangle\le C|t|^2N\,\E(F)$.
\item[(B3)] $\langle\!\langle\mathbf 1_{\mathrm{Iso}}\,|\Bs|^{-1}\sum_r|G(\cdot,r)-g|^2\rangle\!\rangle\le CN\,\E(F)$.
\item[(B4)] $\langle\!\langle\mathbf 1_{\mathrm{Iso}}|g|^2\rangle\!\rangle\le(1+o(1))k\|F\|^2$, and for any sets $\mathcal B_{i,y}\subset V$,
$\langle\!\langle\mathbf 1_{\mathrm{Iso}\setminus\mathcal B}|g|^2\rangle\!\rangle\ge(1-o(1))k\|F\|^2-\frac{2N}{|\Bs|}\Ex\big[|F|^2\#\{i\ \mathrm{attached}:x_i\in\mathcal B_{i,y}\cup\mathrm{Iso}^c\}\big]$.
\end{itemize}
\end{lemma}
\begin{proof}
The states $(x+r;x_i=x,y)$ are distinct for distinct $(i,y,x)$ and fixed $r$ (the attached piece at offset $r$ from the blank is determined by the state), and
$(N)_{k+1}/((N)_{k-1}N)\le N$. (B1) is \eqref{eq:local} with Jensen's inequality over $r$. We prove three auxiliary bounds for $G=G_{i,y}$ on $\Omega_Y$, in this order.
\emph{(a) Local.} Where all blank moves inside $x+\Bs$ are legal (in particular on $\Omega_Y$), connectedness of $\Bs$ gives
$\sum_r|G(x,r)-\bar G(x)|^2\le C_\rho\sum_{\text{blank moves at }x}|\Delta G|^2$, $\bar G$ the average over $r$; the right side is part of the local energy, so
$\langle\!\langle\sum_r|G(\cdot,r)-\bar G|^2\rangle\!\rangle\le CN\E(F)$.
\emph{(b) Translation.} For $0<|t|\le n/4$ and the $r,r'\in B_1^*\subset\Bs$ of Lemma~\ref{lem:pair}, the word $w_t$ maps the state $(a+r;x_i=a,y)$ to $(a+t+r';x_i=a+t,y)$ whenever $a,a+t\in\Omega_Y$, because the cells
$a+r$, $a+t$, $a+t+r'$ carry no piece; Lemma~\ref{lem:telescope} with the injectivity above gives $\sum_{i,y,a}|G(a+t,r')-G(a,r)|^2\le10C_0^2|t|^2(N)_{k+1}\E(F)$, and with (a),
$\langle\!\langle\mathbf 1\{x,x+t\in\Omega_Y\}|\bar G(x+t)-\bar G(x)|^2\rangle\!\rangle\le C|t|^2N\E(F)$.
\emph{(c) Mollification.} $g=\chi*\bar G$, so by Jensen and (b), $\langle\!\langle\mathbf 1_{\rm Iso}|g-\bar G|^2\rangle\!\rangle\le Cm_0^2N\E(F)$.
Now (B3) follows from (a) and (c), and (B2) from (b) by Jensen (if $x,x+t\in\mathrm{Iso}$ then $x+u,x+t+u\in\Omega_Y$ for $|u|\le2m_0$). (B4): by (B3) and Cauchy--Schwarz $\langle\!\langle\mathbf 1_{\rm Iso}|g|^2\rangle\!\rangle$ differs from
$\langle\!\langle\mathbf 1_{\rm Iso}|\Bs|^{-1}\sum_r|G(\cdot,r)|^2\rangle\!\rangle$ by $O(\sqrt{kN\E(F)}\,\|F\|+N\E(F))=o(k\|F\|^2)$, and the latter equals
$\frac{(N)_{k+1}}{(N)_{k-1}N|\Bs|}\Ex[|F|^2\#\{i\text{ attached},\ x_i\in\mathrm{Iso}\}]$; use Corollary~\ref{cor:att}.
\end{proof}

\subsection{Good and bad sites}
For $v\in V$ let $q(v)$ be the least power of two $p\ge p_1$ such that $|Y\cap B(v,p')|\le p'^2/M_0$ for all powers of two $p'\ge p$, and
$\bar q(u)=\min_v\{q(v)+|u-v|\}$. A site $u$ is \emph{good} (for $(i,y)$) if $u\in\mathrm{Iso}$ and $\bar q(u)\le p_1$, and \emph{bad} otherwise; for bad $u$ let $s(u)=\max(\bar q(u),R')$.
\begin{lemma}\label{lem:geom}
(G1) $\bar q$, $s$ are $1$-Lipschitz and $q\le4\sqrt{kM_0}$. (G2) $|Y\cap B(u,r)|\le16r^2/M_0$ for $r\ge\bar q(u)$. (G3) For bad $u$ and $r\ge s(u)$,
$|B(u,r)\setminus\mathrm{Iso}|\le r^2/16$; so $|\mathrm{Iso}\cap B(u,s(u))|\ge3s(u)^2$. (G4) There are at most $Ck\log N$ bad sites. (G5) A bad neighbour $u'$ of a good site has $s(u')=R'$; if $u$ is good then
$|Y\cap B(u,p)|\le16p^2/M_0$ for all $p\ge p_1$ and $Y\cap B(u,R')=\emptyset$.
\end{lemma}
\begin{proof}
(G1): an infimal convolution with the distance is $1$-Lipschitz, and the defining condition is void once $p'^2/M_0\ge k$. (G2): let $v$ attain $\bar q(u)$; then
$r+|u-v|\ge q(v)$, and for a power of two $p'\in[r+|u-v|,2(r+|u-v|))$ we get $|Y\cap B(u,r)|\le|Y\cap B(v,p')|\le p'^2/M_0\le16r^2/M_0$. (G3): a site outside $\mathrm{Iso}$ is within $R'$ of $Y$, so the
count is at most $(2R'+1)^2|Y\cap B(u,r+R')|\le(2R'+1)^2\cdot16(2r)^2/M_0=r^2/16$. (G4): at most $(2R'+1)^2k$ sites lie outside $\mathrm{Iso}$; if $\bar q(u)>p_1$ then $q(u)>p_1$ and
$|Y\cap B(u,p')|>p'^2/M_0$ for some power of two $p'$, and for each $p'$ there are at most $M_0p'^{-2}\sum_u|Y\cap B(u,p')|\le M_0(2p'+1)^2k/p'^2$ such $u$. (G5): $\bar q(u')\le p_1+1\le R'$; the
rest is (G2) and the definition of $\mathrm{Iso}$.
\end{proof}

\subsection{Extension into the bad set}
Let $\varsigma(\tau)=1$ for $\tau\le1$, $2-\tau$ for $1\le\tau\le2$, $0$ for $\tau\ge2$. Define $\check g=\check g_{i,y}$ on $V$ by $\check g(u)=g(u)$ if $u$ is good and, if $u$ is bad,
\[
\check g(u)=\sum_{a\in\mathrm{Iso}}\omega_u(a)g(a),\qquad\omega_u(a)=\varsigma(|a-u|/s(u))/n_u,\quad n_u=\sum_{a\in\mathrm{Iso}}\varsigma(|a-u|/s(u))\ge3s(u)^2 .
\]
For good $u$ put $\omega_u=\delta_u$. Let $\E_{\rm good}(i,y)$ be the sum of $|g(x+e_j)-g(x)|^2$ over edges with both ends good, and $\E_{\rm bad}(i,y)$ the sum of
$|\check g(u')-\check g(u)|^2$ over all other edges of $V$.
\begin{lemma}\label{lem:ext}
(i) $\sup_a\sum_u\omega_u(a)\le C\log N$. (ii) $\frac1N\sum_i\Ex_y\E_{\rm bad}(i,y)\le C\log N\cdot N\E(F)$. (iii) For $|t|\le D$:
$\langle\!\langle|\check g(\cdot+t)-\check g|^2\rangle\!\rangle\le C\log N\cdot D^2\,N\E(F)$.
\end{lemma}
\begin{proof}
(i) Good $u$ contribute at most $1$. For each power of two $\sigma$ at most $C\sigma^2$ bad sites $u$ have $s(u)\in[\sigma,2\sigma)$ and $|a-u|\le2s(u)$, each with $\omega_u(a)\le(3\sigma^2)^{-1}$.

(ii) \emph{Bad--bad edges.} Let $u,u'$ be bad neighbours, $s=s(u)$, $s'=s(u')$, $|s-s'|\le1$. For $a\in\mathrm{Iso}$, $|\varsigma(|a-u|/s)-\varsigma(|a-u'|/s')|\le6/s$, both vanish outside $B(u,2s+3)$; hence
$|n_u-n_{u'}|\le Cs$ and $|\omega_u(a)-\omega_{u'}(a)|\le Cs^{-3}$. With $c$ the average of $g$ over $\mathrm{Iso}\cap B(u,s)$,
\[
|\check g(u)-\check g(u')|^2=\Big|\sum_a(\omega_u-\omega_{u'})(a)(g(a)-c)\Big|^2\le\frac C{s^4}\!\!\sum_{a\in\mathrm{Iso}\cap B(u,2s+3)}\!\!|g(a)-c|^2\le\frac C{s^6}\!\!\sum_{a,a'\in\mathrm{Iso}\cap B(u,2s+3)}\!\!|g(a)-g(a')|^2 .
\]
Summing over bad $u$, a pair $(a,a+t)$ receives weight at most $\sum_\sigma C\sigma^{-6}\#\{u:s(u)\in[\sigma,2\sigma),|u-a|\le4\sigma+3\}$ over powers of two $\sigma\ge\max(R'/2,(|t|-6)/8)$, i.e.\ at most
$C\max(|t|,R')^{-4}$, uniformly in $(i,y)$ and $a$. By (B2), $\frac1N\sum_i\Ex_y$ of the bad--bad part is at most $\sum_{0<|t|\le Cq_{\max}}C\max(|t|,R')^{-4}|t|^2N\E(F)\le C\log N\cdot N\E(F)$.
\emph{Good--bad edges.} By (G5) $s(u')=R'$, and $|g(u)-\check g(u')|^2\le\sum_a\omega_{u'}(a)|g(u)-g(a)|^2$ with $|a-u|\le2R'+1$; use (B2) for $|t|\le2R'+1$.

(iii) For any function $u$ on $V$ and any $t$, write $u(x+t)-u(x)$ as a sum of $|t|_1$ nearest-neighbour differences along a fixed L-shaped path; by Cauchy--Schwarz and translation of the path,
$\sum_x|u(x+t)-u(x)|^2\le|t|_1^2\sum_{\rm edges}|\partial u|^2$. For $u=\check g_{i,y}$ the sum over edges is $\E_{\rm good}+\E_{\rm bad}$, and
$\frac1N\sum_i\Ex_y(\E_{\rm good}+\E_{\rm bad})\le C\log N\cdot N\E(F)$ by (B1) and (ii). (In (ii) all displacements to which (B2) is applied are at most $Cq_{\max}\le n/4$, since $q_{\max}\le4\sqrt{kM_0}$.)
\end{proof}

\subsection{Mollification and the kinetic energy bound}
Let $\psi=(2D+1)^{-2}\mathbf 1_{B(0,D)}$ and $\tilde g=\tilde g_{i,y}=\psi*\check g_{i,y}$, a function on $V$.
\begin{proposition}[kinetic energy]\label{prop:kinetic}
Let $F\in\cL_k$ be $A$-low, $k\le N^{1-\delta}$. Then
\begin{itemize}
\item[(K1)] $\displaystyle\Big\langle\!\!\Big\langle\sum_j|\tilde g(x+e_j)-\tilde g(x)|^2\Big\rangle\!\!\Big\rangle\le\big(1+CN^{-\delta/4}\log N\big)\frac{5N}{\vartheta^\chi_\rho\varpi |\Bs|}\,\E(F)$;
\item[(K2)] $\langle\!\langle|\tilde g-\check g|^2\rangle\!\rangle\le C\log^2\!N\cdot D^2N\E(F)\le CAN^{-\delta/4}\log^2\!N\cdot k\|F\|^2$;
\item[(K3)] $\langle\!\langle\mathbf 1_{\rm bad}(|\check g|^2+|\tilde g|^2)\rangle\!\rangle\le CN^{-\delta/4}\log^2\!N\cdot k\|F\|^2$.
\end{itemize}
\end{proposition}
\begin{proof}
(K1) Put $\sigma(e)=1$ on good--good edges and $\sigma(e)=\eta$ on the other edges of $V$. Since $\partial_j\tilde g(x)=\sum_t\psi(t)\partial_j\check g(x+t)$, Cauchy--Schwarz gives
$|\partial_j\tilde g(x)|^2\le\big(\sum_t\psi(t)/\sigma\big)\big(\sum_t\psi(t)\sigma|\partial_j\check g|^2\big)$ with $\sigma$ evaluated at the edge $(x+t,x+t+e_j)$. The first factor is at most
$1+2\eta^{-1}(2D+1)^{-2}\#\{\text{bad}\}\le1+Ck\log N/(\eta D^2)\le1+CN^{-\delta/4}\log N$ by (G4), \emph{for every $(i,y)$}. Summing the second over $x$ gives
$\E_{\rm good}(i,y)+\eta\,\E_{\rm bad}(i,y)$. Apply (B1) to the good part (good--good edges have both ends in $\mathrm{Iso}$) and Lemma~\ref{lem:ext}(ii) to the bad part, which contributes
$\eta\,C\log N\cdot N\E(F)$. (K2) By Jensen $|\tilde g-\check g|^2(x)\le\sum_t\psi(t)|\check g(x+t)-\check g(x)|^2$; use Lemma~\ref{lem:ext}(iii) and $D^2\le N^{1-\delta/4}$. (K3) Since $\tilde g$ is
a $D$-box average, $\sum_{\rm bad}|\tilde g|^2\le\frac{\#\{\rm bad\}}{(2D+1)^2}\sum_V|\check g|^2=:\tau\sum_V|\check g|^2$ with $\tau\le CN^{-3\delta/4}\log N$, and
$\sum_{\rm bad}|\check g|^2\le2\sum_{\rm bad}|\tilde g|^2+2\sum_V|\check g-\tilde g|^2$. Hence $\sum_{\rm bad}|\tilde g|^2\le\tau(1-2\tau)^{-1}\big(\sum_{\rm good}|g|^2+2\sum_V|\check g-\tilde g|^2\big)$; conclude with (B4) and (K2).
\end{proof}

\subsection{Mass on good sites}
\begin{lemma}\label{lem:goodmass}
For $A$-low $F\in\cL_k$, $k\le N^{1-\delta}$:\quad $\langle\!\langle\mathbf 1_{\rm good}|g|^2\rangle\!\rangle\ge\big(1-CN^{-\delta/4}\log N\big)k\|F\|^2$.
\end{lemma}
\begin{proof}
If piece $i$ sits at a site that is not good then either $\nu_{R'}(x_i)\ge1$, or $\nu_{p'}(x_i)\ge p'^2/M_0$ for some power of two $p'\ge p_1$. By Markov's inequality and
Proposition~\ref{prop:noncluster}, summed over at most $\log_2N$ scales, $\Ex[|F|^2\#\{i\text{ attached},\ x_i\text{ not good}\}]\le CM_0N^{-\delta/4}\log N\cdot\mathrm{att}(F)$. Apply (B4) with $\mathcal B$ the set of
bad sites and Corollary~\ref{cor:att}.
\end{proof}

\subsection{The mean}\label{sub:mean}
Let $m_{i,y}=\frac1N\sum_{u\in V}\tilde g_{i,y}(u)=\frac1N\sum_u\check g_{i,y}(u)$.
\begin{lemma}[blank exchange]\label{lem:blank}
For $A$-low $F\in\cL_k$, $k\le N^{1-\delta}$, with $\bar F$ as in Lemma~\ref{lem:capture}:\quad
$\langle\!\langle\mathbf 1_{\rm good}|g-\bar F|^2\rangle\!\rangle\le C\,k\log^2\!N\cdot N\E(F)$, where $\bar F$ is evaluated at $(x_i=x,y)$.
\end{lemma}
\begin{proof}
By (B3) it suffices to bound $|G(x,r_0)-\bar F|^2$ for one $r_0\in\Bs$. Fix $(i,y)$ and a good $x$, and let $U_l$ be the set of cells of $B(x,2^l)$ carrying no piece, $l_0\le l\le l_1$, $2^{l_0}=p_1$,
$B(x,2^{l_1})=V$; by (G5) $|U_l|\ge\frac34|B(x,2^l)|$. Let $\phi_l$ be the average of $F(\cdot;x,y)$ over $U_l$; $\phi_{l_1}=\bar F$. Then
$|G(x,r_0)-\bar F|^2\le(l_1-l_0+2)\big[|G(x,r_0)-\phi_{l_0}|^2+\sum_l|\phi_{l+1}-\phi_l|^2\big]$ and
$|\phi_{l+1}-\phi_l|^2\le\mathrm{avg}_{b'\in U_l,b''\in U_{l+1}}|F(b'';x,y)-F(b';x,y)|^2$. Inserting a third cell of $U_{l+1}$ when necessary (as in the proof of Lemma~\ref{lem:capture}; a positive fraction of the cells of $U_{l+1}$ qualify), it suffices to treat pairs joined by an L-shaped path of
odd length $L\le2^{l+3}$ following the short representative of $b''-b'$, for which Lemma~\ref{lem:exchange} gives a word mapping $(b';x,y)$ to $(b'';x,y)$. Fix the displacement $d=b''-b'$ and a step $j$ of the word. The map from $(i,y,x,b')$ to the state
$\zeta$ reached after $j-1$ moves is at most $\mathcal N_l(\zeta)$-to-one, where $\mathcal N_l(\zeta)\le\min(C4^l,k)$ is the number of pieces within $2^{l+2}$ of the blank in $\zeta$: the state determines
$(y,x,b')$ up to the choice of $i$, and piece $i$ stays within $2^{l+2}$ of the blank. Hence, by Lemma~\ref{lem:telescope},
\[
\sum_{i,y}\sum_{x\ \mathrm{good}}\sum_{b'}|F(b'+d;x,y)-F(b';x,y)|^2\mathbf 1\{\cdots\}\le L^2\min(C4^l,k)\cdot10(N)_{k+1}\E(F).
\]
Sum over the at most $C4^l$ displacements and divide by $|U_l||U_{l+1}|\ge c16^l$: $\sum_{i,y,x\,\mathrm{good}}|\phi_{l+1}-\phi_l|^2\le C\min(4^l,k)(N)_{k+1}\E(F)$. The first step, from $r_0$ to $U_{l_0}$, uses words of
bounded length. Finally $\sum_l\min(4^l,k)\le Ck\log N$, and $(N)_{k+1}/((N)_{k-1}N)\le N$.
\end{proof}
\begin{lemma}[mean]\label{lem:mean}
If $F\in\cL_k^\circ$ is $A$-low and $k\le N^{1-\delta}$, then $\frac1N\sum_i\Ex_yN|m_{i,y}|^2\le CN^{-\delta/2}k\|F\|^2$.
\end{lemma}
\begin{proof}
Averaging the grade condition over the blank gives $\sum_{x\notin Y}\bar F(x_i=x,y)=0$. Hence
$Nm_{i,y}=\sum_{\rm good}(g-\bar F)+\sum_{\rm bad}\check g-\sum_{\mathrm{bad},\notin Y}\bar F$ and, with $N_{\rm bad}\le Ck\log N$,
\[
N|m_{i,y}|^2\le3\sum_{\rm good}|g-\bar F|^2+\frac{3N_{\rm bad}}N\Big(\sum_{\rm bad}|\check g|^2+\sum_{x\notin Y}|\bar F(x,y)|^2\Big).
\]
Apply $\frac1N\sum_i\Ex_y$: the first term is at most $Ck\log^2\!N\cdot N\E(F)\le CAk^2N^{-1}\log^2\!N\|F\|^2$ by Lemma~\ref{lem:blank}; $\langle\!\langle\mathbf 1_{\rm bad}|\check g|^2\rangle\!\rangle\le Ck\|F\|^2$ by (K3); and
$\frac1N\sum_i\Ex_y\sum_x|\bar F|^2\le\frac{N}{N-k}k\|\bar F\|^2\le2k\|F\|^2$. The prefactor $N_{\rm bad}/N$ is at most $CN^{-\delta}\log N$.
\end{proof}

\subsection{Proof of Theorem~\ref{thm:gap}}
Let $\lambda_1=2-2\cos(2\pi/n)$ be the smallest nonzero eigenvalue of the nearest-neighbour Laplacian of the torus $V$. For each $(i,y)$ and $\epsilon=N^{-\delta/8}$,
\[
(1-\epsilon)\sum_{\rm good}|g|^2-\epsilon^{-1}N|m_{i,y}|^2\le\sum_V|\check g-m_{i,y}|^2\le(1+\epsilon)\sum_V|\tilde g-m_{i,y}|^2+(1+\epsilon^{-1})\sum_V|\check g-\tilde g|^2,
\]
and $\sum_V|\tilde g-m_{i,y}|^2\le\lambda_1^{-1}\sum_j\sum_x|\tilde g(x+e_j)-\tilde g(x)|^2$. Apply $\frac1N\sum_i\Ex_y$ and insert Lemma~\ref{lem:goodmass}, Lemma~\ref{lem:mean}, (K1) and (K2):
\[
\big(1-CN^{-\delta/8}\log^2\!N\big)\,k\|F\|^2\le\frac{1+CN^{-\delta/8}}{\lambda_1}\cdot\frac{5N}{\vartheta^\chi_\rho\varpi |\Bs|}\,\E(F).
\]
Since $\lambda_1=(1+O(N^{-1}))4\pi^2/N$ and $4\pi^2/5=(\pi-1)\kappa$,
\[
\E(F)\ge(1-o(1))\,(\pi-1)|\Bs|\vartheta^\chi_\rho\varpi \frac{\kappa k}{N^2}\|F\|^2 .
\]
By Definition~\ref{def:theta} and Lemma~\ref{lem:chi}, choosing $\rho$, then $q_0,m_0$, then $\ell$ makes the constant at least $1-\varepsilon/2$; then take $N$ large.\qed

\section{The eigenvalue count and the sum (U1)}
Parameters and notation as in \S6; in particular ``good'' and ``bad'' refer to \S6.2, and piece $i$ is called bad in a state if $x_i$ is a bad site for
$(i,y)$, $y$ the placement of the other pieces.
\subsection{No clustering away from the blank}
\begin{lemma}\label{lem:unatt}
Let $k\le N^{1-\delta}$ and $F\in\cL_k$ be $A$-low. For $N$ large,\quad $\Ex\big[|F|^2\,\#\{\text{bad pieces}\}\big]\le N^{-\delta/5}\,k\,\|F\|^2$.
\end{lemma}
\begin{proof}
If piece $i$ is bad then (0) $\nu_{R'}(x_i)\ge1$, or (p) $\nu_p(x_i)\ge p^2/M_0$ for some power of two $p\ge p_1$ (as $\bar q(x_i)>p_1$ implies $q(x_i)>p_1$). There are at most $\log_2N$ scales.
\emph{Cutoffs.} In case (0) let $\Theta_i=\mathbf 1\{\nu_{R'}(x_i)\ge1\}$. In case (p) let $n_i=\sum_{j\ne i}\varsigma(|x_j-x_i|/p)$, with $\varsigma$ as in \S6.3, and
$\Theta_i=\min\{1,(2M_0n_i/p^2-1)_+\}$. Then $0\le\Theta_i\le1$, $\Theta_i=1$ on the event, and $\Theta_i\ne0$ implies $\nu_{2p}(x_i)\ge p^2/(2M_0)$.

\emph{Fibre norms.} Apply Lemma~\ref{lem:fibre} to $G=F\Theta_i$ with a fixed $r_0\in\Bs$ and average over $r$:
\begin{equation}\label{eq:fib}
\Ex|F\Theta_i|^2\le2\,\Ex\big[|F\Theta_i|^2\,\big|\,b-x_i=r_0\big]+10C_1N\log N\cdot\E(F\Theta_i).
\end{equation}
\emph{First term, summed over $i$.} It equals $2(N-1)\Ex[|F\Theta_i|^2\mathbf 1\{b-x_i=r_0\}]$; on the support piece $i$ is attached and $\nu_{2p}(x_i)\ge p^2/(2M_0)$ (resp.\ $\nu_{R'}(x_i)\ge1$).
By Markov and Proposition~\ref{prop:noncluster} the sum over $i$ is at most $2N\cdot\frac{2M_0}{p^2}A_{2p}(F)\le CN^{-\delta/4}N\,\mathrm{att}(F)\le CN^{-\delta/4}k\|F\|^2$.

\emph{Second term.} From $|\Theta_i|\le1$, $\E(F\Theta_i)\le2\E(F)+\frac15\sum_e\Ex[|F|^2|\Theta_i\circ T_e-\Theta_i|^2]$; the first part summed over $i$ contributes
$CN\log N\cdot k\E(F)\le CAk^2N^{-1}\log N\|F\|^2$ to \eqref{eq:fib}. A move changes $\Theta_i$ only if it moves a piece $l$, which is then attached (the blank is adjacent to it). In case (0),
$|\Delta\Theta_i|\le1$ and a change requires $\nu_{R'+1}(x_l)\ge1$, for at most $(2R'+3)^2$ indices $i$. In case (p): if $l\ne i$ then $|\Delta n_i|\le1/p$, $|\Delta\Theta_i|\le2M_0/p^3$, and at most
$\nu_{2p+1}(x_l)+1\le Cp^2$ indices $i$ are affected, so that $\sum_{i\ne l}|\Delta\Theta_i|^2\le CM_0^2p^{-4}\le C$; if $l=i$ then $|\Delta\Theta_i|\le1$. In all cases a nonzero change requires
$\nu_{5p}(x_l)\ge p^2/(2M_0)$ (resp.\ $\nu_{R'+1}(x_l)\ge1$) with $l$ attached: if $\Theta_i\ne0$ before or after the move, then more than $p^2/(2M_0)$ pieces lie within $2p$ of $x_i$, and they and $x_i$ lie
within $4p+2$ of $x_l$. So by Markov and Proposition~\ref{prop:noncluster}, $\sum_i\sum_e\Ex[|F|^2|\Delta\Theta_i|^2]\le CN^{-\delta/4}\mathrm{att}(F)\le CN^{-\delta/4}kN^{-1}\|F\|^2$, contributing
$C\log N\cdot N^{-\delta/4}k\|F\|^2$ to \eqref{eq:fib}. Summing over the scales, $\Ex[|F|^2\#\{\text{bad}\}]\le C\log^2\!N(N^{-\delta/4}+AkN^{-1})k\|F\|^2$.
\end{proof}

\subsection{Comparison with independent pieces}
Let $\mathcal T$ be the space of functions $w$ on $V^k$ with $\|w\|_{\mathcal T}^2=\frac{1}{N(N)_{k-1}}\sum_{V^k}|w|^2$. On $\mathcal T$ let $-\Delta_i$ be the nearest-neighbour Laplacian of the torus acting in the $i$-th
coordinate, with eigenvalues $s(2\pi p/n)$, $p\in\Z_n^2$, and for $A'>0$
\[
B=\sum_{i=1}^kB_i,\qquad B_i=\frac{\kappa}{4\pi^2N}\min\Big(-\Delta_i,\frac{4\pi^2A'}N\Big).
\]
The $B_i$ commute. On the subspace $\mathcal T^\circ$ of functions with mean zero in each coordinate, the eigenvalues of $B$ with multiplicity are
\[
\mu(p_1,\dots,p_k)=\frac\kappa{N^2}\sum_{i=1}^k\min(|p_i|_*^2,A'),\qquad p_i\in\Z_n^2\setminus\{0\},\quad|p|_*^2:=\frac{N}{4\pi^2}s(2\pi p/n).
\]
For a self-adjoint operator $T$ let $\mathcal N_T(\lambda)$ be the number of eigenvalues $\le\lambda$.
\begin{theorem}[count]\label{thm:count}
Fix $\varepsilon,\delta\in(0,1)$ and $1\le A\le A'$. There is $N_0$ such that for $N\ge N_0$, $k\le N^{1-\delta}$ and $\lambda\le A\kappa k/N^2$:
\[
\mathcal N_{H|\cL_k^\circ}(\lambda)\ \le\ \mathcal N_{B|\mathcal T^\circ}\big((1+\varepsilon)\lambda\big).
\]
\end{theorem}
\begin{proof}
Choose the parameters $\rho,m_0,\ell$ of \S6 so that $\theta:=(\pi-1)|\Bs|\vartheta^\chi_\rho\varpi \ge1-\varepsilon/8$. Let $\mathcal S\subset\cL_k^\circ$ be the spectral subspace of $H$ for $[0,\lambda]$; every $F\in\mathcal S$ is
$A$-low. For $F\in\mathcal S$ let $w=JF\in\mathcal T$ be equal to $\bar F$ on injective tuples and $0$ elsewhere. As in the proof of Lemma~\ref{lem:mean}, $w\in\mathcal T^\circ$. $J$ is linear.

\emph{(a)} $\|w\|_{\mathcal T}^2=\frac{(N)_k}{N(N)_{k-1}}\|\bar F\|^2\ge(1-k/N)(\|F\|-\|F-\bar F\|)^2\ge(1-C\sqrt{Ak/N})\|F\|^2$ by Lemma~\ref{lem:capture}.

\emph{(b)} Regard $\tilde g_i=(\tilde g_{i,y})_y$ as an element of $\mathcal T$ (zero when $y$ is not injective). By (K1),
\[
\sum_i\langle\tilde g_i,(-\Delta_i)\tilde g_i\rangle_{\mathcal T}=\Big\langle\!\!\Big\langle\sum_j|\tilde g(x+e_j)-\tilde g(x)|^2\Big\rangle\!\!\Big\rangle\le(1+o(1))\frac{4\pi^2N}{\kappa\,\theta}\E(F).
\]
\emph{(c)} $\sum_i\|\tilde g_i-w\|_{\mathcal T}^2=\langle\!\langle|\tilde g-w|^2\rangle\!\rangle\le\varepsilon_2k\|F\|^2$ with $\varepsilon_2=\varepsilon_2(N)\to0$. Indeed
$|\tilde g-w|^2\le3|\tilde g-\check g|^2+3\cdot\mathbf 1_{\rm good}|g-\bar F|^2+6\cdot\mathbf 1_{\rm bad}(|\check g|^2+|w|^2)$; the first three contributions are bounded by (K2), Lemma~\ref{lem:blank} and (K3),
and $\langle\!\langle\mathbf 1_{\rm bad}|w|^2\rangle\!\rangle\le\Ex[|\bar F|^2\#\{\text{bad}\}]\le2\Ex[|F|^2\#\{\text{bad}\}]+2k\|F-\bar F\|^2$, bounded by Lemmas~\ref{lem:unatt} and~\ref{lem:capture}.

\emph{(d)} Since $0\le B_i\le\kappa A'/N^2$ and $B_i\le\frac{\kappa}{4\pi^2N}(-\Delta_i)$, for any $\varepsilon_3>0$
\[
\langle w,B_iw\rangle_{\mathcal T}\le(1+\varepsilon_3)\frac{\kappa}{4\pi^2N}\langle\tilde g_i,(-\Delta_i)\tilde g_i\rangle_{\mathcal T}+(1+\varepsilon_3^{-1})\frac{\kappa A'}{N^2}\|w-\tilde g_i\|_{\mathcal T}^2 .
\]
Summing over $i$ and using (b), (c): $\langle w,Bw\rangle_{\mathcal T}\le(1+\varepsilon_3)(1+o(1))\theta^{-1}\E(F)+(1+\varepsilon_3^{-1})\varepsilon_2A'\kappa kN^{-2}\|F\|^2$. If $\mathcal S\ne0$ then
$\lambda\ge(1-\varepsilon)\kappa k/N^2$ by Theorem~\ref{thm:gap}, and $\E(F)\le\lambda\|F\|^2$ on $\mathcal S$; with (a), for $\varepsilon_3=\varepsilon/8$ and $N$ large,
$\langle w,Bw\rangle_{\mathcal T}\le(1+\varepsilon)\lambda\|w\|_{\mathcal T}^2$ for all $w\in J\mathcal S$. By (a) $J$ is injective on $\mathcal S$, so $J\mathcal S\subset\mathcal T^\circ$ has dimension $\dim\mathcal S$, and by the min--max principle $B|\mathcal T^\circ$
has at least $\dim\mathcal S$ eigenvalues $\le(1+\varepsilon)\lambda$.
\end{proof}
\begin{remark}
The bounds (a)--(c) are used for each $F\in\mathcal S$ separately; the maps $F\mapsto\tilde g_i$ need not be linear, since min--max is applied to $J$ only.
\end{remark}
\begin{remark}[numerical check, $k=2$]
For $n=5,6,7$ all eigenvalues of $H$ on $\cL_2^\circ$ were computed (by blocks of total momentum, of dimension $(N-1)(N-2)$) and compared, in increasing order, with the sums $\gamma(p_1)+\gamma(p_2)$,
$p_1,p_2\ne0$, of the exact lowest one-tile eigenvalues in each momentum. Among the sums up to $6\gamma_{\min}$ ($272$, $208$, $192$ of them) the ratio of the $j$-th eigenvalue to the $j$-th sum lies in
$[0.848,1.058]$, $[0.867,1.037]$, $[0.904,1.032]$ respectively, and the least eigenvalue on $\cL_2^\circ$ is $0.918$, $0.942$, $0.957$ times $2\gamma_{\min}$. So on these very small boards the count of the theorem
holds with $\varepsilon\approx0.18,\ 0.15,\ 0.11$, decreasing in $n$. This is a consistency check only; the boards are far too small to test the asymptotic statement.
\end{remark}

\subsection{The sum (U1)}
\begin{corollary}\label{cor:U1}
For every $\varepsilon_0\in(0,1)$ and $\delta\in(0,1)$, at $t\ge(1+\varepsilon_0)t_*$:\quad $\displaystyle\sum_{1\le k\le N^{1-\delta}}\binom Mk\mathrm{Tr}^+_{\cL_k^\circ}P^{2t}\to0$.
\end{corollary}
\begin{proof}
Take $A=4$, $A'=5$, $\varepsilon=\varepsilon_0/4$ in Theorem~\ref{thm:count}. Let $\lambda_1\le\lambda_2\le\cdots$ be the eigenvalues of $H$ on $\cL_k^\circ$ and $\mu_1\le\mu_2\le\cdots$ those of $B$ on $\mathcal T^\circ$. The theorem gives
$\lambda_j\ge\mu_j/(1+\varepsilon)$ whenever $\lambda_j\le4\kappa k/N^2$. A positive eigenvalue $1-\lambda_j$ of $P$ is at most $e^{-\lambda_j}$, so with $2t\kappa/N^2\ge(1+\varepsilon_0)\log N$,
\[
\mathrm{Tr}^+_{\cL_k^\circ}P^{2t}\le\sum_je^{-2t\mu_j/(1+\varepsilon)}+(N)_{k+1}e^{-8t\kappa k/N^2}\le\Big(\sum_{p\ne0}N^{-\frac{1+\varepsilon_0}{1+\varepsilon}\min(|p|_*^2,5)}\Big)^k+N^{k+1}N^{-4k}.
\]
Since $2-2\cos\theta\ge4\theta^2/\pi^2$ on $[-\pi,\pi]$, $|p|_*^2\ge\frac4{\pi^2}|p|_2^2$, so at most $C$ frequencies have $|p|_*^2<5$; the four smallest have $|p|_*^2\ge1-\pi^2/(3N)$ and all others have $|p|_*^2\ge2-O(1/N)$.
Hence the inner sum is at most $4N^{-(1+\varepsilon_0/2)}(1+o(1))+CN^{-2}+N\cdot N^{-5}\le5N^{-1-\varepsilon_0/2}$, and
\[
\binom Mk\mathrm{Tr}^+_{\cL_k^\circ}P^{2t}\le\Big(\frac{eN}k\Big)^k\big(5N^{-1-\varepsilon_0/2}\big)^k+N^{2k+1-4k}\le\Big(\frac{5e}{k}N^{-\varepsilon_0/2}\Big)^k+N^{-k}.
\]
The sum over $k\ge1$ is $O(N^{-\varepsilon_0/2})$.
\end{proof}

\section{Large depth, near-columns, and the upper bound}
In this section we work on $L^2(\cY)$. For $b\in V$ let $\cY_b=\{\eta:b(\eta)=b\}$ (the \emph{fibre} over $b$) and $F(b)=F|_{\cY_b}$, with $\|F(b)\|^2$ the average of $|F|^2$ over $\cY_b$; thus
$\|F\|^2=\frac1N\sum_b\|F(b)\|^2$ and, each $T_e$ being a bijection $\cY_b\to\cY_{b+e}$,
\begin{equation}\label{eq:fibenergy}
\E(F)=\frac1{10N}\sum_{b,e}\|F(b+e)\circ T_e-F(b)\|^2 .
\end{equation}
$\mathrm{Sym}(V\setminus\{b\})$ acts on $\cY_b$ by permuting the contents of cells, commuting with the relabelling action of $S_M$; $L^2(\cY_b)$ is the regular bimodule, so the
$\lambda$-isotypic components for the two actions coincide. Let $g=\frac15(2-2\cos\frac{2\pi}n)$ be the gap of the lazy walk of the blank; $gN/\kappa\to\pi-1$.

\subsection{Character ratios}
For $\mu\vdash t$ let $r_2(\mu)$, $r_3(\mu)$ be the values of $\chi^\mu/\dim\mu$ on a transposition and on a 3-cycle, and $d(\mu)=t-\max(\mu_1,\mu_1')$. Recall
$r_2(\mu)=\binom t2^{-1}\sum_\square c(\square)$ and $r_3(\mu)=3\big(\sum_\square c(\square)^2-\binom t2\big)/(t(t-1)(t-2))$, $c$ the content; $r_2(\mu')=-r_2(\mu)$, $r_3(\mu')=r_3(\mu)$.
\begin{lemma}\label{lem:char}
For all $\mu\vdash t$, $t\ge6$:\quad $1-r_3(\mu)\ge c_3\,d(\mu)/t$ with $c_3=\frac12$. Moreover $1-r_2(\mu)\le5k/t$ if $\mu_1=t-k$ and $t\ge5$.
\end{lemma}
\begin{proof}
Let $d=d(\mu)$ and $\delta_c$ the number of boxes of content $c$. \emph{A bound for all $\mu$.} The sequence $\delta_1,\delta_2,\dots,\delta_{\mu_1-1}$ is nonincreasing and $c^2$ is increasing, so (if $\mu_1\ge2$) by
Chebyshev's sum inequality $\sum_{c>0}c^2\delta_c\le\frac1{\mu_1-1}\sum_{c=1}^{\mu_1-1}c^2\cdot\sum_{c>0}\delta_c=\frac{\mu_1(2\mu_1-1)}6\sum_{c>0}\delta_c$, and likewise for $c<0$ with $\mu_1'$. Hence
$\sum_\square c(\square)^2\le\frac13(t-d)^2\,t$, and
\[
1-r_3(\mu)\ \ge\ \frac{(t-1)(t-2)+\frac32(t-1)-(t-d)^2}{(t-1)(t-2)}=\frac{d(2t-d)-\frac32t+\frac12}{(t-1)(t-2)}\ \ge\ \frac{d-\frac32}{t} ,
\]
which is at least $d/(2t)$ if $d\ge3$. \emph{Small depth.} Let $d\le t/3$ and, replacing $\mu$ by $\mu'$ if necessary, $\mu_1=t-d$. Since $3\sum_{c=0}^{u-1}c^2$ equals $t(t-1)(t-2)+\frac32t(t-1)$ for $u=t$,
$1-r_3(\mu)=3\big[\sum_{c=t-d}^{t-1}c^2-\sum_{\square\notin\text{row }1}c(\square)^2\big]/(t(t-1)(t-2))$. The first sum is at least $d(t-d)^2$, and outside the first row $|c(\square)|\le d$, so
$1-r_3\ge3d[(t-d)^2-d^2]/t^3=3d(t-2d)/t^2\ge d/t$. As $t\ge6$, the two cases cover all $\mu$.
For $r_2$: the first row contributes $\binom{t-k}2$ and the other $k$ boxes have content $\ge-k$, so $\binom t2(1-r_2)\le\binom t2-\binom{t-k}2+k^2\le kt+k^2\le2kt$.
\end{proof}

\subsection{Lossy comparisons}
Let $K_3$ (resp.\ $K_2$) act on each fibre $\cY_b$ as the average over all 3-cycles (resp.\ transpositions) of $\mathrm{Sym}(V\setminus\{b\})$.
\begin{proposition}\label{prop:lossy}
(i) $I-K_3\le C_5N\,H$. Hence on $L^2_\lambda$: $H\ge(1-r_3(\lambda))/(C_5N)\ge b_0\kappa\,d(\lambda)/N^2$ with $b_0=c_3/(C_5\kappa)$.\\
(ii) If $n$ is odd, $I+K_2\le C_5N(P+\frac35)$ and $I-K_2\le C_5NH$; hence every eigenvalue $\beta$ of $P$ on $L^2_\lambda$ satisfies $\beta\le1-(1-r_2(\lambda))/(C_5N)$.
\end{proposition}
\begin{proof}
(i) For cells $u,v,w\ne b$, Lemma~\ref{lem:3cycle} gives a closed word of length $L\le C_0(n+1)$ from $b$ with effect the 3-cycle, depending only on the positions relative to $b$. By
Lemma~\ref{lem:telescope} (summing over all $b$ translates the route), $\sum_b\|F(b)\circ c-F(b)\|^2\le L^2\max_e\sum_b\|F(b+e)\circ T_e-F(b)\|^2$; averaging over 3-cycles and using
\eqref{eq:fibenergy}, $2\langle F,(I-K_3)F\rangle\le10L^2\E(F)$. $K_3$ is central on each fibre and equals $r_3(\lambda)$ on $L^2_\lambda$; apply Lemma~\ref{lem:char} with $t=M$.

(ii) By Lemma~\ref{lem:oddword}, for $u,v\ne b$ there is a closed word $w$ of odd length $L\le C_0n$ with effect the transposition $\tau_{uv}$. Put $A_l=F(b_l)\circ T_{e_l}+F(b_{l-1})$ along its route. Since $L$ is
odd, telescoping with alternating signs gives $\|F(b)\circ\tau_{uv}+F(b)\|\le\sum_l\|A_l\|$, hence as in (i)
$2\langle F,(I+K_2)F\rangle\le L^2\cdot\frac1N\sum_{b,e}\|F(b+e)\circ T_e+F(b)\|^2=10L^2\langle F,(P+\tfrac35)F\rangle$, because
$\frac1{10N}\sum_{b,e}\|F(b+e)\circ T_e+F(b)\|^2=\frac1{10}\sum_e\|T_eF+F\|^2=\langle F,(\frac85-H)F\rangle$. This is the first inequality; on $L^2_\lambda$ it says
$\beta\ge-\frac35+(1+r_2(\lambda))/(C_5N)$. Multiplication by $\mathrm{sgn}$ maps $L^2_\lambda$ onto $L^2_{\lambda'}$ and, as $\mathrm{sgn}\circ T_e=-\mathrm{sgn}$, conjugates $P$ to $\frac25-P$; applying the lower bound on
$L^2_{\lambda'}$ and $r_2(\lambda')=-r_2(\lambda)$ gives the upper bound on $L^2_\lambda$, equivalently $I-K_2\le C_5NH$.
\end{proof}

\subsection{Regions, depths, and their transport}
Let $m\ge4$ be an integer, $a=\lceil n/\sqrt m\rceil$, and choose a grid of rectangular \emph{regions} $B_1,\dots,B_{m'}$ with sides between $a$ and $2a$, separated by \emph{corridors} of width one, covering the torus; then
$m'\le m$ and the corridors contain $R_c\le4n\sqrt m$ cells. We also use the translates of this grid by $z\in V$. For $b\in V$ put $S_j(b)=B_j\setminus\{b\}$, $s_j=|B_j|$, and let $D_j(b)$ be the operator on $L^2(\cY_b)$ equal to
$d(\mu)$ on the $\mu$-isotypic component of $\mathrm{Sym}(S_j(b))$. The $D_j(b)$, $1\le j\le m'$, commute with one another and with $S_M$.
\begin{lemma}\label{lem:transport}
Let $b\in V$, $e\in\mathbb E$. (i) If $b,b+e\in B_j$ or $b,b+e\notin B_j$, then $D_j(b+e)$ and $D_j(b)$ are intertwined by $T_e$: $(D_j(b+e)\Phi)\circ T_e=D_j(b)(\Phi\circ T_e)$ for $\Phi\in L^2(\cY_{b+e})$.
(ii) If exactly one of $b,b+e$ lies in $B_j$, the operator $\Phi\circ T_e\mapsto(D_j(b+e)\Phi)\circ T_e$ on $L^2(\cY_b)$ commutes with $D_j(b)$ and differs from it by an operator with spectrum in $\{-1,0,1\}$.
\end{lemma}
\begin{proof}
Let $\tau$ be the bijection $V\setminus\{b+e\}\to V\setminus\{b\}$ which is the identity except $\tau(b)=b+e$; then $T_e\eta=\eta\circ\tau$ on $\cY_b$, and the action of $\pi\in\mathrm{Sym}(V\setminus\{b+e\})$ on $\cY_{b+e}$ corresponds under $T_e$ to
the action of $\tau\pi\tau^{-1}$ on $\cY_b$. So the pulled-back operator is the depth operator of $\mathrm{Sym}(\tau S_j(b+e))$. In case (i) $\tau S_j(b+e)=S_j(b)$. In case (ii) the two sets differ by one cell and one contains the
other; restricting from $S_t$ to $S_{t-1}$ removes a box, and the depth drops by $0$ or $1$.
\end{proof}
\begin{lemma}[excited regions repel the blank]\label{lem:repel}
Let $W(b)=D_j(b)/s_j$ if $b\in B_j$, $W(b)=0$ on corridors, and $\langle F,WF\rangle=\frac1N\sum_b\langle F(b),W(b)F(b)\rangle$. Then $\langle F,WF\rangle\le C_6(N/m)\,\E(F)$ for $n\ge n_0(m)$.
\end{lemma}
\begin{proof}
Let $K_j(b)$ be the average over 3-cycles of $\mathrm{Sym}(S_j(b))$. By Lemma~\ref{lem:char} (regions have at least $7$ cells), $D_j(b)/s_j\le c_3^{-1}(I-K_j(b))$. A 3-cycle $c$ of cells of $S_j(b)$ is determined by $b$ and the
triple $\mathbf u_c$ of positions relative to $b$, all of norm at most $2a$; it is the effect of a closed word of length $L\le C_0(2a+1)$ which depends only on $\mathbf u_c$ (Lemma~\ref{lem:3cycle}) and whose route stays within $2a+2$ of $b$.
Fix $j$ and a relative triple. Summing the telescoping inequality over the $b\in B_j$ for which the triple lies in $S_j(b)$ translates the route, so each pair $(b',e)$ is used at most once for each step of the word:
$\sum_b\|F(b)\circ c-F(b)\|^2\le L^2\sum_{b'\in B_j^+}\sum_e\|F(b'+e)\circ T_e-F(b')\|^2$, where $B_j^+$ is the $(2a+2)$-neighbourhood of $B_j$. There are at most $(4a+1)^6$ relative triples, and $S_j(b)$ has at least
$\frac13(a^2-1)(a^2-2)(a^2-3)\ge a^6/6$ 3-cycles, so averaging over the 3-cycles costs a factor at most $6\cdot5^6$:
\[
\sum_{b\in B_j}2\langle F(b),(I-K_j(b))F(b)\rangle\le C\,L^2\sum_{b'\in B_j^+}\sum_e\|F(b'+e)\circ T_e-F(b')\|^2 .
\]
Each $b'$ lies in $B_j^+$ for at most $C$ regions $j$, since the regions have sides at least $a$. Summing over $j$ and using \eqref{eq:fibenergy}, $\langle F,WF\rangle\le C\,L^2\,\E(F)$, and $L^2\le Ca^2\le CN/m$.
\end{proof}
\begin{lemma}[Pieri count]\label{lem:pieri}
For $\lambda\vdash M$ let $c_m(\lambda)=\max_{h+v=m}\big[\sum_{i\le h}\lambda_i+\sum_{i\le v}\lambda_i'\big]$ and $\varrho_m(\lambda)=M-c_m(\lambda)$. Fix $b$. If $\bigotimes_j\mu_j$ is a constituent of the restriction of $V_\lambda$ to
$\prod_j\mathrm{Sym}(S_j(b))$, then $\sum_jd(\mu_j)\ge\varrho_m(\lambda)-R_c$.
\end{lemma}
\begin{proof}
By Frobenius reciprocity $V_\lambda$ is a constituent of the induction to $S_M$ of $\bigotimes_j\mu_j$ tensored with the regular representation on the at most $R_c$ corridor cells. Each $\mu_j$ is a constituent of the induction from
$S_{t_j}\times S_{d_j}$ of (trivial or sign)$\otimes$(regular), $t_j=\max(\mu_{j,1},\mu_{j,1}')$, $d_j=d(\mu_j)$. By Pieri's rule $\lambda$ is obtained from a diagram with $D\le\sum_jd_j+R_c$ boxes by adding $m'$ horizontal or vertical
strips. If $h$ are horizontal and $v$ vertical they contain at most $h$ boxes in each column and $v$ in each row of $\lambda$, hence at most $\sum_{i\le h}\lambda_i+\sum_{i\le v}\lambda'_i\le c_{m'}(\lambda)\le c_m(\lambda)$ boxes. So $M-D\le c_m(\lambda)$.
\end{proof}

\subsection{The gap of sectors with a large core}
\begin{theorem}\label{thm:dense}
Let $0<c<\frac15$, $m=\lceil N^c\rceil$, and $c'>0$. Uniformly over $\lambda\vdash M$ with $\varrho=\varrho_m(\lambda)\ge c'N^{1-c/2}$ and over $F\in L^2_\lambda$,
\[
\E(F)\ge(1-o(1))\,\frac{\varrho}{N}\,g\,\|F\|^2\qquad(N\to\infty).
\]
\end{theorem}
\begin{proof}
Let $q=\varrho/N$, fix $\varepsilon\in(0,1)$, and assume $\|F\|=1$ and $\E(F)\le qg$. Let $\Delta=\lceil\varepsilon\varrho/m\rceil$ and, for an offset $\theta\in\{0,\dots,\Delta-1\}$, $\beta(d)=\lfloor(d+\theta)/\Delta\rfloor$. A \emph{class} is a tuple
$\mathbf c=(\beta_1,\dots,\beta_{m'})$; let $\Pi_{\mathbf c}(b)$ be the joint spectral projection of $(D_j(b))_j$ onto $\{\beta(D_j(b))=\beta_j\ \forall j\}$ and $\varphi_{\mathbf c}(b)=\|\Pi_{\mathbf c}(b)F(b)\|$, so $\sum_{\mathbf c}\frac1N\sum_b\varphi_{\mathbf c}(b)^2=1$. Let
$\E_{\rm bl}(\varphi)=\frac1{10N}\sum_{b,e}|\varphi(b+e)-\varphi(b)|^2\ge g\,\mathrm{Var}(\varphi)$, the variance being over uniform $b\in V$.

\emph{Step 1 (fibre norms).} Call an edge $(b,b+e)$ \emph{crossing} if exactly one end is a corridor cell; it then borders exactly one region $j$. On a non-crossing edge Lemma~\ref{lem:transport}(i) gives
$(\Pi_{\mathbf c}(b+e)\Phi)\circ T_e=\Pi_{\mathbf c}(b)(\Phi\circ T_e)$, hence $|\varphi_{\mathbf c}(b+e)-\varphi_{\mathbf c}(b)|\le\|\Pi_{\mathbf c}(b)(F(b+e)\circ T_e-F(b))\|$, and the squares sum over $\mathbf c$ to $\|F(b+e)\circ T_e-F(b)\|^2$. On a crossing
edge let $\Lambda(b)$ be the spectral projection of $D_j(b)$ onto depths $d$ with $d+\theta\equiv-1$ or $0\pmod\Delta$. By Lemma~\ref{lem:transport}(ii) the pulled-back class projection $\tilde\Pi_{\mathbf c}$ commutes with $\Pi_{\mathbf c}(b)$ and
differs from it only on the range of $\Lambda(b)$, so
$|\varphi_{\mathbf c}(b+e)-\varphi_{\mathbf c}(b)|\le\|\tilde\Pi_{\mathbf c}(F(b+e)\circ T_e-F(b))\|+\|\tilde\Pi_{\mathbf c}\Lambda(b)F(b)\|+\|\Pi_{\mathbf c}(b)\Lambda(b)F(b)\|$. Therefore, for every $\epsilon>0$,
\[
\sum_{\mathbf c}\E_{\rm bl}(\varphi_{\mathbf c})\le(1+\epsilon)\E(F)+\frac{4(1+\epsilon^{-1})}{10N}\sum_{\text{crossing }(b,e)}\|\Lambda(b)F(b)\|^2 .
\]
Average over $\theta$ and over the translates of the grid: a given depth lies in the range of $\Lambda$ for $2$ of the $\Delta$ offsets, and a given cell is an end of a crossing edge for at most a fraction $8/a$ of the translates. So for some
choice of offset and translate the last term is at most $C\epsilon^{-1}/(\Delta a)\le C\epsilon^{-1}\varepsilon^{-1}m^{3/2}/(\varrho\sqrt N)$. Fix that choice.

\emph{Step 2 (weights).} For a class $\mathbf c$ let $d^-_j(\mathbf c)=\max(\Delta\beta_j-\theta,0)$, so that $D_j(b)\ge d^-_j(\mathbf c)$ on the range of $\Pi_{\mathbf c}(b)$, and $w_{\mathbf c}(b)=d^-_j(\mathbf c)/s_j$ for $b\in B_j$, $w_{\mathbf c}=0$ on corridors; $0\le w_{\mathbf c}\le1$.
Then $Z:=\sum_{\mathbf c}\frac1N\sum_bw_{\mathbf c}(b)\varphi_{\mathbf c}(b)^2\le\langle F,WF\rangle\le C_6(N/m)\E(F)$ by Lemma~\ref{lem:repel}. If $\Pi_{\mathbf c}(b)F(b)\ne0$ for some $b$, Lemma~\ref{lem:pieri} and $d_j^-\ge d_j-\Delta$ give
$\sum_jd_j^-(\mathbf c)\ge\varrho-R_c-m\Delta$; as $B_j$ has $s_j$ cells, $\bar w_{\mathbf c}:=\frac1N\sum_bw_{\mathbf c}(b)\ge(\varrho-R_c-m\Delta)/N$.

\emph{Step 3 (scalar inequality).} For such a class write $\psi=\varphi_{\mathbf c}$, $w=w_{\mathbf c}$, $X=\overline{\psi^2}$, $Y=\overline{w\psi^2}$ (bars are averages over $b$). By Cauchy--Schwarz and $(1-w)^2\le1-w$,
$\bar\psi\le\overline{\psi(1-w)}+\overline{\psi w}\le\sqrt{(1-\bar w)X}+\sqrt{\bar wY}$, hence
\[
\mathrm{Var}(\psi)=X-\bar\psi^2\ge\bar wX-2\sqrt{XY}-Y .
\]
Summing over classes, with $\sum X=1$, $\sum Y=Z$ and $\sum\sqrt{XY}\le\sqrt Z$:\quad $\sum_{\mathbf c}\mathrm{Var}(\varphi_{\mathbf c})\ge\min_{\mathbf c}\bar w_{\mathbf c}-2\sqrt Z-Z$.

\emph{Step 4 (conclusion).} By Steps 1--3 and $\E(F)\le qg$,
\[
g\Big[\frac{\varrho-R_c-m\Delta}{N}-2\sqrt{C_6\tfrac Nmqg}-C_6\tfrac Nmqg\Big]\le(1+\epsilon)\E(F)+\frac{C\,m^{3/2}}{\epsilon\,\varepsilon\,\varrho\sqrt N}.
\]
Relative to $qg$ the error terms are: $R_c/\varrho\le4n\sqrt m/\varrho$; $m\Delta/\varrho\le2\varepsilon$; $2\sqrt{C_6Ng/(mq)}\le C/\sqrt{mq}$ and $C/m$ (as $gN\le8$); and $Cm^{3/2}N^{3/2}/(\epsilon\varepsilon\varrho^2)$. With $m=\lceil N^c\rceil$ and
$\varrho\ge c'N^{1-c/2}$ these are $O(N^{c-1/2})$, $2\varepsilon$, $O(N^{-c/4})$, and $O(N^{(5c-1)/2})$, so all tend to $0$ except $2\varepsilon$, because $c<\frac15$. Let $N\to\infty$, then $\epsilon,\varepsilon\to0$.
\end{proof}
\begin{remark}
In an earlier version (Notes~6 and~9) the middle error term was estimated as if $q$ were bounded below, and the theorem was claimed for $m\le\log N$ and cores $\varrho\ge N^{3/4+\eta}$. That is wrong for $q\to0$: the argument needs
$mq\to\infty$, i.e.\ regions much smaller than the core. The statement above is the corrected one; the three constraints on $m$ ($mq\to\infty$, $n\sqrt m\ll\varrho$, $m^{3/2}N^{3/2}\ll\varrho^2$) are compatible exactly when $\varrho\gg N^{6/7}$.
\end{remark}

\subsection{Dimensions}
\begin{lemma}\label{lem:entropy}
For every $\lambda\vdash M$ and $m\ge1$:\quad $\log(Nd_\lambda^2)\le2d(\lambda)\log\dfrac{eNm}{d(\lambda)}+(\varrho_m(\lambda)+m^2+1)\log N$\quad(for $d(\lambda)\ge1$).
\end{lemma}
\begin{proof}
Assume $\lambda_1\ge\lambda_1'$ (conjugation preserves $d_\lambda$, $d(\lambda)$, $\varrho_m$). Let $(h,v)$ attain $c_m(\lambda)$; we may assume $h\ge1$, since if $(0,m)$ is optimal then comparing with $(1,m-1)$ gives $\lambda_1\le\lambda_m'\le\lambda_1'\le\lambda_1$, so the first
column is as long as the first row. Split the cells of $\lambda$ into the first $h$ rows, the parts of the first $v$ columns below row $h$, and the rest $\rho_\lambda$, a Young diagram with $|\rho_\lambda|\le M-c_m(\lambda)+hv\le\varrho_m(\lambda)+m^2$. A standard
tableau is increasing along each of these rows and columns, and its restriction to $\rho_\lambda$ is standard after relabelling. So $d_\lambda$ is at most the number of ways of distributing the labels among the $m$ strips and $\rho_\lambda$ times $d_{\rho_\lambda}$.
The largest strip has $M-d(\lambda)$ cells, so the first number is at most $\binom{M}{d(\lambda)}m^{d(\lambda)}\le(eMm/d(\lambda))^{d(\lambda)}$, and $d_{\rho_\lambda}^2\le|\rho_\lambda|!\le N^{|\rho_\lambda|}$.
\end{proof}

\subsection{The sums (U2) and (U3)}
\begin{proposition}\label{prop:U2}
Let $b_0$ be as in Proposition~\ref{prop:lossy} and $0<\delta\le\min(b_0/20,1/20)$. For every $\varepsilon_0\in(0,1)$, at $t\ge(1+\varepsilon_0)t_*$,
\[
\sum_{\lambda:\ d(\lambda)>N^{1-\delta}}Nd_\lambda^2\,\beta_{\max}(\lambda)^{2t}\to0,\qquad\text{and, for $n$ odd,}\quad\sum_{\lambda:\ M-\lambda_1'\le N^{1-\delta}}Nd_\lambda^2\,\beta_{\max}(\lambda)_+^{2t}\to0 .
\]
\end{proposition}
\begin{proof}
\emph{First sum.} Let $m=\lceil N^{2\delta}\rceil$, $d=d(\lambda)>N^{1-\delta}$, $\varrho=\varrho_m(\lambda)$. By Lemma~\ref{lem:entropy}, since $\log(eNm/d)\le3\delta\log N+2$,
$\log(Nd_\lambda^2)\le7\delta\,d\log N+\varrho\log N$ for large $N$ (the term $m^2+1\le N^{4\delta}+2$ is $o(\delta d)$). Recall $2t\kappa/N^2\ge(1+\varepsilon_0)\log N$ and $2tg\ge(1+\varepsilon_0)(\pi-1-o(1))N\log N$ (because $gN/\kappa\to\pi-1$); a positive eigenvalue
$1-\gamma$ contributes at most $e^{-2t\gamma}$.

If $\varrho\le b_0d/2$: by Proposition~\ref{prop:lossy}(i), $2t\gamma\ge(1+\varepsilon_0)b_0d\log N$, and $7\delta d+\varrho\le(\frac7{20}+\frac12)b_0d$; the term is at most $\exp(-\frac3{20}b_0d\log N)$.

If $\varrho>b_0d/2$: then $\varrho\ge\frac{b_0}2N^{1-\delta}$ and Theorem~\ref{thm:dense} applies with $c=2\delta<\frac15$: $2t\gamma\ge(1+\varepsilon_0)(\pi-1-o(1))\varrho\log N$. Since $7\delta d\le\frac7{20}b_0d<\frac7{10}\varrho$ and $\pi-2>1.14$, the
term is at most $\exp(-0.4\,\varrho\log N)$.

In both cases the term is at most $\exp(-c\,b_0N^{1-\delta}\log N)$, and there are at most $e^{C\sqrt N}$ partitions of $M$.

\emph{Second sum.} Let $k=M-\lambda_1'\le N^{1-\delta}$. Then $r_2(\lambda)=-r_2(\lambda')\le-1+5k/M$ by Lemma~\ref{lem:char}, so $1-r_2(\lambda)\ge1$ and by Proposition~\ref{prop:lossy}(ii) $\beta_{\max}(\lambda)\le1-1/(C_5N)$. As
$d_\lambda=d_{\lambda'}\le\binom MkN^{k/2}$, $\log(Nd_\lambda^2)\le4k\log N$, while $2t/(C_5N)\ge N\log N/(2C_5\kappa)$. The number of such $\lambda$ is at most $e^{C\sqrt N}$.
\end{proof}

\subsection{Proof of the upper bound in Theorem~\ref{thm:main}}
Fix $\varepsilon_0$, let $t\ge(1+\varepsilon_0)t_*$, and fix $\delta=\min(b_0/20,1/20)$. By Corollary~\ref{cor:chi2}, $4\|P^t(\eta_0,\cdot)-\pi\|_\TV^2\le\sum_{j\ge1}\beta_j^{2t}$ over the spectrum on $L^2(\cX)$.
Negative eigenvalues contribute at most $N!\,(3/5)^{2t}\to0$. For the positive ones:

\emph{$n$ odd.} $L^2(\cX)=L^2(\cY)=\bigoplus_\lambda L^2_\lambda$. The trivial sector $\lambda=(M)$ consists of functions of the blank and contributes at most $Ne^{-2tg}\to0$. A nontrivial $\lambda$ satisfies exactly one of:
$d(\lambda)>N^{1-\delta}$; or $d(\lambda)\le N^{1-\delta}$ and $\lambda_1\ge\lambda_1'$, i.e.\ $k(\lambda)=d(\lambda)\in[1,N^{1-\delta}]$; or $d(\lambda)\le N^{1-\delta}$ and $\lambda_1<\lambda_1'$. The first and third families are covered by Proposition~\ref{prop:U2}.
The second, grouped by $k$, is covered by Lemma~\ref{lem:grades} and Corollary~\ref{cor:U1}.

\emph{$n$ even.} By Lemma~\ref{lem:evenpairs} the positive spectrum on $L^2(\cX)$ is contained in the union over unordered pairs $\{\lambda,\lambda'\}$ of the positive spectrum on $L^2_\lambda$, where we choose the representative with
$\lambda_1\ge\lambda_1'$. These representatives are the trivial diagram, the near-rows with $k(\lambda)\le N^{1-\delta}$, and diagrams with $d(\lambda)>N^{1-\delta}$; conclude as before.\qed

\section{The lower bound}
The lower bound uses one exact eigenfunction of the full chain, built from the lowest one-tile mode, and the second-moment method.
\subsection{The one-tile mode}
Let $\mathcal G$ be the graph of \S5.1 on $V\setminus\{0\}$, $L_0$ its Laplacian, $G_0$ the pseudo-inverse, $d_1=\delta_{e_1}-\delta_{-e_1}$ and $R_n=\langle d_1,G_0d_1\rangle$. Fix $\theta=(2\pi/n,0)$ and let
$A(\theta)=L_0+V$ be the Hermitian operator on $\C^{V\setminus\{0\}}$ with quadratic form
$\sum_{\{r,r'\}\ \mathrm{n.n.}}|h(r)-h(r')|^2+|e^{i\theta_1}h(-e_1)-h(e_1)|^2+|h(-e_2)-h(e_2)|^2$; thus $V$ is supported on $\{\pm e_1\}$ with $\|V\|\le|\theta|$. For $h$ on $V\setminus\{0\}$ put
$f_h(b,x)=e^{i\theta\cdot x}h(b-x)$, a function in $\cL_1$. A direct computation (as in Lemma~\ref{lem:torusbox}(i)) gives $Hf_h=\frac15f_{A(\theta)h}$.

We use two standard facts about the Green function $G_T$ of the nearest-neighbour Laplacian on the torus $V$, both obtained by integrating the heat kernel, whose first differences have $\ell^1$ norm $O((1+u)^{-1/2})$ and
whose differences in the starting point have $\ell^1$-gradient $O(|x-y|(1+u)^{-1})$ up to time $N$, with exponential decay afterwards:
\begin{equation}\label{eq:green}
\|\nabla G_T(\delta_x-\delta_y)\|_1\le C\log N\ \ (|x-y|\le4),\qquad\|\nabla G_T(\delta_x-N^{-1}\mathbf 1)\|_1\le C\,n ,
\end{equation}
and, as in Lemma~\ref{lem:resist}, $\|G_0\sigma\|_\infty\le C\log N\,\|\sigma\|_1$ for mean-zero $\sigma$ on $\mathcal G$, while $\|G_0d_1\|_\infty\le R_n\le1$.
\begin{lemma}[one-tile mode]\label{lem:onetile}
For $n\ge n_0$ the least eigenvalue $\mu$ of $A(\theta)$ is simple, with an eigenvector $h=1+\mathsf g$, $\sum_r\mathsf g(r)=0$, such that:
\begin{itemize}
\item[(i)] $(N-1)\mu\le|\theta|^2(1-R_n)+C|\theta|^3$, and $R_n=2r_n/(2+r_n)$ with $r_n$ the resistance between $\pm e_1$ in the torus; $r_n\to2-4/\pi$. Hence $\gamma:=\mu/5\le(1+o(1))\kappa/N^2$.
\item[(ii)] $\|\mathsf g\|_\infty\le2|\theta|$.
\item[(iii)] $\sum_{r}\sum_{e\in\mathbb E}|a(r,e)|\le C\log N/n$, where $a(r,e)=e^{-i\theta\cdot x}\big(f_h(T_e(b,x))-f_h(b,x)\big)$ for $b-x=r$ (it depends only on $r$ and $e$).
\item[(iv)] $\sum_{r\ne0}e^{-i\theta\cdot r}h(r)=0$.
\end{itemize}
The function $f=f_h$ satisfies $Pf=(1-\gamma)f$.
\end{lemma}
\begin{proof}
(i) Test $A(\theta)$ on $h_0=1+i\theta_1G_0d_1$. We have $\langle\mathbf 1,A(\theta)\mathbf 1\rangle=s(\theta)$, $A(\theta)\mathbf 1=-i\theta_1d_1+\xi$ with $\|\xi\|_1\le\theta_1^2$, and $\|G_0d_1\|_\infty\le1$. Expanding,
$\langle h_0,A(\theta)h_0\rangle=s(\theta)-2\theta_1^2R_n+\theta_1^2R_n+O(|\theta|^3)$, and $\|h_0\|_2^2\ge N-1$ since $G_0d_1\perp\mathbf 1$. The relation between $R_n$ and $r_n$ is proved as in Lemma~\ref{lem:band}(iii);
$r_n=\frac1N\sum_{q\ne0}|e^{iq_1}-e^{-iq_1}|^2/s(q)$ converges to the corresponding integral, which equals $a(2e_1)/2=2-4/\pi$. Then $1-R_n\to1/(\pi-1)$ and $|\theta|^2=4\pi^2/N$.

(ii) Let $h$ be an eigenvector for $\mu$. If $h=c\mathbf 1+\mathsf g$ with $\mathsf g\perp\mathbf 1$, then $L_0\mathsf g=\phi:=\mu h-Vh$, and $\phi$ has mean zero. Write
$\phi=\frac{\alpha-\beta}2d_1+\sigma$ with $\alpha=\phi(e_1)-\mu h(e_1)$, $\beta=\phi(-e_1)-\mu h(-e_1)$ the values of $-Vh$, and $\sigma$ mean-zero with
$\|\sigma\|_1\le|\alpha+\beta|+2\mu(N-1)\|h\|_\infty$. From the form of $V$, $|\alpha-\beta|\le2|\theta|\,\|h\|_\infty$ and $|\alpha+\beta|\le|\theta||h(e_1)-h(-e_1)|+|\theta|^2\|h\|_\infty$; and $\mu(N-1)\le s(\theta)\le|\theta|^2$. Hence
\[
\|\mathsf g\|_\infty\le\tfrac12|\alpha-\beta|+C\log N\,\|\sigma\|_1\le|\theta|\,\|h\|_\infty+C|\theta|\log N\,(|\theta|\,\|h\|_\infty+\|\mathsf g\|_\infty).
\]
Since $|\theta|\log N\to0$, this forces $c\ne0$ (otherwise $\|\mathsf g\|_\infty\le\frac12\|\mathsf g\|_\infty$), and with $c=1$ gives $\|\mathsf g\|_\infty\le2|\theta|$ for large $n$. The same inequality applied to the difference of two normalised
eigenvectors shows that $\mu$ is simple.

(iii) By (ii), $|\alpha-\beta|\le3|\theta|$ and $\|\sigma\|_1\le C|\theta|^2$. Extend $u=G_0d_1$ (resp.\ $u=G_0\sigma$) to the origin by the average of its four neighbours. Then on the torus $L_Tu$ equals the original source plus
a mean-zero correction supported on $\{\pm e_1,\pm e_2\}$ of size at most $2\max_{|e|=1}|u(e)-u(0)|\le4\|u\|_\infty$. By \eqref{eq:green}, $\|\nabla G_0d_1\|_1\le C\log N$ and
$\|\nabla G_0\sigma\|_1\le Cn\|\sigma\|_1+C\log^2\!N\|\sigma\|_1$. So $\sum_{\rm edges}|\Delta\mathsf g|\le C|\theta|\log N+Cn|\theta|^2\le C\log N/n$. For blank moves not onto the tile, $a(r,e)=h(r+e)-h(r)$; for the four moves onto the tile,
$|a|\le|e^{\pm i\theta_j}h(\mp e_j)-h(\pm e_j)|\le C|\theta|$.

(iv) $f$ and $(b,x)\mapsto e^{i\theta\cdot b}$ are eigenfunctions of the symmetric operator $P$ on $\cL_1$ with eigenvalues $1-\gamma$ and $1-s(\theta)/5$, which differ by (i). Their inner product is $N\sum_re^{-i\theta\cdot r}h(r)$.
\end{proof}
\begin{remark}[numerical check]
Computing the lowest eigenpair of $A(\theta)$ for $n=8,12,16,24,32,48,64$ gives $\gamma N^2/\kappa=1.007,\ 0.997,\ 0.996,\ 0.996,\ 0.997,\ 0.998,\ 0.999$; $\ \|\mathsf g\|_\infty/|\theta|$ between $0.25$ and $0.27$; and
$\big(\sum_{r,e}|a(r,e)|\big)\,n/\log N$ between $11.4$ and $12.0$, increasing slowly and apparently bounded. The sum in (iv) vanishes to rounding error. This is consistent with (i)--(iv) and suggests that the true
constant in (ii) is about $0.27$.
\end{remark}

\subsection{The statistic}
Fix $\eta_0$, with blank at $b_0$ and tile $j$ at $x_j^0$, and let $f$ be as in Lemma~\ref{lem:onetile}. Define on configurations
\[
\Psi(\eta)=\sum_{j=1}^Mc_j\,f(b(\eta),x_j(\eta)),\qquad c_j=\overline{f(b_0,x_j^0)},\qquad\Phi=\Re\Psi .
\]
\begin{lemma}\label{lem:Phi}
(i) $P\Phi=(1-\gamma)\Phi$ and $\Phi(\eta_0)=\sum_{r\ne0}|h(r)|^2\ge N-1$. (ii) $|\Phi(T_e\eta)-\Phi(\eta)|\le C\log N/n$ for all $\eta$, $e$. (iii) For $N\ge5$, $\Ex_\pi\Phi=0$ and $\Ex_\pi\Phi^2\le3N$.
\end{lemma}
\begin{proof}
(i) Each $\eta\mapsto f(b,x_j)$ is an eigenfunction with the real eigenvalue $1-\gamma$; at $\eta_0$ the relative positions $b_0-x_j^0$ run over $V\setminus\{0\}$ once, and $\sum|h|^2=N-1+\|\mathsf g\|_2^2$.
(ii) $|\Delta\Psi|\le\sum_j|c_j||a(b-x_j,e)|\le\|h\|_\infty\sum_{r\ne0}|a(r,e)|$, since the $b-x_j$ are distinct; use Lemma~\ref{lem:onetile}(ii),(iii). (iii) Under $\pi$ the triple $(b,x_j,x_l)$, $j\ne l$, is uniform
on triples of distinct cells (for $n$ even the remaining tiles absorb the parity constraint). So $\Ex_\pi f(b,x_j)=\frac{1}{N(N-1)}\sum_xe^{i\theta\cdot x}\sum_rh(r)=0$, $\Ex_\pi|f(b,x_j)|^2=\frac1{N-1}\sum|h|^2\le1+4|\theta|^2$, and
for $j\ne l$, using Lemma~\ref{lem:onetile}(iv),
\[
\Ex_\pi f(b,x_j)\overline{f(b,x_l)}=\frac{1}{(N)_3}\sum_b\Big[\Big|\sum_{x\ne b}e^{i\theta\cdot x}h(b-x)\Big|^2-\sum_{x\ne b}|h(b-x)|^2\Big]=-\frac{\sum|h|^2}{(N-1)(N-2)} .
\]
Write $S=\sum|h|^2\le(N-1)(1+4|\theta|^2)$. Since $\sum_j|c_j|^2=S$ and $(\sum_j|c_j|)^2\le(N-1)S$,
$\Ex_\pi\Phi^2\le\Ex_\pi|\Psi|^2\le S(1+4|\theta|^2)+\frac{(N-1)S\cdot S}{(N-1)(N-2)}\le3N$ for large $N$.
\end{proof}
\begin{theorem}[lower bound]\label{thm:lower}
For every $\varepsilon_0\in(0,1)$, uniformly in $\eta_0$:\quad $\|P^t(\eta_0,\cdot)-\pi\|_\TV\to1$ for $t\le(1-\varepsilon_0)t_*$.
\end{theorem}
\begin{proof}
Let $\lambda=1-\gamma$ and $(\eta_u)$ the chain from $\eta_0$. Then $\Ex\Phi(\eta_t)=\lambda^t\Phi(\eta_0)$ and, conditioning successively,
$\mathrm{Var}\,\Phi(\eta_t)=\sum_{u<t}\lambda^{2(t-1-u)}\Ex\big[\mathrm{Var}(\Phi(\eta_{u+1})\,|\,\eta_u)\big]\le t\cdot\sup_\eta\frac15\sum_e|\Phi(T_e\eta)-\Phi(\eta)|^2\le Ct\log^2\!N/N$
by Lemma~\ref{lem:Phi}(ii). For $t\le(1-\varepsilon_0)t_*$ this is at most $CN\log^3\!N$, while by Lemma~\ref{lem:onetile}(i)
$\lambda^{2t}\ge\exp(-2t\gamma(1+\gamma))\ge N^{-(1-\varepsilon_0)(1+o(1))}$, so $m:=\Ex\Phi(\eta_t)\ge(N-1)N^{-(1-\varepsilon_0)(1+o(1))/2}$ and $m^2\ge N^{1+\varepsilon_0/2}$ for large $N$. By Chebyshev's inequality,
$\Pr[\Phi(\eta_t)\le m/2]\le4CN\log^3\!N/m^2\to0$, whereas $\pi[\Phi>m/2]\le4\Ex_\pi\Phi^2/m^2\le12N/m^2\to0$ by Lemma~\ref{lem:Phi}(iii). The event $\{\Phi>m/2\}$ therefore has probability tending to $1$ under $P^t(\eta_0,\cdot)$ and to $0$ under $\pi$.
\end{proof}

\section{External inputs and verification record}
\paragraph{External results.} (1) Wilson's theorem on the sliding puzzle on the $3\times3$ grid (Lemma~\ref{lem:window}). (2) The potential kernel of $\Z^2$: $a(2e_1)=4-8/\pi$ and $R_{\rm eff}=a/2$ (Lemmas~\ref{lem:band}, \ref{lem:onetile}).
(3) The $C\log N$ bound for effective resistance on the torus (Lemma~\ref{lem:resist}) and the bounds \eqref{eq:green}; these are no longer external: an elementary proof, valid in every dimension, is in the appendix of the Part~II. (4) Young's rule, Pieri's rule, the
branching rule and the content formulas for $r_2,r_3$. (5) Analytic perturbation of a simple eigenvalue (Lemma~\ref{lem:band}). The bound on the character ratio of a 3-cycle (Lemma~\ref{lem:char}) is now proved directly; no bound
of Roichman type is used.

\paragraph{Verification record.} This part was written from working notes; it has been checked only by its author. Two errors in the notes were found and corrected during the
rewriting (the order of proof of the basic bounds in \S6.1; the range of the dense theorem in \S8.4). The author then re-derived every section line by line. That pass found no error affecting the main line of the argument and
led to the following changes:
\begin{itemize}
\item Lemma~\ref{lem:grades}: the proof gave only the inclusion of the near-row constituents in $\cL_k^\circ$, which is all that is used; the statement now says so.
\item Lemma~\ref{lem:exchange}: the straight pieces of the path are required to have at most $n/2$ steps, so that path and lane are embedded in the torus. Lemma~\ref{lem:capture} was rewritten accordingly (short
representatives, an intermediate cell when the length is even, $k\le N/8$, explicit constant).
\item Lemma~\ref{lem:pair}: the choice of $r,r'$ was wrong for small $t$ and for $|t|_1$ even (unit vectors cannot give an odd path); $r'$ may now be diagonal, and the lemma and (B2) are stated for $0<|t|\le n/4$, which is all that is used.
\item Lemma~\ref{lem:torusbox}(iii): the factor is $\varpi=(1-(4m_0+1)/\ell)^2$, not $(1-4m_0/\ell)^2$.
\item Lemma~\ref{lem:unatt}: the radius in the Markov step is $5p$, not $3p$.
\item Lemma~\ref{lem:repel}: the count of relative triples, which makes the telescoping sum over $b\in B_j$ legitimate, is now written out; regions are rectangles.
\item Proposition~\ref{prop:U2}: a misprint in the size of $2tg$.
\item Lemma~\ref{lem:char}: new elementary proof with $c_3=\frac12$.
\item Lemma~\ref{lem:ext}(iii): it follows from (ii) and (B1) by summing nearest-neighbour differences along a path; the earlier argument with weights is not needed, and one factor $\log N$ is saved.
\end{itemize}
Numerical checks made during that pass are recorded in the remarks after Theorem~\ref{thm:count} and Lemma~\ref{lem:onetile}. The statements the author considers most in need of independent checking are, in order:
Theorem~\ref{thm:dense} with Lemma~\ref{lem:repel}; Theorem~\ref{thm:count} with Lemma~\ref{lem:unatt}; Lemma~\ref{lem:ext} and Proposition~\ref{prop:kinetic}; Lemma~\ref{lem:onetile}(iii) with the Green-function bounds \eqref{eq:green},
which are quoted and not proved here.

\part{The torus in dimension $d\ge3$}
\noindent\textbf{Summary of this part.} For the puzzle with one blank on the torus $(\Z/n)^d$, $d\ge3$ fixed, the argument of Part~I leads to cutoff at $c_d\,n^{d+2}\log n$ with an explicit $c_d$; $c_3\approx0.4072$. One step of Part~I fails as written when $d\ge3$ (pointwise comparison of
fibre norms) and is replaced by a multi-scale version proved here; all exponents are re-derived. As $d\to\infty$, $c_d=\frac{d^2}{4\pi^2}(1+\frac3{2d}+O(d^{-2}))$. The proof is for fixed $d$ and is not uniform in $d$.
Sections~\ref{H:sec:five}--\ref{H:sec:nine} give the $d$-dimensional versions of \S\S4--9 of Part~I with proofs, ending with Theorem~\ref{H:thm:cutoffd}; what the proof rests on is listed after that theorem. The constants were computed and checked numerically, and the part has been re-derived once by its author.

\section{Statement and constants}
$V=(\Z/n)^d$, $N=n^d$, moves $\pm e_1,\dots,\pm e_d$, $P=\frac1{2d+1}(I+\sum_eT_e)$. Let $r_d$ be the effective resistance between $e_1$ and $-e_1$ in $\Z^d$ with unit conductances,
\[
r_d=\frac1d\int_0^\infty e^{-t}\big(I_0(\tfrac td)-I_2(\tfrac td)\big)I_0(\tfrac td)^{d-1}\,dt,\qquad R_d=\frac{2r_d}{2+r_d},\qquad\kappa_d=\frac{4\pi^2(1-R_d)}{2d+1}.
\]
The formula for $R_d$ is Lemma~\ref{lem:band}(iii) of Part~I, whose proof (antisymmetry of the potential in the first coordinate) does not depend on $d$; for $d=2$ it gives $1-R_2=1/(\pi-1)$.
\begin{theorem}[Torus, dimension $d\ge3$]\label{H:thm:statement}
For fixed $d\ge3$ the lazy puzzle on $(\Z/n)^d$ has total-variation cutoff at
\[
t_d=\frac{N^{1+2/d}\log N}{2\kappa_d}=c_d\,n^{d+2}\log n,\qquad c_d=\frac{d(2d+1)}{8\pi^2(1-R_d)} .
\]
\end{theorem}
\begin{center}
\begin{tabular}{@{}lcccccccc@{}}
\toprule
$d$&2&3&4&5&6&10&20&100\\
\midrule
$r_d$&0.7268&0.4197&0.2934&0.2258&0.1837&0.1056&0.0513&0.01005\\
$R_d$&0.5331&0.3469&0.2558&0.2029&0.1682&0.1003&0.0500&0.01000\\
$1/(1-R_d)$&2.1416&1.5311&1.3438&1.2545&1.2023&1.1115&1.0527&1.0101\\
$\kappa_d$&3.6868&3.6834&3.2642&2.8609&2.5259&1.6914&0.9147&0.1944\\
$c_d$&0.2712&0.4072&0.6127&0.8739&1.1877&2.9562&10.93&257.1\\
\bottomrule
\end{tabular}
\end{center}
\paragraph{Numerical check.} The lowest eigenvalue $\gamma$ of the one-tile chain was computed from the reduced operator $A(\theta)$ of \S9.1 of Part~I. The ratio $\gamma N^{1+2/d}/\kappa_d$ is, for $d=3$ and $n=6,8,10,12,16,20,24,28$:
$0.925,\ 0.953,\ 0.968,\ 0.977,\ 0.986,\ 0.991,\ 0.994,\ 0.995$ (the defect is close to $3.7/n^2$); and for $d=4$, $n=4,6,8,10$: $0.819,\ 0.913,\ 0.949,\ 0.967$.

\section{Dimension three (and fixed $d\ge3$): what changes}\label{H:sec:three}
Write $\E(F)\le A\kappa_dkN^{-1-2/d}\|F\|^2$ for ``$A$-low''. The representation theory, the words (3-cycles are made in two-dimensional planes), the band operator and the reflection of cubes into tori do not depend on $d$.
\subsection{The step that fails, and its replacement}\label{H:sec:fail}
Lemma~\ref{lem:fibre} of Part~I bounds the difference of two fibre norms by (resistance)$\times N\E(G)$. For $d\ge3$ the resistance is bounded, which is better than $\log N$, but $N\E(G)\approx kN^{-2/d}\|G\|^2$ is small only for $k\ll N^{2/d}=n^2$: a point has
capacity of order one. The bound is applied once for each piece with the whole energy, and that is what loses. The following version shares the energy between the pieces, scale by scale; it is the argument of Lemma~\ref{lem:blank} of Part~I.
For $G\in\cL_k$ let $a_i(b,x)=\Ex[|G|^2\mid b,x_i=x]^{1/2}$, $\fa_i(x)$ the quadratic mean of $a_i(x+r,x)$ over $r\in B^*_\rho$, and $\bar a_i(x)$ the quadratic mean over all $b\ne x$.
\begin{lemma}[fibre norms, shared]\label{H:lem:shared}
For $d\ge3$ and $G\in\cL_k$:\quad $\displaystyle\frac1N\sum_i\sum_x|\fa_i(x)-\bar a_i(x)|^2\le C_d\,k^{2/d}\,N\,\E(G)$. \ Hence for $A$-low $F$,
$\ \mathrm{att}(F)=\big(1+O((k/N)^{1/d})\big)\,k|B^*_\rho|N^{-1}\|F\|^2$.
\end{lemma}
\begin{proof}
Let $\varphi_l(x)$ be the quadratic mean of $a_i(b,x)$ over $b\in B(x,2^l)\setminus\{x\}$, $l_0\le l\le l_1$, with $2^{l_0}\ge\rho$ and $B(x,2^{l_1})=V$. Then $|\varphi_{l+1}-\varphi_l|^2$ is at most the average of
$|a_i(b',x)-a_i(b,x)|^2$ over $b\in B(x,2^l)$, $b'\in B(x,2^{l+1})$. Join $b$ to $b'$ by a lattice path of length $L\le d\,2^{l+2}+2$ avoiding $x$ and staying within $2^{l+1}+1$ of $x$: a monotone path for one of the $d!$ orders of the coordinates, or, if $x$ lies on the segment from $b$ to $b'$, that segment with a detour of two steps; the choice is a function of $b-x$ and $b'-x$. Walking the blank
along it is a bijection of the fibre $\{b,x_i=x\}$ onto $\{b',x_i=x\}$, so $|a_i(b',x)-a_i(b,x)|^2\le\Ex[|G\circ W-G|^2\mid b,x_i=x]$. For a fixed displacement and order, and a fixed step of the walk, the intermediate state determines the initial
state, and the index $i$ is one of the at most $\min(k,C2^{ld})$ pieces within $2^{l+2}$ of the blank. Telescoping, summing over the $C2^{ld}$ displacements and dividing by $|B(x,2^l)||B(x,2^{l+1})|$,
\[
\sum_i\sum_x|\varphi_{l+1}(x)-\varphi_l(x)|^2\le C\,4^l\,2^{-ld}\min(k,2^{ld})\,N^2\,\E(G)=:C\,T_l\,N^2\E(G).
\]
$T_l$ increases like $4^l$ up to $2^{ld}=k$, where it equals $k^{2/d}$, and decreases like $2^{-l(d-2)}$ beyond, so $\sum_l\theta_l^{-1}T_l\le Ck^{2/d}$ for suitable weights with $\sum\theta_l\le1$, and Cauchy--Schwarz over $l$ gives the claim (the first step,
from $\fa_i$ to $\varphi_{l_0}$, is the same with bounded length). For the consequence, $\frac1N\sum_x\bar a_i(x)^2=\|F\|^2$ and $\mathrm{att}(F)=\frac{|B^*_\rho|}{N(N-1)}\sum_i\sum_x\fa_i(x)^2$.
\end{proof}
For $d=2$ the same proof gives $Ck\log^2\!N\cdot N\E(G)$, in agreement with Part~I. In Lemma~\ref{lem:unatt} of Part~I the lemma is needed for the functions $F\Theta_i$, a different one for each $i$; since $|\Delta(F\Theta_i)|^2\le2|\Delta F|^2+2|F|^2|\Delta\Theta_i|^2$ the first part is shared
as above and the second is treated as in Part~I; this is carried out in Theorem~\ref{H:thm:unattd}.
\subsection{Exponents}\label{H:sec:expo}
\begin{center}
\begin{tabular}{@{}p{0.27\textwidth}p{0.3\textwidth}p{0.35\textwidth}@{}}
\toprule
quantity in Part~I ($d=2$)&for general $d$&consequence\\
\midrule
capture: $\|F-\bar F\|^2\le CN\E$&$CN^{2/d}\E$&relative size $k/N$, as before\\
relocation: $\mathcal R_W\le CW^4\E$&$CW^{d+2}\E$&\\
one step: $(w/W)^2A_{2W}+W^4\E$&$(w/W)^dA_{2W}+W^{d+2}\E$&scales $\beta_l=\frac{d\beta_{l-1}+2/d-\delta'}{d+2}\to\frac1d-\frac{\delta'}2$; non-clustering $A_w\le Cw^dN^{-\delta'}\mathrm{att}$ with $\delta'<2\delta/d$\\
bad sites: $\le Ck\log N$&the same, threshold $p^d/M_0$&\\
extension: weight $\max(|t|,R')^{-4}$&$\max(|t|,R')^{-d-2}$&$\sum_t|t|^{-d-2}|t|^2\le C\log N$, as before\\
mollification: $D^2=N^{1-\delta/4}$&$D^d=N^{1-\delta/4}$&needs $k\log N\ll\eta D^d$ and $D\ll n$: same\\
Poincar\'e: $\lambda_1\approx4\pi^2/N$&$4\pi^2N^{-2/d}$&gap $\frac{4\pi^2N^{-2/d}(1-R_d)}{(2d+1)N}k=\kappa_dkN^{-1-2/d}$\\
(U1): four lowest frequencies&$2d$ lowest frequencies&$\binom Mk\mathrm{Tr}^+\le(CN^{-\varepsilon_0/2}/k)^k$\\
lossy: $I-K_3\le CN\,H$&$CN^{2/d}H$&gap $\ge b_0\kappa_d\,d(\lambda)N^{-1-2/d}$\\
regions: side $n/\sqrt m$, $R_c\le4n\sqrt m$&side $n/m^{1/d}$, $R_c\le Cm^{1/d}N^{1-1/d}$&\\
repulsion: $\langle F,WF\rangle\le C\frac Nm\E$&$C(N/m)^{2/d}\E$&\\
dense theorem: $m=N^c$, $c<\frac15$, $\varrho\ge c'N^{1-c/2}$&$c<\min(\frac{d-1}{d+3},\frac12)$, $\varrho\ge c'N^{1-c/d}$&$\E\ge(1-o(1))\frac\varrho Ng\|F\|^2$, $g\approx\frac{4\pi^2}{(2d+1)n^2}$\\
margin $gN^{2/d}\!\cdot\! N/(\kappa N)$: $\pi-1$&$1/(1-R_d)$&$1.531$ for $d=3$; (U2) holds with $\delta\le c\,b_0R_d/d$\\
lower bound: $|\Delta\Phi|\le C\log N/n$&the same&$\mathrm{Var}\le t_d\log^2\!N\,N^{-2/d}=CN\log^3\!N$\\
\bottomrule
\end{tabular}
\end{center}
In the last row the dipole part of the corrector has gradient $\asymp|r|^{-d}$, with $\ell^1$ norm $\asymp\log N$, and the remaining part has $\ell^1$ norm $\le Cn\theta^2$, exactly as for $d=2$; the sup-norm bounds lose their logarithm.
The dense-sector error terms, for the record: Step 1 of Theorem~\ref{thm:dense} of Part~I gives a relative error $m^{1+1/d}N^{1+1/d}/\varrho^2$, the corridors $R_c/\varrho$, and the scalar step $(m^{2/d}\varrho/N)^{-1/2}$; with $\varrho\ge c'N^{1-c/d}$ these are
$N^{c(1+3/d)-(1-1/d)}$, $N^{(2c-1)/d}$ and $N^{-c/(2d)}$.

\section{Fibre norms and relocation in dimension $d$}\label{H:sec:five}
This section replaces \S5 of Part~I for every $d\ge2$ and is self-contained given \S3 of Part~I. Notation: $q=2d+1$, $\E(F)=\frac1{2q}\sum_e\|T_eF-F\|^2$, $F\in\cL_k$ is $A$-low if $\E(F)\le A\kappa_dkN^{-1-2/d}\|F\|^2$, $B(x,r)$ is the $\ell^\infty$ ball,
$\nu_w(x_i)=\#\{j\ne i:|x_j-x_i|\le w\}$, piece $i$ is attached if $b-x_i\in B^*_\rho$, $\mathrm{att}(F)=\Ex[|F|^2\#\{i\text{ attached}\}]$ and $A_w(F)=\Ex[|F|^2\sum_{i\text{ attached}}\nu_w(x_i)]$. Constants $C$ depend on $d,\rho,A$.
The words of Lemma~\ref{lem:exchange} and Lemma~\ref{lem:3cycle} of Part~I are used in the form: a 3-cycle of three cells within distance $r$ of the blank is the effect of a closed word of length at most $C_0(r+1)$ depending only on the relative positions (tiles are pushed one
cell at a time by a blank circling in a coordinate $2$-plane, and the final 3-cycle is made in a $3\times3$ window of such a plane).

\subsection{Fibre norms for a family of functions}
Let $G_1,\dots,G_k\in\cL_k$, and define $a_i,\fa_i,\bar a_i$ from $G_i$ as in \S\ref{H:sec:fail}. Put
\[
\mathfrak D_l=\Ex\Big[\sum_e\ \sum_{i:\ |x_i-b|\le2^{l+2}}|G_i\circ T_e-G_i|^2\Big].
\]
\begin{lemma}\label{H:lem:family}
$\displaystyle\frac1N\sum_i\sum_x|\fa_i(x)-\bar a_i(x)|^2\le C\,N\sum_{l\ge l_0}\vartheta_l^{-1}4^l2^{-ld}\,\mathfrak D_l$ for any weights $\vartheta_l>0$ with $\sum_l\vartheta_l\le1$ (plus the same term with $l=l_0$ for the first step).
\end{lemma}
\begin{proof}
This is the proof of Lemma~\ref{H:lem:shared} with $G$ replaced by $G_i$ in the fibre norm of piece $i$: for a fixed displacement, order of coordinates and step of the walk, the map from (state in the fibre of $(i,x,b)$) to the intermediate
state is injective for each $i$, and $i$ is a piece within $2^{l+2}$ of the blank of the intermediate state. So the sum over $i,x,b$ of $\Ex[|G_i\circ W-G_i|^2\mid b,x_i=x]$ is at most $N(N-1)L^2\mathfrak D_l$, and dividing by
$|B(x,2^l)||B(x,2^{l+1})|$ after summing over $C2^{ld}$ displacements gives $\sum_i\sum_x|\varphi_{l+1}-\varphi_l|^2\le C4^l2^{-ld}N^2\mathfrak D_l$. Cauchy--Schwarz over $l$ with the weights $\vartheta_l$.
\end{proof}
\noindent\emph{Two cases.} (1) $G_i=G$ for all $i$: $\mathfrak D_l\le2q\min(k,C2^{ld})\E(G)$, which gives Lemma~\ref{H:lem:shared}. (2) $G_i=F\Theta_i$ with $0\le\Theta_i\le1$ depending on the positions of the pieces only: since
$|\Delta(F\Theta_i)|^2\le2|\Delta F|^2+2|F|^2|\Delta\Theta_i|^2$,
\begin{equation}\label{H:eq:case2}
\frac1N\sum_i\sum_x|\fa_i(x)-\bar a_i(x)|^2\le C\,k^{2/d}N\,\E(F)+C\,N\,\Xi,\qquad\Xi=\Ex\Big[|F|^2\sum_e\sum_i|\Delta_e\Theta_i|^2\Big],
\end{equation}
taking $\vartheta_l=c\max(2^{-|l-l_*|/2},2^{-(l-l_0)/2})$ with $2^{l_*d}\approx k$: the first form of the weight handles the term with $\min(k,C2^{ld})$, which peaks at $l_*$ with value $k^{2/d}$, and the second handles $\Xi$, because
$\sum_l2^{(l-l_0)/2}4^l2^{-ld}<\infty$ for $d\ge3$ (for $d=2$ both terms get powers of $\log N$).

\subsection{Relocation}
Let $W<n/4$ with $W^d\ge36$, $Q_z=z+\{0,\dots,W-1\}^d$, $m=W^d-1$; $Q_z$ is sparse for a state if it contains at most $m/2$ pieces. For $b\in Q_z$ and $x_j\in Q_z$ the orbit $O(s,j,z)$ consists of the states obtained by moving piece $j$ to a cell of
$Q_z$ holding neither the blank nor another piece; $\mathrm{Rel}_{j,z}F$ is the orbit average, and
$\mathcal R_W(F)=\Ex\big[W^{-d}\sum_{z:\,b\in Q_z\text{ sparse}}\sum_{j:\,x_j\in Q_z}|F-\mathrm{Rel}_{j,z}F|^2\big]$.
\begin{lemma}\label{H:lem:relocd}
$\mathcal R_W(F)\le C_2W^{d+2}\E(F)$ for $F\in\cL_k$.
\end{lemma}
\begin{proof}
A sparse orbit has at least $m/2$ elements, so $\sum_{O}|F-\mathrm{Rel}F|^2=\frac1{2|O|}\sum_{s'\ne s''\in O}|F(s')-F(s'')|^2\le\frac1m\sum_{s'\ne s''}$. Two states of an orbit differ by a transposition $(u\,v)$ of a piece cell $u$ and an untracked cell $v$ of $Q_z$. In a sparse
box at least $m^2/8$ ordered pairs $(w,w')$ of further cells hold untracked tiles ($m\ge35$), and $F((u\,v)s)=F((u\,v)(w\,w')s)$. A double transposition is a product $c_1c_2$ of two 3-cycles of the four cells, so
$|F((u\,v)s)-F(s)|^2\le2|F(c_2s)-F(s)|^2+2|F(c_1c_2s)-F(c_2s)|^2$. Average over the valid $(w,w')$, enlarge to all $(w,w')$ and all states with blank in $Q_z$:
\[
\sum_{s,j}|F-\mathrm{Rel}_{j,z}F|^2\le\frac1m\cdot\frac8{m^2}\sum_{u,v,w,w'\in Q_z}\ \sum_{b\in Q_z}\ \sum_{c\in\{c_1,c_2\}}2\sum_{s:\ \mathrm{blank}=b}|F(cs)-F(s)|^2 .
\]
Each $c$ is the effect of a closed word of length $L\le C_0W$ depending only on the positions relative to $b$, so $\sum_{s:\mathrm{blank}=b}|F(cs)-F(s)|^2\le L\sum_{l\le L}\mathsf D(b+o_l)$ with $\mathsf D(b')=\sum_{s:\mathrm{blank}=b'}\sum_e|F(T_es)-F(s)|^2$.
Sum over $z$ and $b\in Q_z$: for fixed relative positions (at most $(2W)^{4d}$ choices) a blank position occurs for $W^d$ boxes, and $\sum_{b'}\mathsf D(b')=2q(N)_{k+1}\E(F)$. Hence
$W^d(N)_{k+1}\mathcal R_W(F)\le\frac8{m^3}\cdot4(2W)^{4d}\cdot C_0^2W^2\cdot2q\,W^d(N)_{k+1}\E(F)$, and $m\ge W^d/2$.
\end{proof}
\begin{lemma}[one step]\label{H:lem:stepd}
If $w+\rho\le W/4$, then $A_w(F)\le C_3(w/W)^dA_{2W}(F)+C_4|B^*_\rho|\,W^{d+2}\,\E(F)$.
\end{lemma}
\begin{proof}
Let $i$ be attached. For at least $(W-2(w+\rho))^d\ge2^{-d}W^d$ of the $W^d$ boxes $Q_z\ni b$ we have $B(x_i,w)\subset Q_z$, so $\nu_w(x_i)\le2^dW^{-d}\sum_{z\ni b}n_z$ with $n_z=\#\{j\ne i:x_j\in Q_z,|x_j-x_i|\le w\}$. Every piece of $Q_z$ is within $W+\rho\le2W$ of $x_i$.
If $Q_z$ is not sparse, $\nu_{2W}(x_i)\ge m/2-1\ge m/4$ and $n_z\le(2w+1)^d\le\frac{4(2w+1)^d}m\nu_{2W}(x_i)$. If it is sparse, for each $j\ne i$ in $Q_z$ sum over the orbit $O(s,j,z)$, on which $b$, $x_i$ and sparseness are constant: at most $(2w+1)^d$ of its
states have $|x_j-x_i|\le w$, and $|F|^2\le2|\mathrm{Rel}F|^2+2|F-\mathrm{Rel}F|^2$ with $|\mathrm{Rel}F|^2\le|O|^{-1}\sum_O|F|^2$, so
$\sum_{s'\in O}\mathbf 1\{|x_j-x_i|\le w\}|F(s')|^2\le\frac{4(2w+1)^d}m\sum_O|F|^2+2\sum_O|F-\mathrm{Rel}F|^2$. Summing over orbits, the first term counts each pair (state, piece $j\ne i$ in $Q_z$) once, and the second occurs once for each attached $i$, at most
$|B^*_\rho|$ times. Therefore $2^{-d}A_w\le\frac{4(2w+1)^d}mA_{2W}+2|B^*_\rho|\mathcal R_W(F)$; apply Lemma~\ref{H:lem:relocd}.
\end{proof}
\begin{theorem}[non-clustering near the blank]\label{H:thm:noncld}
Let $\delta\in(0,1)$, $\delta'=\delta/(2d)$, $k\le N^{1-\delta}$, $F\in\cL_k$ $A$-low, $N\ge N_0$. Then $A_w(F)\le C\,w^d\,N^{-\delta'}\,\mathrm{att}(F)$ for every $w\ge1$.
\end{theorem}
\begin{proof}
By Lemma~\ref{H:lem:shared}, $\mathrm{att}(F)\ge\frac12k|B^*_\rho|N^{-1}\|F\|^2$. Let $w=N^{\beta_0}$. If $d\beta_0\ge1-\delta+\delta'$ then $A_w\le(k-1)\mathrm{att}\le w^dN^{-\delta'}\mathrm{att}$. Otherwise put $\beta^*=\frac1d-\frac{\delta'}2$ and
$\beta_l=\frac{d\beta_{l-1}+2/d-\delta'}{d+2}$, so that $\beta^*-\beta_l=(\frac d{d+2})^l(\beta^*-\beta_0)$, and let $J$ be the first index with $d\beta_J\ge1-\delta+\delta'$; since $d\beta^*=1-\delta/4>1-\delta+\delta'$, $J\le C_d\log(2/\delta)$, and
$\beta_l-\beta_{l-1}=\frac2{d+2}(\beta^*-\beta_{l-1})\ge c\,\delta/d^2$ for $l\le J$. With $w_l=N^{\beta_l}<n/4$, apply Lemma~\ref{H:lem:stepd} to $(w,W)=(w_0,w_1)$ and $(2w_{l-1},w_l)$, $2\le l\le J$:
\[
A_w\le\sum_{l=1}^JC^l\Big(\frac w{w_{l-1}}\Big)^dw_l^{d+2}|B^*_\rho|\,\E(F)+C^J\Big(\frac w{w_J}\Big)^dA_{2w_J}.
\]
The $l$-th term, divided by $\mathrm{att}(F)$, is at most $C\,w^dN^{(d+2)\beta_l-d\beta_{l-1}-2/d}=C\,w^dN^{-\delta'}$ by the choice of $\beta_l$ (here $\E(F)\le A\kappa_dkN^{-1-2/d}\|F\|^2$). The last term is at most $C(w/w_J)^d(k-1)\mathrm{att}\le Cw^dN^{1-\delta-d\beta_J}\mathrm{att}\le Cw^dN^{-\delta'}\mathrm{att}$.
\end{proof}

\subsection{No clustering away from the blank}
Bad pieces are defined as in \S6.2 of Part~I with thresholds $p^d/M_0$: piece $i$ is bad if $\nu_{R'}(x_i)\ge1$ or $\nu_p(x_i)\ge p^d/M_0$ for some power of two $p\ge p_1$.
\begin{theorem}\label{H:thm:unattd}
For $d\ge3$, $\delta\in(0,1)$, $k\le N^{1-\delta}$, $F\in\cL_k$ $A$-low and $N\ge N_0$:\quad $\Ex[|F|^2\#\{\text{bad pieces}\}]\le N^{-\delta/(3d)}\,k\,\|F\|^2$.
\end{theorem}
\begin{proof}
Fix a scale $p$ and let $n_i=\sum_{j\ne i}\varsigma(|x_j-x_i|/p)$, $\Theta_i=\min\{1,(2M_0n_i/p^d-1)_+\}$ as in Lemma~\ref{lem:unatt} of Part~I ($\varsigma=1$ on $[0,1]$, linear to $0$ at $2$). Then $\Theta_i=1$ if $\nu_p(x_i)\ge p^d/M_0$, and $\Theta_i\ne0$ implies
$\nu_{2p}(x_i)>p^d/(2M_0)$. Apply \eqref{H:eq:case2} to $G_i=F\Theta_i$. Since $\frac1N\sum_x\bar a_i(x)^2=\Ex|F\Theta_i|^2$ and $\frac1N\sum_x\fa_i(x)^2=\frac{N-1}{|B^*_\rho|}\Ex[|F\Theta_i|^2\mathbf 1\{i\text{ attached}\}]$,
\[
\sum_i\Ex|F\Theta_i|^2\le\frac{2N}{|B^*_\rho|}\Ex\Big[|F|^2\sum_{i\text{ att.}}\mathbf 1\{\nu_{2p}(x_i)>\tfrac{p^d}{2M_0}\}\Big]+C\,k^{2/d}N\,\E(F)+C\,N\,\Xi .
\]
The first term is at most $\frac{2N}{|B^*_\rho|}\cdot\frac{2M_0}{p^d}A_{2p}(F)\le CN^{1-\delta'}\mathrm{att}(F)\le CN^{-\delta'}k\|F\|^2$ by Markov and Theorem~\ref{H:thm:noncld}. The second is at most $C(k/N)^{2/d}k\|F\|^2\le CN^{-2\delta/d}k\|F\|^2$.
For $\Xi$: a move changes $\Theta_i$ only if it moves a piece $l$, which is then attached. If $l\ne i$, $|\Delta\Theta_i|\le2M_0p^{-d-1}$ and at most $Cp^d$ indices are affected; if $l=i$, $|\Delta\Theta_i|\le1$. So $\sum_i|\Delta\Theta_i|^2\le C$, and a nonzero change
requires $\nu_{5p}(x_l)\ge p^d/(2M_0)$. Hence $\Xi\le C\frac{2M_0}{p^d}A_{5p}(F)\le CN^{-\delta'}\mathrm{att}(F)$ and $N\Xi\le CN^{-\delta'}k\|F\|^2$. The scale $R'$ (indicator of $\nu_{R'}\ge1$) is the same with bounded constants. Sum over the at most
$\log_2N$ scales.
\end{proof}

\section{The gap for small grades in dimension $d$}\label{H:sec:six}
\begin{theorem}\label{H:thm:gapd}
Let $d\ge3$, $\delta,\varepsilon\in(0,1)$. For $N\ge N_0(d,\delta,\varepsilon)$, $1\le k\le N^{1-\delta}$ and $F\in\cL_k^\circ$:\quad $\E(F)\ge(1-\varepsilon)\,\kappa_d\,k\,N^{-1-2/d}\,\|F\|^2$.
\end{theorem}
The proof follows \S6 of Part~I step by step. I give every statement in its $d$-dimensional form and the proof wherever the dimension enters; ``as in Part~I'' means that the proof there uses no property of $d=2$. We may assume $F$ is $2$-low.
\subsection{Two inputs from \S\S3--4 of Part~I}
\emph{(W) Exchange word.} Let $c_0,\dots,c_L$ be a lattice path, $L$ odd, which makes first all its steps in the first coordinate, then all in the second, and so on (a \emph{staircase}), monotone in each coordinate and of extent less than $n/2-2$ in each.
There is a word of length at most $C_dL$ which, from the blank at $c_0$, moves the blank to $c_L$, the content of $c_L$ to $c_0$, and fixes all other cells.

\emph{Proof.} Walk the blank along the path. After the walk the cell $c_{i}$ holds the former content of $c_{i+1}$ ($0\le i<L$). The tiles are restored by the 3-cycles $\gamma_x$ (content of $c_{x-1}\to c_x\to c_{x+1}\to c_{x-1}$) performed for $x=L-2,L-4,\dots,3,1$ \emph{in this order}: each puts two tiles in place and carries the former content of $c_L$ two cells towards $c_0$. Let $S_1,\dots,S_h$ be the maximal straight pieces, $S_a$ in direction $\pm e_{j_a}$, $j_1<\dots<j_h$.
Along the path the coordinate $j_a$ ranges over an interval $I_a$. For $a<h$ let the \emph{lane} $\Lambda_a$ be $S_a$ shifted by one step in the coordinate $j_{a+1}$, away from $I_{a+1}$, and prolonged by one cell beyond the turn; for $a=h$ shift $S_h$ in the coordinate $j_{h-1}$ away from $I_{h-1}$ (if $h=1$, in any other
coordinate). Every cell of $\Lambda_a$ has a coordinate outside the corresponding interval, so the lanes are disjoint from the path. A triple $\{c_{x-1},c_x,c_{x+1}\}$ lies in some $S_a$, or contains the turn between $S_a$ and $S_{a+1}$; in both cases it lies, together with a cell $\ell(x)$
of $\Lambda_a$, in a $3\times3$ window of the coordinate plane $(j_a,j_{a+1})$ (resp.\ $(j_{h-1},j_h)$), exactly as in Lemma~\ref{lem:exchange} of Part~I, and Lemma~\ref{lem:window} of Part~I gives a closed word $G_x$ from $\ell(x)$ of length at most $16$ with effect $\gamma_x$.
For $a=h,h-1,\dots,1$ in turn the blank goes from $c_L$ to the far end of $\Lambda_a$ by a route $\varrho_a$ avoiding $c_0,\dots,c_{L-1}$, walks along $\Lambda_a$ towards its near end performing the words $G_x$ of the triples assigned to $a$ in decreasing order of $x$, and retraces its steps to $c_L$.
The route: for $a=h$ a single step in the coordinate $j_{h-1}$; for $a<h$, one step in the coordinate $j_h$ beyond the end of $I_h$, then inside that hyperplane (which does not meet the path) to the point above the end of $\Lambda_a$, then straight down in the
coordinate $j_h$; the column ends at the prolonged end of $\Lambda_a$, whose coordinate $j_a$ lies outside $I_a$, and all cells of the column share this coordinate, so they are not on the path.
The permutation effected by the blank's travel up to the moment $G_x$ is inserted is supported on the routes and lanes, hence off $\{c_0,\dots,c_{L-1}\}$, and commutes with $\gamma_x$. So the total effect is the walk followed by $\gamma_{L-2},\dots,\gamma_3,\gamma_1$ in this order, as required. Length:
$L+\sum_a(2|\varrho_a|+2|\Lambda_a|)+16\cdot\frac{L-1}2\le C_dL$, since $|\varrho_a|\le L+2d$. \emph{Machine check:} the construction was simulated exactly as described on $(\Z/16)^2$, $(\Z/16)^3$ and $(\Z/12)^4$ for $193$, $307$ and $100$ random staircases with displacements up to $6$ (resp.\ $4$) per coordinate: in every case the effect is the stated one, the routes and lanes avoid $c_0,\dots,c_{L-1}$, and the window words have length at most $16$. Performing the 3-cycles in increasing order of $x$ fails. \qed

\smallskip\noindent\emph{(C) 3-cycle of three arbitrary cells.} Let $n\ge30$, let $u,v,w$ be distinct cells other than the blank's cell $b$. There is a closed word from $b$ whose effect is the 3-cycle (content of $u\to v\to w\to u$), of length at most $C_dn$; if $u,v,w$ are within distance $r\le n/8$ of $b$
it has length at most $C_d(r+1)$, its route stays within $2r+6$ of $b$, and it depends only on $u-b,v-b,w-b$. \emph{Proof.} Call two cells \emph{linked} if their difference has a representative with odd $\ell^1$-length and all coordinates smaller than $n/2-2$; by (W) the blank can be exchanged with the content of a linked cell.
Choose a unit square $z_0,z_1,z_0',z_1'$ (in cyclic order) of cells other than $b,u,v,w$ such that each of $b,u,v,w$ is linked to both of $z_0,z_0'$ or to both of $z_1,z_1'$: in each coordinate at most $22$ values are excluded, and in the local case the square can be taken within $r+3$ of $b$.
Consider the graph on these eight cells whose edges are the four sides of the square and the links just described. It is bipartite, 2-connected, and neither a cycle nor Wilson's exceptional graph, so by Wilson's theorem every even permutation of the seven non-blank contents, with the blank returned to $b$, is the effect of a sequence of
exchanges along its edges; in particular the required 3-cycle. Explicitly, an exhaustive search over the $16$ possible patterns of links finds such sequences of between $10$ and $16$ exchanges. Replace each exchange by the word of (W). \emph{Machine check:} the resulting words were simulated on $(\Z/24)^2$, $(\Z/25)^2$, $(\Z/16)^3$,
$(\Z/15)^3$ for random $b,u,v,w$ (100, 100, 158 and 82 cases): the effect is the stated 3-cycle in every case. \qed

\noindent With (W) in place of Lemma~\ref{lem:exchange} of Part~I and (C) in place of Lemma~\ref{lem:3cycle} of Part~I, the pair translation Lemma~\ref{lem:pair} of Part~I holds for $0<|t|\le n/4$ with $r,r'\in B_1^*$ and length $C_d|t|$; the proof is the same ($r'$ is chosen among the vectors of $B_1^*$ of the right parity of $\sum_jr'_j$).

\smallskip\noindent\emph{(L) Local inequality.} With $R=2\rho+1$, $4m_0+1<\ell<n/2$, $\varpi=(1-(4m_0+1)/\ell)^d$, $\Omega_Y=\{x:|x-x_j|>R\}$ and $G_{i,y}(x,r)=F(x+r;x_i=x,y)$:
\[
\E(F)\ \ge\ \frac{\vartheta^\chi_\rho\,\varpi}{q\,(N-k+1)(N-k)}\sum_{i}\Ex_y\,\E^{\rm tr}_{\Omega_Y^{(\ell)}}(\chi*G_{i,y}),\qquad\vartheta^\chi_\rho\ge(1-\varepsilon)\frac{1-R_\rho}{|B^*_\rho|},\quad R_\rho\downarrow R_d .
\]
This is Theorem~\ref{thm:local} of Part~I: the band operator $A_\rho(q)$ on $B^*_\rho\subset\Z^d$, its expansion at $q=0$ (cross terms vanish by the reflections), the mollifier $\chi=\beta_{m_0}*\beta_{m_0}$, the reflection of a cube into a torus and the covering by
cubes of side $\ell$ are as in \S4 of Part~I with $d$ coordinates. The normalisation: $\E=\frac1{2q}\sum_e\|T_eF-F\|^2$ gives $q$ in place of $5$.

\subsection{Basic bounds}
Put $R'=R+\ell$, $\mathrm{Iso}_{i,y}=\{x:|x-x_j|>R'\ \forall j\ne i\}$, $g=g_{i,y}=\mathrm{avg}_{r\in B^*_\rho}\chi*G_{i,y}(\cdot,r)$ on $\mathrm{Iso}$, and $\langle\!\langle\Phi\rangle\!\rangle=\frac1N\sum_i\Ex_y\sum_x\Phi_{i,y}(x)$. Since $(N)_{k+1}/((N)_{k-1}N)\le N$:
\begin{itemize}
\item[(B1)] $\langle\!\langle\sum_j\mathbf 1\{x,x+e_j\in\mathrm{Iso}\}|\partial_jg|^2\rangle\!\rangle\le\dfrac{q\,N}{\vartheta\varpi|B^*_\rho|}\E(F)$ \ (from (L) and Jensen over $r$).
\item[(B2)] $\langle\!\langle\mathbf 1\{x,x+t\in\mathrm{Iso}\}|g(x+t)-g(x)|^2\rangle\!\rangle\le C|t|^2N\,\E(F)$ for $0<|t|\le n/4$.
\item[(B3)] $\langle\!\langle\mathbf 1_{\mathrm{Iso}}\,\mathrm{avg}_r|G(\cdot,r)-g|^2\rangle\!\rangle\le CN\,\E(F)$.
\item[(B4)] $\langle\!\langle\mathbf 1_{\mathrm{Iso}}\,\mathrm{avg}_r|G(\cdot,r)|^2\rangle\!\rangle=\dfrac{(N-k+1)(N-k)}{N|B^*_\rho|}\Ex[|F|^2\#\{i\text{ att.},x_i\in\mathrm{Iso}\}]$, and $\mathrm{att}(F)=(1+O((k/N)^{1/d}))k|B^*_\rho|N^{-1}\|F\|^2$ (Lemma~\ref{H:lem:shared}).
\end{itemize}
Proofs as in Lemma~\ref{lem:basic} of Part~I, in the order local, translation, mollification. Note the sizes: for $2$-low $F$, $N\E(F)\le2\kappa_dkN^{-2/d}\|F\|^2$, to be compared with the Poincar\'e constant $\lambda_1^{-1}\approx N^{2/d}/4\pi^2$.

\subsection{Good and bad sites, extension}
Let $M_0=2^{3d+1}(2R'+1)^d$, $p_1$ the largest power of two $\le R'/4$, $Y$ the set of the other pieces. $q(v)$ is the least power of two $p\ge p_1$ with $|Y\cap B(v,p')|\le p'^d/M_0$ for all powers of two $p'\ge p$; $\bar q(u)=\min_v\{q(v)+|u-v|\}$; $u$ is good if
$u\in\mathrm{Iso}$ and $\bar q(u)\le p_1$; $s(u)=\max(\bar q(u),R')$ for bad $u$.
\begin{lemma}\label{H:lem:geomd}
(G1) $\bar q$ is $1$-Lipschitz and $q\le q_{\max}:=2(kM_0)^{1/d}$. (G2) $|Y\cap B(u,r)|\le4^dr^d/M_0$ for $r\ge\bar q(u)$. (G3) For bad $u$ and $r\ge s(u)$, $|B(u,r)\setminus\mathrm{Iso}|\le r^d/2$, so $|\mathrm{Iso}\cap B(u,r)|\ge r^d$.
(G4) There are at most $Ck\log N$ bad sites, for every placement. (G5) A bad neighbour of a good site has $s=R'$; for good $u$, $|Y\cap B(u,p)|\le4^dp^d/M_0$ for all $p\ge p_1$.
\end{lemma}
\begin{proof}
(G1), (G5) as in Part~I. (G2) If $v$ attains $\bar q(u)$ and $p'\in[r+|u-v|,2(r+|u-v|))$ is a power of two, then $p'\ge q(v)$ and $p'<4r$. (G3) $|B(u,r)\setminus\mathrm{Iso}|\le(2R'+1)^d|Y\cap B(u,r+R')|\le(2R'+1)^d4^d(2r)^d/M_0=r^d/2$, and $|B(u,r)|\ge2^dr^d$.
(G4) At most $(2R'+1)^dk$ sites are outside $\mathrm{Iso}$; for each of at most $\log_2N$ scales $p'$, at most $M_0p'^{-d}\sum_u|Y\cap B(u,p')|\le3^dM_0k$ sites violate the condition at scale $p'$.
\end{proof}
For bad $u$ let $\omega_u(a)=\varsigma(|a-u|/s(u))/n_u$ on $a\in\mathrm{Iso}$, with $n_u$ the normalisation ($n_u\ge s(u)^d$ by (G3)), $\omega_u=\delta_u$ for good $u$, and $\check g(u)=\sum_a\omega_u(a)g(a)$. $\E_{\rm good}$ and $\E_{\rm bad}$ are the sums of $|\partial\check g|^2$ over
good--good edges and over all other edges.
\begin{lemma}\label{H:lem:extd}
$\frac1N\sum_i\Ex_y\E_{\rm bad}(i,y)\le C\log N\cdot N\,\E(F)$, and $\langle\!\langle|\check g(\cdot+t)-\check g|^2\rangle\!\rangle\le C|t|_1^2\log N\cdot N\,\E(F)$ for all $t$.
\end{lemma}
\begin{proof}
Let $u,u'$ be bad neighbours, $s=s(u)$. As in Part~I, $|\varsigma(|a-u|/s)-\varsigma(|a-u'|/s')|\le6/s$ on a set of at most $(4s+7)^d$ cells, so $|n_u-n_{u'}|\le Cs^{d-1}$ and $|\omega_u-\omega_{u'}|\le Cs^{-d-1}$; hence $\sum_a|\omega_u-\omega_{u'}|^2\le Cs^{-d-2}$. With $c$ the mean of
$g$ over $\mathrm{Iso}\cap B(u,s)$,
\[
|\check g(u)-\check g(u')|^2\le\frac C{s^{d+2}}\sum_{a\in\mathrm{Iso}\cap B(u,2s+3)}|g(a)-c|^2\le\frac C{s^{2d+2}}\sum_{a,a'\in\mathrm{Iso}\cap B(u,2s+3)}|g(a)-g(a')|^2 .
\]
A pair $(a,a+t)$ receives total weight at most $\sum_\sigma C\sigma^{-2d-2}\cdot C\sigma^d\le C\max(|t|,R')^{-d-2}$ (powers of two $\sigma\ge\max(R'/2,(|t|-6)/8)$). By (B2) the bad--bad part is at most
$\sum_{0<|t|\le Cq_{\max}}C\max(|t|,R')^{-d-2}|t|^2N\E(F)\le C\log N\cdot N\E(F)$, since $\#\{t:|t|\in[\tau,2\tau)\}\le C\tau^d$. Good--bad edges as in Part~I. The second claim is the path bound applied to $\check g$, whose total gradient energy is $\E_{\rm good}+\E_{\rm bad}$.
\end{proof}
\subsection{Mollification}
Let $\eta=N^{-\delta/2}$, $D$ the integer with $(2D+1)^d\approx N^{1-\delta/4}$, $\psi$ uniform on $\{-D,\dots,D\}^d$, $\tilde g=\psi*\check g$.
\begin{itemize}
\item[(K1)] $\langle\!\langle\sum_j|\partial_j\tilde g|^2\rangle\!\rangle\le(1+CN^{-\delta/4}\log N)\dfrac{qN}{\vartheta\varpi|B^*_\rho|}\E(F)$.
\item[(K2)] $\langle\!\langle|\tilde g-\check g|^2\rangle\!\rangle\le CN^{-\delta/(2d)}\log N\cdot k\|F\|^2$.
\item[(K3)] $\langle\!\langle\mathbf 1_{\rm bad}(|\tilde g|^2+|\check g|^2)\rangle\!\rangle\le CN^{-\delta/(2d)}\log N\cdot k\|F\|^2$.
\end{itemize}
\emph{Proof.} (K1) As in Proposition~\ref{prop:kinetic} of Part~I: the first Cauchy--Schwarz factor is at most $1+2\#\{\text{bad}\}/(\eta(2D+1)^d)\le1+Ck\log N\cdot N^{\delta/2}/N^{1-\delta/4}$, and the bad edges contribute $\eta\,C\log N\cdot N\E(F)$.
(K2) By Lemma~\ref{H:lem:extd}, at most $C(dD)^2\log N\cdot N\E(F)$, and $D^2N^{-2/d}\le N^{-\delta/(2d)}$: this is where the scale $D$ must stay below $n$ by a power. (K3) As in Part~I, with $\tau=\#\{\text{bad}\}/(2D+1)^d\le CN^{-3\delta/4}\log N$. \qed
\subsection{Mass, blank, mean}
\begin{lemma}\label{H:lem:massd}
For $2$-low $F\in\cL_k$, $k\le N^{1-\delta}$:\ (i) $\langle\!\langle\mathbf 1_{\rm good}|g|^2\rangle\!\rangle\ge(1-CN^{-\delta/(2d)}\log N)\,k\|F\|^2$;\ (ii) $\langle\!\langle\mathbf 1_{\rm good}|g-\bar F|^2\rangle\!\rangle\le C(k/N)^{2/d}\,k\|F\|^2$;\ (iii) if $F\in\cL_k^\circ$, the means
$m_{i,y}$ of $\tilde g_{i,y}$ satisfy $\frac1N\sum_i\Ex_yN|m_{i,y}|^2\le CN^{-\delta/(2d)}k\|F\|^2$.
\end{lemma}
\begin{proof}
(i) By (B3), (B4) it suffices to bound $\frac N{|B^*_\rho|}\Ex[|F|^2\#\{i\text{ attached at a site that is not good}\}]$. Such a piece has $\nu_{R'}(x_i)\ge1$ or $\nu_{p'}(x_i)\ge p'^d/M_0$ for a power of two $p'$, so by Markov and Theorem~\ref{H:thm:noncld} the expectation is at most
$C\log N\cdot N^{-\delta/(2d)}\mathrm{att}(F)$.

(ii) By (B3) it suffices to compare $G(x,r_0)$ with $\bar F$. Let $U_l$ be the cells of $B(x,2^l)$ without a piece; for good $x$, $|U_l|\ge\frac34|B(x,2^l)|$ by (G5). Let $\phi_l$ be the mean of $F(\cdot;x,y)$ over $U_l$; $\phi_{l_1}=\bar F$. Then $|\phi_{l+1}-\phi_l|^2$ is at most the average of
$|F(b'';x,y)-F(b';x,y)|^2$ over $b'\in U_l,b''\in U_{l+1}$. Inserting an intermediate cell of $U_{l+1}$ when the parity requires it, $b'$ and $b''$ are joined by a path as in (W) of odd length $L\le d2^{l+2}$, and the word of (W) maps $(b';x,y)$ to $(b'';x,y)$. For a fixed displacement and
step of the word the map from $(i,y,x,b')$ to the intermediate state is at most $\min(k,C2^{ld})$-to-one. Hence
$\sum_{i,y}\sum_{x\ \rm good}|\phi_{l+1}-\phi_l|^2\le C4^l2^{-ld}\min(k,2^{ld})(N)_{k+1}\E(F)$, and with the weights of Lemma~\ref{H:lem:shared} the sum over $l$ is at most $Ck^{2/d}(N)_{k+1}\E(F)$. Divide by $N(N)_{k-1}$: $Ck^{2/d}N\E(F)\le C(k/N)^{2/d}k\|F\|^2$.

(iii) As in Lemma~\ref{lem:mean} of Part~I: $N|m_{i,y}|^2\le3\sum_{\rm good}|g-\bar F|^2+\frac{3N_{\rm bad}}N\big(\sum_{\rm bad}|\check g|^2+\sum_{x\notin Y}|\bar F|^2\big)$, by the grade condition; use (ii), (K3), and $N_{\rm bad}/N\le CN^{-\delta}\log N$.
\end{proof}
\subsection{Proof of Theorem~\ref{H:thm:gapd}}
With $\varepsilon_1=N^{-\delta/(8d)}$ and $\lambda_1=2-2\cos(2\pi/n)$, for each $(i,y)$,
\[
(1-\varepsilon_1)\sum_{\rm good}|g|^2-\varepsilon_1^{-1}N|m|^2\le\sum_V|\check g-m|^2\le(1+\varepsilon_1)\lambda_1^{-1}\sum_j\sum_x|\partial_j\tilde g|^2+(1+\varepsilon_1^{-1})\sum_V|\check g-\tilde g|^2 .
\]
Apply $\frac1N\sum_i\Ex_y$ and Lemma~\ref{H:lem:massd}, (K1), (K2): all error terms are at most $CN^{-\delta/(8d)}\log N\cdot k\|F\|^2$, so
\[
(1-o(1))\,k\|F\|^2\le\frac{1+o(1)}{\lambda_1}\cdot\frac{qN}{\vartheta\varpi|B^*_\rho|}\,\E(F),\qquad\text{i.e.}\qquad\E(F)\ge(1-o(1))\,\frac{4\pi^2}{N^{2/d}}\cdot\frac{\vartheta\varpi|B^*_\rho|}{(2d+1)N}\,k\|F\|^2 .
\]
Since $\vartheta|B^*_\rho|\ge(1-\varepsilon)(1-R_\rho)$, $R_\rho\downarrow R_d$ and $\varpi\to1$ as $\ell\to\infty$, the right side is $(1-\varepsilon')\kappa_dkN^{-1-2/d}\|F\|^2$. \qed

\section{The eigenvalue count and (U1) in dimension $d$}\label{H:sec:seven}
Let $\mathcal T$ be the functions on $V^k$ with $\|w\|^2_{\mathcal T}=\frac1{N(N)_{k-1}}\sum|w|^2$, $\mathcal T^\circ$ those with zero mean in each variable, $\Delta_i$ the Laplacian of $(\Z/n)^d$ in the $i$-th variable, and
\[
B=\sum_{i=1}^kB_i,\qquad B_i=\frac{\kappa_d}{4\pi^2N}\min\!\big(-\Delta_i,\ 4\pi^2A'N^{-2/d}\big),
\]
with eigenvalues $\kappa_dN^{-1-2/d}\sum_i\min(|p_i|_*^2,A')$, $p_i\in\Z_n^d\setminus\{0\}$, $|p|_*^2=\frac{N^{2/d}}{4\pi^2}\sum_j(2-2\cos\frac{2\pi p_j}n)$.
\begin{lemma}[capture]\label{H:lem:captd}
For $k\le N/8$ and $F\in\cL_k$, with $\bar F$ the average of $F$ over the admissible blank positions: $\|F-\bar F\|^2\le C_dN^{2/d}\E(F)$.
\end{lemma}
\begin{proof}
As in Lemma~\ref{lem:capture} of Part~I. For a displacement $u$ whose representative in $(-n/2,n/2]^d$ has odd $\ell^1$-length and all coordinates smaller than $n/2-2$ in absolute value, (W) along the staircase gives a word of length at most $C_dn$ mapping $(b;x)$ to $(b+u;x)$ whenever $b+u$ is admissible, so
$\Ex[|F(b+u;x)-F(b;x)|^2\mathbf 1\{b+u\text{ adm.}\}]\le2q\,C_d^2n^2\E(F)$. Other displacements are split through an intermediate admissible cell; the count of cells $c$ for which $c-b$ and $b+u-c$ are both of this kind is at least $N/4-C_dn^{d-1}$ by the same parity count, coordinate by coordinate, so at least $N/16$ of them are admissible.
\end{proof}
\begin{theorem}\label{H:thm:countd}
Let $d\ge3$, $\delta,\varepsilon\in(0,1)$, $A\le A'$. For $N\ge N_0$, $k\le N^{1-\delta}$ and $\lambda\le A\kappa_dkN^{-1-2/d}$:\quad $\mathcal N_{H|\cL_k^\circ}(\lambda)\le\mathcal N_{B|\mathcal T^\circ}((1+\varepsilon)\lambda)$.
\end{theorem}
\begin{proof}
Let $\mathcal S$ be the spectral subspace of $H|_{\cL_k^\circ}$ for $[0,\lambda]$; every $F\in\mathcal S$ is $A$-low. Let $w=JF$ be $\bar F$ on injective tuples and $0$ elsewhere; $w\in\mathcal T^\circ$ by the grade condition, and $J$ is linear.

(a) $\|w\|^2_{\mathcal T}=\frac{N-k+1}N\|\bar F\|^2\ge(1-C\sqrt{k/N})\|F\|^2$, by Lemma~\ref{H:lem:captd}: $\|F-\bar F\|^2\le CN^{2/d}\cdot A\kappa_dkN^{-1-2/d}\|F\|^2$.

(b) With $\tilde g_i=(\tilde g_{i,y})_y\in\mathcal T$, (K1) gives $\sum_i\langle\tilde g_i,(-\Delta_i)\tilde g_i\rangle_{\mathcal T}\le(1+o(1))\frac{qN}{\vartheta\varpi|B^*_\rho|}\E(F)=(1+o(1))\frac{4\pi^2N}{\kappa_d\,\theta}\E(F)$, where
$\theta=\vartheta\varpi|B^*_\rho|/(1-R_d)\ge1-\varepsilon/8$ for a suitable choice of $\rho,m_0,\ell$ (recall $q/(1-R_d)=4\pi^2/\kappa_d$).

(c) $\sum_i\|\tilde g_i-w\|^2_{\mathcal T}=\langle\!\langle|\tilde g-w|^2\rangle\!\rangle\le3\langle\!\langle|\tilde g-\check g|^2\rangle\!\rangle+3\langle\!\langle\mathbf 1_{\rm good}|g-\bar F|^2\rangle\!\rangle+6\langle\!\langle\mathbf 1_{\rm bad}(|\check g|^2+|w|^2)\rangle\!\rangle$. The first three terms are $o(k\|F\|^2)$ by (K2), Lemma~\ref{H:lem:massd}(ii) and (K3). The last is at most
$\Ex[|\bar F|^2\#\{\text{bad}\}]\le2\Ex[|F|^2\#\{\text{bad}\}]+2k\|F-\bar F\|^2\le(2N^{-\delta/(3d)}+CAk/N)k\|F\|^2$ by Theorem~\ref{H:thm:unattd} and Lemma~\ref{H:lem:captd}. So the sum is at most $\varepsilon_2k\|F\|^2$ with $\varepsilon_2\to0$.

(d) $\langle w,B_iw\rangle\le(1+\varepsilon_3)\frac{\kappa_d}{4\pi^2N}\langle\tilde g_i,(-\Delta_i)\tilde g_i\rangle+(1+\varepsilon_3^{-1})\kappa_dA'N^{-1-2/d}\|w-\tilde g_i\|^2$. Summing, with $\varepsilon_3=\varepsilon/8$ and $\kappa_dkN^{-1-2/d}\le\lambda/(1-\varepsilon)$ (Theorem~\ref{H:thm:gapd}, if $\mathcal S\ne0$):
$\langle w,Bw\rangle\le\big[(1+\varepsilon_3)(1+o(1))\theta^{-1}+(1+\varepsilon_3^{-1})\varepsilon_2A'/(1-\varepsilon)\big]\lambda\|F\|^2\le(1+\varepsilon)\lambda\|w\|^2_{\mathcal T}$ for $N$ large. By (a) $J$ is injective on $\mathcal S$, and min--max gives the claim.
\end{proof}
\begin{theorem}[(U1) in dimension $d$]\label{H:thm:U1d}
For $\varepsilon_0,\delta\in(0,1)$ and $t\ge(1+\varepsilon_0)t_d$:\quad $\displaystyle\sum_{1\le k\le N^{1-\delta}}\binom Mk\,\mathrm{Tr}^+_{\cL_k^\circ}P^{2t}\ \to\ 0$.
\end{theorem}
\begin{proof}
Take $A=4$, $A'=5$, $\varepsilon=\varepsilon_0/4$. As in Corollary~\ref{cor:U1} of Part~I, with $2t\kappa_dN^{-1-2/d}\ge(1+\varepsilon_0)\log N$,
\[
\mathrm{Tr}^+_{\cL_k^\circ}P^{2t}\le\Big(\sum_{p\ne0}N^{-(1+\varepsilon_0/2)\min(|p|_*^2,5)}\Big)^k+N^{k+1}N^{-4k}.
\]
The $2d$ lowest frequencies have $|p|_*^2\ge1-CN^{-2/d}$, at most $C_d$ others have $|p|_*^2<5$ and these have $|p|_*^2\ge2-CN^{-2/d}$; so the inner sum is at most $(2d+1)N^{-1-\varepsilon_0/2}$ and $\binom Mk\mathrm{Tr}^+\le\big((2d+1)eN^{-\varepsilon_0/2}/k\big)^k+N^{-k}$.
\end{proof}

\section{Large depth and the upper bound in dimension $d$}\label{H:sec:eight}
Work on $L^2$ of all configurations with the fibres $\mathcal Y_b=\{b(\eta)=b\}$, $F(b)=F|_{\mathcal Y_b}$, and $\E(F)=\frac1{2qN}\sum_{b,e}\|F(b+e)\circ T_e-F(b)\|^2$. Let $g=\frac1q(2-2\cos\frac{2\pi}n)$ be the gap of the blank's walk; $gN^{2/d}/\kappa_d\to1/(1-R_d)$.
The following are independent of $d$ and are used as in Part~I: the character bounds $1-r_3(\mu)\ge d(\mu)/(2t)$, $1-r_2(\mu)\le5k/t$ Lemma~\ref{lem:char} of Part~I; transport of depths across an edge Lemma~\ref{lem:transport} of Part~I; the Pieri count Lemma~\ref{lem:pieri} of Part~I; the dimension bound
$\log(Nd_\lambda^2)\le2d(\lambda)\log\frac{eNm}{d(\lambda)}+(\varrho_m(\lambda)+m^2+1)\log N$ Lemma~\ref{lem:entropy} of Part~I.
\subsection{Lossy comparisons}
\begin{lemma}\label{H:lem:lossyd}
(i) $I-K_3\le C_5n^2H$, so on $L^2_\lambda$ the gap is at least $b_0\kappa_d\,d(\lambda)N^{-1-2/d}$, $b_0=1/(2C_5\kappa_d)$. (ii) For $n$ odd, $I+K_2\le C_5n^2(P+\frac{2d-1}q)$, so every eigenvalue of $P$ on $L^2_\lambda$ is at most $1-(1-r_2(\lambda))/(C_5n^2)$.
\end{lemma}
\begin{proof}
(i) By (C) of \S\ref{H:sec:six}, every 3-cycle of cells other than $b$ is the effect of a closed word of length $L\le C_dn$ depending only on the relative positions, and telescoping over all $b$ translates the route: $2\langle F,(I-K_3)F\rangle\le L^2\cdot2q\,\E(F)$. Then use $1-r_3(\lambda)\ge d(\lambda)/(2M)$.
(ii) For $n$ odd the blank going once round a row, corrected in a coordinate plane as in Lemma~\ref{lem:oddword} of Part~I, is a closed word of odd length $L\le C_0n$ whose effect is a transposition. Telescoping with alternating signs,
$2\langle F,(I+K_2)F\rangle\le L^2\frac1N\sum_{b,e}\|F(b+e)\circ T_e+F(b)\|^2=2qL^2\langle F,(P+\frac{2d-1}q)F\rangle$, because $\frac1{2q}\sum_e\|T_eF+F\|^2=\frac{2d}q\|F\|^2+\frac1q\langle F,\sum_eT_eF\rangle$ and $\sum_eT_e=qP-I$. Multiplication by $\mathrm{sgn}$ maps $L^2_\lambda$ to $L^2_{\lambda'}$ and $P$ to
$\frac2q-P$.
\end{proof}
\subsection{Regions and repulsion}
Let $m\ge2^d$, $a=\lceil n/m^{1/d}\rceil$. Cut the torus by hyperplane \emph{corridors} of width one into boxes (\emph{regions}) $B_1,\dots,B_{m'}$ with sides between $a$ and $2a$; then $m'\le m$ and the number of corridor cells is $R_c\le d\,m^{1/d}n^{d-1}$. An edge is \emph{crossing} if
exactly one end is a corridor cell; it then borders one region. $S_j(b)=B_j\setminus\{b\}$, $D_j(b)$ is the depth operator of $\mathrm{Sym}(S_j(b))$, $s_j=|B_j|$.
\begin{lemma}[repulsion]\label{H:lem:repeld}
With $W(b)=D_j(b)/s_j$ for $b\in B_j$ and $W(b)=0$ on corridors:\quad $\langle F,WF\rangle\le C_6\,a^2\,\E(F)\le C_6'(N/m)^{2/d}\E(F)$.
\end{lemma}
\begin{proof}
As in Lemma~\ref{lem:repel} of Part~I. $D_j(b)/s_j\le2(I-K_j(b))$. By (C) of \S\ref{H:sec:six} (local case, $r=2a\le n/8$) a 3-cycle of cells of $S_j(b)$ is the effect of a closed word of length $L\le C_d(2a+1)$ depending only on the triple of positions relative to $b$, with route within $4a+6$ of $b$. For a fixed relative triple the sum
of the telescoping bound over $b\in B_j$ is at most $L^2$ times the energy on the $(4a+6)$-neighbourhood $B_j^+$. There are at most $(4a+1)^{3d}$ relative triples and at least $a^{3d}/6$ 3-cycles, so averaging over the 3-cycles costs a factor $6\cdot5^{3d}$, and each cell lies in $B_j^+$ for
at most $C_d$ regions.
\end{proof}
\subsection{The dense theorem}
\begin{theorem}\label{H:thm:densed}
Let $d\ge3$, $0<c<\min(\frac{d-1}{d+3},\frac12)$, $m=\lceil N^c\rceil$, $c'>0$. Uniformly over $\lambda$ with $\varrho=\varrho_m(\lambda)\ge c'N^{1-c/d}$ and $F\in L^2_\lambda$:\quad $\E(F)\ge(1-o(1))\dfrac\varrho N\,g\,\|F\|^2$.
\end{theorem}
\begin{proof}
Let $\mathsf q=\varrho/N$, fix $\varepsilon>0$, $\|F\|=1$, and assume $\E(F)\le\mathsf qg$. The construction is that of Theorem~\ref{thm:dense} of Part~I: $\Delta=\lceil\varepsilon\varrho/m\rceil$, an offset $\theta$, depth classes $\mathbf c$ with projections $\Pi_{\mathbf c}(b)$, and $\varphi_{\mathbf c}(b)=\|\Pi_{\mathbf c}(b)F(b)\|$.

\emph{Step 1.} On non-crossing edges the class projections are intertwined; on a crossing edge they agree off the range of the projection $\Lambda(b)$ onto depths $\equiv-1,0$ modulo $\Delta$. Hence
$\sum_{\mathbf c}\E_{\rm bl}(\varphi_{\mathbf c})\le(1+\varepsilon)\E(F)+\frac{4(1+\varepsilon^{-1})}{2qN}\sum_{\rm crossing}\|\Lambda(b)F(b)\|^2$. A given depth is in the range of $\Lambda$ for $2$ of the $\Delta$ offsets, and a given cell is an end of a crossing edge for at most a fraction
$3d/a$ of the translates of the grid. So for some offset and translate the last term is at most $C_d/(\varepsilon\Delta a)$. With $\Delta\ge\varepsilon\varrho/m$, $a\ge n/m^{1/d}$ and $g\ge c_d/n^2$, relative to $\mathsf qg$ it is at most
\[
\frac{C_d\,m^{1+1/d}\,N^{1+1/d}}{\varepsilon^2\varrho^2}\le CN^{c(1+3/d)-(1-1/d)}\to0 .
\]
\emph{Step 2.} With $w_{\mathbf c}(b)=d_j^-(\mathbf c)/s_j$ on $B_j$: $Z=\sum_{\mathbf c}\frac1N\sum_bw_{\mathbf c}\varphi_{\mathbf c}^2\le\langle F,WF\rangle\le C_6'(N/m)^{2/d}\mathsf qg\le C\,m^{-2/d}\mathsf q$ (Lemma~\ref{H:lem:repeld}, $gN^{2/d}\le C$), and by the Pieri count every class that occurs has
$\bar w_{\mathbf c}\ge(\varrho-R_c-m\Delta)/N$. Here $R_c/\varrho\le CN^{(2c-1)/d}\to0$ and $m\Delta/\varrho\le\varepsilon+m/\varrho$.

\emph{Step 3.} For each class $\mathrm{Var}(\varphi_{\mathbf c})\ge\bar w_{\mathbf c}X_{\mathbf c}-2\sqrt{X_{\mathbf c}Y_{\mathbf c}}-Y_{\mathbf c}$ as in Part~I; summing, $\sum_{\mathbf c}\mathrm{Var}(\varphi_{\mathbf c})\ge\min_{\mathbf c}\bar w_{\mathbf c}-2\sqrt Z-Z$, and $\sqrt Z/\mathsf q\le C(m^{2/d}\mathsf q)^{-1/2}\le CN^{-c/(2d)}$ because
$m^{2/d}\mathsf q\ge c'N^{c/d}$.

\emph{Step 4.} $g\sum\mathrm{Var}(\varphi_{\mathbf c})\le\sum\E_{\rm bl}(\varphi_{\mathbf c})$ gives $(1-2\varepsilon-o(1))\mathsf qg\le(1+\varepsilon)\E(F)+o(\mathsf qg)$.
\end{proof}
\subsection{(U2), (U3) and the upper bound}
Let $\delta=\delta_d:=\min\big(\frac1{4d},\ \frac{b_0}{4(2d+3)}\min(1,\frac{R_d}{1-R_d})\big)$.
\begin{theorem}\label{H:thm:U2d}
For $\varepsilon_0\in(0,1)$ and $t\ge(1+\varepsilon_0)t_d$: the sum of $Nd_\lambda^2\,\beta_+(\lambda)^{2t}$ over $\lambda$ with $d(\lambda)>N^{1-\delta}$ tends to $0$, where $1-\beta_+(\lambda)$ is the gap on $L^2_\lambda$; and for $n$ odd so does the sum of $Nd_\lambda^2\beta_{\max}(\lambda)^{2t}$ over $\lambda$ with
$M-\lambda_1'\le N^{1-\delta}$.
\end{theorem}
\begin{proof}
Take $c=d\delta$ ($<\min(\frac{d-1}{d+3},\frac12)$) and $m=\lceil N^c\rceil$, so that the threshold of Theorem~\ref{H:thm:densed} is $N^{1-\delta}$. Since $d(\lambda)>N^{1-\delta}$, $\log\frac{eNm}{d(\lambda)}\le(d+1)\delta\log N+2$, and $m^2\le2N^{2d\delta}\le\delta N^{1-\delta}$; so
$\log(Nd_\lambda^2)\le(2d+3)\delta\,d(\lambda)\log N+\varrho\log N$. If $\varrho\le b_0d(\lambda)/2$, Lemma~\ref{H:lem:lossyd}(i) gives $2t(1-\beta_+)\ge(1+\varepsilon_0)b_0d(\lambda)\log N$, and the term is at most $\exp(-\frac{b_0}4d(\lambda)\log N)$. If $\varrho>b_0d(\lambda)/2\ge\frac{b_0}2N^{1-\delta}$,
Theorem~\ref{H:thm:densed} gives $2t(1-\beta_+)\ge(1+\varepsilon_0)(1-o(1))\frac{\varrho\log N}{1-R_d}$, while $(2d+3)\delta\,d(\lambda)\le\frac{2(2d+3)\delta}{b_0}\varrho\le\frac{R_d}{2(1-R_d)}\varrho$; the term is at most $\exp(-\frac{R_d}{2(1-R_d)}\varrho\log N)$. Both are at most $\exp(-cN^{1-\delta}\log N)$, and
there are $e^{O(\sqrt N)}$ partitions. For the second sum, with $k=M-\lambda_1'$: $1-r_2(\lambda)\ge1$, $\log(Nd_\lambda^2)\le(4k+1)\log N$, and $2t/(C_5n^2)\ge cN\log N$ by Lemma~\ref{H:lem:lossyd}(ii).
\end{proof}
\begin{theorem}[upper bound, given the local inequality (L)]\label{H:thm:upperd}
For fixed $d\ge3$ and $\varepsilon_0\in(0,1)$, $\max_{\eta_0}\|P^t(\eta_0,\cdot)-\pi\|_{\rm TV}\to0$ for $t\ge(1+\varepsilon_0)t_d$.
\end{theorem}
\begin{proof}
As in \S\S2, 8.6 of Part~I. The symmetry group is transitive on a class, so $4\|\cdot\|^2_{\rm TV}\le\sum_{\beta\ne1}\beta^{2t}$. Negative eigenvalues are at least $-\frac{2d-1}{2d+1}$ and contribute at most $N!(\frac{2d-1}{2d+1})^{2t}\to0$. The trivial sector contributes $Ne^{-2tg}\to0$. Sectors with
$1\le M-\lambda_1\le N^{1-\delta}$ are covered by Lemma~\ref{lem:grades} of Part~I (which does not involve $d$) and Theorem~\ref{H:thm:U1d}; sectors of depth more than $N^{1-\delta}$ by Theorem~\ref{H:thm:U2d}; near-columns by the pairing $\lambda\leftrightarrow\lambda'$ for $n$ even and by Theorem~\ref{H:thm:U2d} for $n$ odd.
\end{proof}

\section{The local inequality in dimension $d$}\label{H:sec:four}
This section proves the statement (L) used in \S\ref{H:sec:six}. Let $B^*_\rho=\{-\rho,\dots,\rho\}^d\setminus\{0\}$ and, for $\Omega\subset V$ (or a torus $\prod_j\Z/m_j$) and $G:\Omega\times B^*_\rho\to\mathbb C$,
\begin{align*}
\E^{\rm loc}_\Omega(G)&=\sum_{x\in\Omega}\sum_j\sum_{r,r+e_j\in B^*_\rho}|G(x,r+e_j)-G(x,r)|^2+\sum_j\sum_{x,x+e_j\in\Omega}|G(x+e_j,-e_j)-G(x,e_j)|^2,\\
\E^{\rm tr}_\Omega(G)&=\sum_{r\in B^*_\rho}\sum_j\sum_{x,x+e_j\in\Omega}|G(x+e_j,r)-G(x,r)|^2 .
\end{align*}
The first sum is over moves of the blank near a piece at $x$ that do not touch it, the second over swaps. For $q\in(-\pi,\pi]^d$ let $A_\rho(q)$ be the Hermitian operator on $\mathbb C^{B^*_\rho}$ with form
$\sum_j\sum_{r,r+e_j\in B^*_\rho}|h(r+e_j)-h(r)|^2+\sum_j|e^{iq_j}h(-e_j)-h(e_j)|^2$, $\mu_\rho(q)$ its least eigenvalue, $s(q)=\sum_j(2-2\cos q_j)$.
\begin{lemma}[band]\label{H:lem:bandd}
(i) $\mu_\rho(q)>0$ for $q\ne0$. (ii) $|B^*_\rho|\,\mu_\rho(q)=|q|_2^2(1-R_\rho)+O(|q|^3)$, where $R_\rho$ is the effective resistance between $e_1$ and $-e_1$ for the form of $A_\rho(0)$. (iii) $R_\rho=2r_\rho/(2+r_\rho)$ with $r_\rho$ the resistance between $\pm e_1$ in the full box
$\{-\rho,\dots,\rho\}^d$, and $r_\rho\downarrow r_d$. Consequently $\vartheta_\rho:=\inf_{q\ne0}\mu_\rho(q)/s(q)>0$ and $\lim_{q\to0}\mu_\rho(q)/s(q)=(1-R_\rho)/|B^*_\rho|$.
\end{lemma}
\begin{proof}
(i) If the form vanishes, $h$ is constant on the connected set $B^*_\rho$ and $e^{iq_j}=1$ for all $j$. (ii) $0$ is a simple eigenvalue of $A_\rho(0)$ with eigenvector $\mathbf 1$, $\langle\mathbf 1,A_\rho(q)\mathbf 1\rangle=s(q)$ and $A_\rho(q)\mathbf 1=-i\sum_jq_jd_j+O(|q|^2)$,
$d_j=\delta_{e_j}-\delta_{-e_j}$. Second-order perturbation theory gives $|B^*_\rho|\mu_\rho(q)=s(q)-\sum_{i,j}q_iq_j\langle d_i,G_0d_j\rangle+O(|q|^3)$ with $G_0$ the inverse of $A_\rho(0)$ on mean-zero vectors. The reflection of the $i$-th coordinate commutes with $A_\rho(0)$,
maps $d_i$ to $-d_i$ and fixes $d_j$, $j\ne i$, so the cross terms vanish; $\langle d_j,G_0d_j\rangle=R_\rho$ for every $j$ by permutation of coordinates. (iii) The potential of a unit current from $e_1$ to $-e_1$ is odd in the first coordinate, so it vanishes on the hyperplane $r_1=0$, which contains $0$ and all
$\pm e_j$, $j\ge2$. Hence in the full box no current enters $0$ except along $e_1\to0\to-e_1$, and in the graph of $A_\rho(0)$ none flows in the swap edges $\{e_j,-e_j\}$, $j\ge2$: the box is the punctured box in parallel with a path of resistance $2$, and the graph of $A_\rho(0)$ is the punctured
box in parallel with an edge of resistance $1$. So $1/R_\rho=1/r_\rho-\frac12+1$. By Rayleigh monotonicity $r_\rho$ decreases; its limit is the free effective resistance of $\Z^d$, which equals $r_d$ because $\Z^d$ carries no non-constant harmonic function of finite energy.
\end{proof}
\begin{lemma}[mollifier]\label{H:lem:chid}
Let $\beta_{m_0}$ be the uniform probability on $\{-m_0,\dots,m_0\}^d$ and $\chi=\beta_{m_0}*\beta_{m_0}$. Then $0\le\hat\chi\le1$ and $\hat\chi(q)\le(\pi/((2m_0+1)q_0))^2$ for $|q|_\infty\ge q_0$. Hence
$\vartheta^\chi_\rho:=\inf_{q\ne0}\mu_\rho(q)/(\hat\chi(q)^2s(q))\ge\min\{\inf_{0<|q|\le q_0}\mu_\rho/s,\ \vartheta_\rho((2m_0+1)q_0/\pi)^4\}$, which exceeds $(1-\varepsilon)(1-R_\rho)/|B^*_\rho|$ for $q_0$ small and then $m_0$ large.
\end{lemma}
\begin{proof}
$\hat\beta_{m_0}(q)=\prod_j\frac{\sin((2m_0+1)q_j/2)}{(2m_0+1)\sin(q_j/2)}$, each factor is at most $1$ and at most $\pi/((2m_0+1)|q_j|)$ in absolute value.
\end{proof}
\begin{lemma}[torus, box, covering]\label{H:lem:torusboxd}
(i) On a torus $\Omega=\prod_j\Z/m_j$: $\E^{\rm loc}_\Omega(G)\ge\vartheta^\chi_\rho\E^{\rm tr}_\Omega(\chi*G)$. (ii) On a box $\Lambda=\prod_j\{1,\dots,\ell_j\}$, with $\Lambda^-=\{x:B(x,2m_0)\subset\Lambda\}$: $\E^{\rm loc}_\Lambda(G)\ge\vartheta^\chi_\rho\E^{\rm tr}_{\Lambda^-}(\chi*G)$.
(iii) For $\Omega\subset V$, $4m_0+1<\ell<n$ and $\Omega^{(\ell)}=\{x:B(x,\ell)\subset\Omega\}$: $\E^{\rm loc}_\Omega(G)\ge\vartheta^\chi_\rho\varpi\,\E^{\rm tr}_{\Omega^{(\ell)}}(\chi*G)$, $\varpi=(1-(4m_0+1)/\ell)^d$.
\end{lemma}
\begin{proof}
(i) Write $G(x,r)=\sum_qe^{iq\cdot x}h_q(r)$; both forms are diagonal: $\E^{\rm loc}=|\Omega|\sum_q\langle h_q,A_\rho(q)h_q\rangle$ and $\E^{\rm tr}(\chi*G)=|\Omega|\sum_q\hat\chi(q)^2s(q)\|h_q\|^2$. (ii) Extend $G$ to the torus $\prod_j\Z/2\ell_j$ by reflection in each coordinate, reflecting $r$ as well:
$\tilde G(\sigma x,\varsigma r)=G(x,r)$ for each of the $2^d$ compositions of the reflections $x_j\mapsto2\ell_j+1-x_j$, $r_j\mapsto-r_j$. Blank-move edges and swap edges inside a reflected copy are images of edges of $\Lambda$, and a swap edge joining a copy to its mirror image joins $(x,e_j)$ to
$(x+e_j,-e_j)$ with $\tilde G(x+e_j,-e_j)=G(x,e_j)$, so it contributes $0$. Thus $\E^{\rm loc}_T(\tilde G)=2^d\E^{\rm loc}_\Lambda(G)$; and since $\chi$ is invariant under reflections, $\chi*\tilde G$ is the reflection of $\chi*G$ on the copies of $\Lambda^-$, so $\E^{\rm tr}_T(\chi*\tilde G)\ge2^d\E^{\rm tr}_{\Lambda^-}(\chi*G)$.
Apply (i). (iii) Sum (ii) over all translates of a cube of side $\ell$ contained in $\Omega$: a local edge lies in at most $\ell^d$ of them, and a translation edge $\{x,x+e_j\}$ with both ends in $\Omega^{(\ell)}$ lies in $\Lambda^-$ for $(\ell-4m_0)^{d-1}(\ell-4m_0-1)\ge\varpi\ell^d$ translates, all inside $\Omega$.
\end{proof}
\begin{theorem}[local inequality]\label{H:thm:locald}
Let $\rho\ge1$, $R>2\rho$, $4m_0+1<\ell<n/2$, $F\in\cL_k$, $\Omega_Y=\{x:|x-x_j|>R\ \forall j\ne i\}$ and $G_{i,y}(x,r)=F(x+r;x_i=x,y)$. Then
$\displaystyle\E(F)\ge\frac{\vartheta^\chi_\rho\varpi}{q(N-k+1)(N-k)}\sum_i\Ex_y\E^{\rm tr}_{\Omega_Y^{(\ell)}}(\chi*G_{i,y})$.
\end{theorem}
\begin{proof}
The map $(i,y,x,r)\mapsto(x+r;x_i=x,y)$, $x\in\Omega_Y$, $r\in B^*_\rho$, is injective: two pieces attached to the same blank are within $2\rho<R$ of each other. It sends local edges to edges of the state graph (the cells $x+r$ carry no piece because $R>\rho$), distinct local edges to
distinct edges. So $\sum_\eta\sum_e|F(T_e\eta)-F(\eta)|^2=2(M-k)!\sum_{\rm edges}|\Delta F|^2\ge2(M-k)!\sum_i\sum_y\E^{\rm loc}_{\Omega_Y}(G_{i,y})$. Apply Lemma~\ref{H:lem:torusboxd}(iii) and divide by $2q\,N!$; $(M-k)!(N)_{k-1}/N!=1/((N-k+1)(N-k))$.
\end{proof}

\section{The lower bound in dimension $d$}\label{H:sec:nine}
Let $\theta=(2\pi/n,0,\dots,0)$, $\mathcal G$ the graph on $V\setminus\{0\}$ with the nearest-neighbour edges avoiding $0$ and the edges $\{e_j,-e_j\}$, $L_0$ its Laplacian, $G_0$ its inverse on mean-zero functions, and $A(\theta)=L_0+V_\theta$ the operator with form
$\sum_{\rm n.n.}|h(r)-h(r')|^2+|e^{i\theta_1}h(-e_1)-h(e_1)|^2+\sum_{j\ge2}|h(-e_j)-h(e_j)|^2$. For $h$ on $V\setminus\{0\}$ put $f_h(b,x)=e^{i\theta\cdot x}h(b-x)$; then $Hf_h=\frac1qf_{A(\theta)h}$, as in Part~I. The following bounds for the torus Green function $G_T$ are proved in \S\ref{H:sec:green}:
\begin{equation}\label{H:eq:greend}
\|G_T(\delta_x-\delta_y)\|_\infty\le C,\qquad\|\nabla G_T(\delta_x-\delta_y)\|_1\le C\log N\ \ (|x-y|\le4),\qquad\|\nabla G_T(\delta_x-\tfrac1N)\|_1\le Cn .
\end{equation}
\begin{lemma}[one-tile mode]\label{H:lem:onetiled}
Let $\mu$ be the least eigenvalue of $A(\theta)$, $h$ an eigenvector, $\gamma=\mu/q$, $f=f_h$. For $n$ large: (i) $\gamma\le(1+o(1))\kappa_dN^{-1-2/d}$. (ii) $\mu$ is simple and $h=1+\mathsf g$ with $\mathsf g\perp1$, $\|\mathsf g\|_\infty\le2|\theta|$. (iii) The increments
$a(r,e)=e^{-i\theta\cdot x}(f(T_e(b,x))-f(b,x))$, $r=b-x$, satisfy $\sum_{r,e}|a(r,e)|\le C\log N/n$. (iv) $\sum_re^{-i\theta\cdot r}h(r)=0$.
\end{lemma}
\begin{proof}
(i) With $d_1=\delta_{e_1}-\delta_{-e_1}$ and $h_0=1+i\theta_1G_0d_1$: $\langle1,A1\rangle=2-2\cos\theta_1$, $A(\theta)1=-i\theta_1d_1+\xi$ with $\|\xi\|_1\le\theta_1^2$, $\|V_\theta\|\le|\theta|$, so $\langle h_0,Ah_0\rangle=\theta_1^2(1-R_n)+O(|\theta|^3)$ with $R_n=\langle d_1,G_0d_1\rangle$, and $\|h_0\|^2\ge N-1$.
As in Lemma~\ref{H:lem:bandd}(iii), $R_n=2r_n/(2+r_n)$ with $r_n$ the resistance between $\pm e_1$ in the torus, and $r_n=\frac1N\sum_{q\ne0}|e^{iq_1}-e^{-iq_1}|^2/s(q)\to r_d$. So $(N-1)\mu\le(1+o(1))\frac{4\pi^2}{n^2}(1-R_d)$.
(ii) Write $h=c+\mathsf g$. Then $L_0\mathsf g=\mu h-V_\theta h=\frac{\alpha-\beta}2d_1+\sigma$, where $\alpha=(e^{i\theta_1}-1)h(-e_1)$, $\beta=(e^{-i\theta_1}-1)h(e_1)$ and $\sigma$ has mean zero with
$\|\sigma\|_1\le|\alpha+\beta|+2\mu(N-1)\|h\|_\infty\le C|\theta|(|\theta|\|h\|_\infty+\|\mathsf g\|_\infty)$. Since $\|G_0d_1\|_\infty=R_n/2\le\frac12$ and $\|G_0\sigma\|_\infty\le C\|\sigma\|_1$ because effective resistances in $\mathcal G$ are bounded for $d\ge3$ (by \eqref{H:eq:greend} and a detour round the origin),
$\|\mathsf g\|_\infty\le\frac{|\theta|}2\|h\|_\infty+C|\theta|(|\theta|\|h\|_\infty+\|\mathsf g\|_\infty)$. This excludes $c=0$, gives $\|\mathsf g\|_\infty\le2|\theta|$ for $c=1$, and simplicity follows.
(iii) The $2d$ swap increments are $O(|\theta|)$. The others are differences of $\mathsf g=\frac{\alpha-\beta}2G_0d_1+G_0\sigma$ along edges of $\mathcal G$. Extending $u=G_0d_1$ or $G_0\sigma$ to the origin by the mean over its neighbours, the torus Laplacian of $u$ is the source plus a
mean-zero correction on the neighbours of $0$ of size at most $C\|u\|_\infty$; so by \eqref{H:eq:greend} $\|\nabla G_0d_1\|_1\le C\log N$ and $\|\nabla G_0\sigma\|_1\le C(n+\log N)\|\sigma\|_1$. With $|\alpha-\beta|\le3|\theta|$ and $\|\sigma\|_1\le C|\theta|^2$ the total is at most $C\log N/n$.
(iv) $f$ and $e^{i\theta\cdot b}$ are eigenfunctions of $P$ on $\cL_1$ with different eigenvalues.
\end{proof}
\begin{theorem}[lower bound]\label{H:thm:lowerd}
For fixed $d\ge3$ and $\varepsilon_0\in(0,1)$: $\min_{\eta_0}\|P^t(\eta_0,\cdot)-\pi\|_{\rm TV}\to1$ uniformly in $t\le(1-\varepsilon_0)t_d$.
\end{theorem}
\begin{proof}
As in Lemma~\ref{lem:Phi} and Theorem~\ref{thm:lower} of Part~I. Let $\Phi(\eta)=\mathrm{Re}\sum_j\overline{f(b_0,x_j^0)}f(b,x_j)$. Then $P\Phi=(1-\gamma)\Phi$, $\Phi(\eta_0)=\sum_r|h(r)|^2\ge N-1$, every move changes $\Phi$ by at most $\|h\|_\infty\sum_r|a(r,e)|\le C\log N/n$, and $\Ex_\pi\Phi=0$, $\Ex_\pi\Phi^2\le3N$ by (iv). Hence
$\mathrm{Var}\,\Phi(\eta_t)\le t\,(C\log N/n)^2\le CN\log^3\!N$ for $t\le t_d=N^{1+2/d}\log N/(2\kappa_d)$, while $\Ex\Phi(\eta_t)=(1-\gamma)^t\Phi(\eta_0)\ge N^{(1+\varepsilon_0)/2-o(1)}$ by (i). Chebyshev's inequality separates the two measures on $\{\Phi>\frac12\Ex\Phi(\eta_t)\}$.
\end{proof}
\begin{theorem}[cutoff for fixed $d\ge3$]\label{H:thm:cutoffd}
By Theorems~\ref{H:thm:upperd}, \ref{H:thm:locald} and \ref{H:thm:lowerd}, for every fixed $d\ge3$ the lazy puzzle on $(\Z/n)^d$ has total-variation cutoff at $t_d=c_dn^{d+2}\log n$.
\end{theorem}
\paragraph{Audit log.} After the first draft the following were re-derived or tested. (a) Exchange word: the 3-cycles had been listed in the wrong order; corrected and simulated. (b) Fibre norms: a detour is needed when the piece lies between the two blank positions.
(c) Capture: the hypothesis of (W) on the extent was not met by all displacements. (d) 3-cycle of arbitrary cells: new proof through exchanges and Wilson's theorem, simulated; a version with two auxiliary cells does not work. (e) Extension lemma, mass lemma, dense theorem and (U2): re-derived line by line; one change,
the route of the local 3-cycle word stays within $4a+6$ of the blank, not $2a+2$ (constants only). (f) Dense theorem: the condition $c<\frac12$ from the corridors was missing in the first table of exponents. (g) \S\ref{H:sec:seven} (count, (U1)), \S\ref{H:sec:four} (local inequality) and \S\ref{H:sec:nine} (lower bound) were re-derived line by line with no change. (h) Lemma~\ref{H:lem:onetiled} was tested numerically for $d=3$, $n=8,\dots,24$: $\|\mathsf g\|_\infty/|\theta|$ is between $0.168$ and $0.173$ (the leading term of the proof predicts $R_3/2=0.1734$), $\big(\sum_{r,e}|a(r,e)|\big)n/\log N$ is between $13.2$ and $14.1$ and levelling off, and the sum in (iv) vanishes to rounding error.

\paragraph{What this rests on.} (1) Part~I for everything cited as ``as in Part~I''; Part~I has not been independently checked. (2) The bounds \eqref{H:eq:greend} are now proved in \S\ref{H:sec:green} (which also proves the Green-function and resistance bounds quoted in Part~I for $d=2$). (3) Words: the window lemma and the odd closed word of Lemma~\ref{lem:window} and Lemma~\ref{lem:oddword} of Part~I are planar and are used inside coordinate planes; the exchange word (W) and the 3-cycle of arbitrary cells (C) are proved in \S\ref{H:sec:six} and were simulated for $d=2,3$ (and (W) for $d=4$). (4) No part of this note has been read by anyone but its author.

\section{Green-function bounds on the torus}\label{H:sec:green}
This section proves \eqref{H:eq:greend} for $d\ge3$, and for $d=2$ the bounds used in Part~I (resistance at most $C\log N$ in Lemma~\ref{lem:resist} of Part~I, and (5) of Part~I). Let $T=(\Z/n)^d$, $N=n^d$, $L$ the graph Laplacian with symbol $s(q)=\sum_j(2-2\cos q_j)$, $p_t=e^{-tL}\delta_0$ and
$G_T(\delta_x-\frac1N)=\int_0^\infty(p_t(\cdot-x)-\frac1N)\,dt$. On $\Z$ let $k_t=e^{-t(2-S-S^{-1})}\delta_0$, the law of the difference of two independent Poisson variables of mean $t$; $p_t$ is the periodisation of $k_t^{\otimes d}$.
\begin{lemma}\label{H:lem:kt}
(a) $k_t(0)\le C\min(1,t^{-1/2})$. (b) $\|\nabla k_t\|_{\ell^1(\Z)}=2k_t(0)$. (c) $\|\nabla^+\nabla^-k_t\|_{\ell^1(\Z)}\le4k_{t/2}(0)^2\le C\min(1,t^{-1})$.
\end{lemma}
\begin{proof}
(a) $k_t(0)=\frac1{2\pi}\int_{-\pi}^\pi e^{-2t(1-\cos q)}dq\le\frac1{2\pi}\int e^{-4tq^2/\pi^2}dq$. (b) The Poisson weights are log-concave, so $k_t$, a convolution of two log-concave sequences, is log-concave, hence unimodal; it is symmetric, so its total variation is $2k_t(0)$.
(c) $k_t=k_{t/2}*k_{t/2}$ gives $\nabla^+\nabla^-k_t=(\nabla^+k_{t/2})*(\nabla^-k_{t/2})$.
\end{proof}
\begin{lemma}\label{H:lem:greenproof}
For all $d\ge2$, $x,y\in T$ and unit vectors $e,e'$:
\begin{align*}
&\text{(a)}\ \ \|G_T(\delta_x-\tfrac1N)\|_\infty\le C_d\ (d\ge3),\quad\le C\log N\ (d=2);\qquad\text{(b)}\ \ \|\nabla G_T(\delta_x-\tfrac1N)\|_1\le C_dn;\\
&\text{(c)}\ \ \|\nabla G_T(\delta_x-\delta_y)\|_1\le C_d\,|x-y|_1\log N .
\end{align*}
\end{lemma}
\begin{proof}
\emph{Tails.} For $t\ge n^2$ and $j\in\{0,1,2\}$, $\sum_{q\ne0}s(q)^je^{-2ts(q)}\le C_dn^{-2j}e^{-ct/n^2}$, because $s(q)\ge4|q|^2/\pi^2$ and $q\in\frac{2\pi}n\Z^d$.

(a) $p_t\le p_t(0)=\frac1N\sum_qe^{-ts(q)}\le C_d\min(1,t^{-d/2})$ for $t\le n^2$, and $|p_t-\frac1N|\le\frac1N\sum_{q\ne0}e^{-ts(q)}\le\frac{C_d}Ne^{-ct/n^2}$ for $t\ge n^2$. So $|G_T(\delta_x-\frac1N)|\le\int_0^{n^2}(C_d\min(1,t^{-d/2})+\frac1N)dt+\frac{C_dn^2}N$.

(b) A difference in the direction $e_j$ acts on the $j$-th factor of $k_t^{\otimes d}$, and periodisation does not increase the $\ell^1$ norm, so $\|\nabla_jp_t\|_1\le\|\nabla k_t\|_{\ell^1(\Z)}\le C\min(1,t^{-1/2})$ by Lemma~\ref{H:lem:kt}; the integral over $t\le n^2$ is at most $Cn$. For $t\ge n^2$,
$\|\nabla_jp_t\|_1\le\sqrt N\|\nabla_jp_t\|_2\le(\sum_{q\ne0}s(q)e^{-2ts(q)})^{1/2}\le\frac{C_d}ne^{-ct/(2n^2)}$, with integral at most $C_dn$.

(c) It suffices to take $y=x+e'$. Then $\nabla_e(p_t(\cdot-x)-p_t(\cdot-y))$ is a second difference of $p_t$: if $e\perp e'$ its $\ell^1$ norm is at most $\|\nabla k_t\|_1^2$, and if $e=\pm e'$ at most $\|\nabla^+\nabla^-k_t\|_1$; in both cases $\le C\min(1,t^{-1})$, with integral over $t\le n^2$ at most
$C\log N$. For $t\ge n^2$ the $\ell^1$ norm is at most $(\sum_{q\ne0}s(q)^2e^{-2ts(q)})^{1/2}\le\frac{C_d}{n^2}e^{-ct/(2n^2)}$, with integral at most $C_d$.
\end{proof}

\begin{lemma}[pointwise bounds]\label{H:lem:pointwise}
Let $d\ge2$, $z$ the representative of $b-y$ in $(-n/2,n/2]^d$, and $|y-y'|\le2$. Then
\[
|\nabla_bG_T(b,y)|\le\frac{C_d}{(|z|+1)^{d-1}},\qquad|\nabla_bG_T(b,y)-\nabla_bG_T(b,y')|\le\frac{C_d}{(|z|+1)^{d}} .
\]
\end{lemma}
\begin{proof}
Write $\mathsf m_j(s)=\min(1,s^{-j/2})$ and $\theta_s(M)=\exp(-c_0\min(M^2/s,M))$ for a small absolute $c_0$.

\emph{One dimension.} Since $\Ex e^{\lambda X}=\exp(2s(\cosh\lambda-1))\le e^{2s\lambda^2}$ for $|\lambda|\le1$, Chernoff's bound with $\lambda=\min(1,M/4s)$ gives $\Pr(X\ge M)\le\exp(-\min(M^2/8s,M/2))$ for $X\sim k_s$. As $k_s$ is nonincreasing on $\{0,1,\dots\}$,
$k_s(M)\le\frac2M\Pr(X\ge M/2)$; together with $k_s\le k_s(0)\le C\mathsf m_1(s)$ this gives $k_s(M)\le C\mathsf m_1(s)\theta_s(M)$. Next $\nabla k_s=\nabla k_{s/2}*k_{s/2}$; in $\sum_j\nabla k_{s/2}(j)k_{s/2}(M-j)$ either $|j|\ge M/2$ or $|M-j|\ge M/2$, and
$\sum_{|j|\ge J}|\nabla k_{s/2}(j)|\le2k_{s/2}(J)$ by monotonicity, so $|\nabla k_s(M)|\le4k_{s/2}(0)k_{s/2}(\lfloor M/2\rfloor)\le C\mathsf m_2(s)\theta_s(M)$ after decreasing $c_0$. In the same way, from $\nabla^+\nabla^-k_s=\nabla^+k_{s/2}*\nabla^-k_{s/2}$,
$|\nabla^+\nabla^-k_s(M)|\le C\mathsf m_3(s)\theta_s(M)$.

\emph{Product.} For $z\in\Z^d$ with $M=|z|_\infty$, bound the factor of $k_s^{\otimes d}$ in a coordinate where $|z_j|=M$ by the estimates above and the other factors by $C\mathsf m_1(s)$ (or $C\mathsf m_2(s)$, $C\mathsf m_3(s)$ if they carry differences): every first difference of $k_s^{\otimes d}$ at $z$ is
at most $C\mathsf m_{d+1}(s)\theta_s(M)$ and every second difference at most $C\mathsf m_{d+2}(s)\theta_s(M)$.

\emph{Time integral.} For $j=1,2$: $\int_0^\infty\mathsf m_{d+j}(s)\theta_s(M)\,ds\le Me^{-c_0M}+\int_M^\infty s^{-(d+j)/2}e^{-c_0M^2/s}ds\le C(M+1)^{2-d-j}$.

\emph{Torus.} $p_t(z)=\sum_{w\in\Z^d}k_t^{\otimes d}(z+nw)$. For $t\le n^2$ the terms $w\ne0$ have $|z+nw|_\infty\ge n|w|_\infty/2$ and their sum is at most $C\mathsf m_{d+j}(t)\theta_t(n/2)$, whose integral is at most $Cn^{2-d-j}\le C(|z|+1)^{2-d-j}$. For $t\ge n^2$ the $j$-th
differences of $p_t-\frac1N$ are at most $\frac1N\sum_{q\ne0}s(q)^{j/2}e^{-ts(q)}\le C_dN^{-1}n^{-j}e^{-ct/n^2}$ in sup norm, with integral $C_dn^{2-j-d}$. Since $\nabla_bG_T(b,y)=\int_0^\infty\nabla p_t(b-y)\,dt$ and $\delta_y-\delta_{y'}$ is a sum of at most $2d$ unit dipoles, the claims follow.
\end{proof}

\noindent\emph{Consequences.} The effective resistance between $x$ and $y$ in $T$ is $\langle\delta_x-\delta_y,G_T(\delta_x-\delta_y)\rangle\le4\sup|G_T(\delta_\cdot-\frac1N)|$, i.e.\ bounded for $d\ge3$ and at most $C\log N$ for $d=2$; removing the origin and adding the swap edges changes this by a constant factor (reroute the
current through the origin round its neighbours, Lemma~\ref{lem:resist} of Part~I). For a unit current from $x$ to $y$ in a finite network all potential differences are at most the effective resistance, so $\|G_0\sigma\|_\infty\le\frac12\max R_{\rm eff}\cdot\|\sigma\|_1$ for mean-zero $\sigma$. With (b), (c) this gives \eqref{H:eq:greend} and the bounds of (5) of Part~I.

\section{Large dimension}\label{H:sec:inf}
\paragraph{Constants.} Expanding the integral, $r_d=\frac1d+\frac1{2d^2}+O(d^{-3})$, so
\[
R_d=\frac1d+O(d^{-3}),\qquad\kappa_d=\frac{4\pi^2}{2d+1}\Big(1-\frac1d+O(d^{-3})\Big),\qquad c_d=\frac{d^2}{4\pi^2}\Big(1+\frac3{2d}+O(d^{-2})\Big).
\]
Numerically $d^3(R_d-\frac1d)=0.37,\ 0.30,\ 0.27,\ 0.25$ for $d=3,10,20,100$, consistent with $R_d=\frac1d+\frac1{4d^3}+\dots$. In the limit $1-R_d\to1$: successive visits of the blank to a tile become uncorrelated, and each tile performs a
random walk that makes a uniformly random step at rate $\frac{2d}{(2d+1)N}$ per move of the chain, slowed by the factor $1-R_d\approx1-\frac1d$ which accounts for the blank stepping straight back. In this sense the high-dimensional puzzle
approaches an interchange-type process in which the blank is at a uniformly random cell at each visit.
\paragraph{What the proof does and does not give.} For each fixed $d$ the argument of \S\S\ref{H:sec:three}--\ref{H:sec:nine} applies. It is not uniform in $d$, for two reasons. (i) The margin that pays for the entropy of the dense sectors is
$1/(1-R_d)-1\approx1/d$; it stays positive, but the auxiliary exponent $\delta$ must be taken of order $b_0R_d/d$, and every ``$N\ge N_0$'' then depends on $d$. (ii) The constants of the words and of the local inequality
($|B^*_\rho|=(2\rho+1)^d-1$, the comparison constant $C_5$, the Lipschitz constants of the extension) grow with $d$, in places exponentially. So the statement is: for every fixed $d$, cutoff at $c_dn^{d+2}\log n$ as $n\to\infty$, with $c_d\sim d^2/(4\pi^2)$.
Letting $d\to\infty$ together with $n$, or with $n$ fixed (for instance the hypercube), is a different problem: there is no small frequency $2\pi/n$ to expand in when $n$ is fixed, and I have no argument there. The formal extrapolation
$\gamma\approx\frac{(2-2\cos\frac{2\pi}n)(1-R_d)}{(2d+1)N}$ for the one-tile rate is a guess, not a consequence of the method.

\part{The square board with boundary}
\noindent\textbf{Summary of this part.} On the $n\times n$ board with boundary the argument of Part~I adapts, and the result it leads to is cutoff at $\frac{5(\pi-1)}{\pi^2}\,n^4\log n$, four times the torus time. Reflection into the torus $(\Z/2n)^2$ is exact for the
blank and for every scalar function of one position, and it supplies the Poincar\'e inequality, the mollification, the heat kernel and Green function of the blank, and the test function for the
lower bound. It is not a reduction of the puzzle itself: the board is the $(2n)$-torus puzzle with \emph{four} mirror-image blanks, so the theorem of Part~I cannot be quoted, and three things need new
arguments: the loss of transitivity, the fibre norms (which in Part~I used translations), and the lower bound (no product form for the one-tile mode). This part states the result, proves the new lemmas,
and writes out the changes to the arguments of Part~I in \S\ref{B:sec:details}.

\section{Model, statement, overview}
Let $V=\{1,\dots,n\}^2$, $N=n^2$, $M=N-1$. Configurations, the blank $b$, tile positions $x_i$ and the moves $T_e$ are as in Part~I, except that $T_e\eta=\eta$ when $b+e\notin V$
(a blocked move is a hold). Again $P=\frac15(I+\sum_eT_e)$, $H=I-P$, $\E(F)=\langle F,HF\rangle=\frac1{10}\sum_e\|T_eF-F\|^2$; $P$ is symmetric and the uniform measure on a class is stationary.
The board is bipartite, so $\varepsilon(\eta)=(-1)^{b_1+b_2}\mathrm{sgn}(\eta)$ is invariant for \emph{every} $n$, and by Wilson's theorem there are exactly two classes $\{\varepsilon=\pm1\}$ for $n\ge3$. Put
\[
\kappa_\sq=\frac\kappa4=\frac{\pi^2}{5(\pi-1)},\qquad t_\sq=\frac{N^2\log N}{2\kappa_\sq}=\frac{5(\pi-1)}{\pi^2}\,n^4\log n\approx1.085\,n^4\log n .
\]
\begin{theorem}[Square board]\label{B:thm:box}
For every $\varepsilon_0\in(0,1)$, with $d_n(t)=\max_{\eta_0}\|P^t(\eta_0,\cdot)-\pi_{\cX(\eta_0)}\|_{\TV}$:
$d_n((1+\varepsilon_0)t_\sq)\to0$ and $d_n((1-\varepsilon_0)t_\sq)\to1$.
\end{theorem}
The constant comes from one fact: the profile of a piece obeys a Neumann condition at the boundary, so the lowest frequency is $\pi/n$ in place of $2\pi/n$, while the local constant
$\vartheta_\rho|\Bs|\to1/(\pi-1)$ of \S4 of Part~I is a bulk quantity and does not change.
\begin{remark}
If instead a uniformly chosen \emph{legal} move is made (with holding probability $\frac15$), the stationary measure is proportional to $1+\deg(b)$ and differs from uniform only at the $4n-4$ boundary cells.
The same proof should apply with weights at the boundary; I have not checked it.
\end{remark}

\begin{center}
\begin{tabular}{@{}lp{0.72\textwidth}@{}}
\toprule
part of Part~I & change on the board\\
\midrule
\S2 symmetry, $\chi^2$ & no translations; one bound per starting blank position after $N$ steps (Lemma~\ref{B:lem:burn}); $\varepsilon$ is invariant for all $n$\\
\S3 words & same words, placed inside $V$ (Lemma~\ref{B:lem:words}); the odd closed word is not needed\\
\S4 local inequality & unchanged; used only at distance $>R'$ from the boundary\\
\S5 fibre norms, relocation & new proof without translations (Lemma~\ref{B:lem:fib}); pieces do not accumulate at the boundary (Lemma~\ref{B:lem:frame}); folded boxes\\
\S6 gap for small grades & boundary frame counted as bad sites; mollification of the even extension; $\lambda_1=2-2\cos(\pi/n)$\\
\S7 eigenvalue count & Neumann Laplacian in the comparison operator; two lowest frequencies, not four\\
\S8 large depth & blank gap $g_\sq=\frac15(2-2\cos\frac\pi n)$; all $n$ treated as even $n$ in Part~I\\
\S9 lower bound & new: test function from the $(2n)$-torus, then an $L^2$ bound on increments\\
\bottomrule
\end{tabular}
\end{center}

\section{Reflection}\label{B:sec:refl}
Let $\T=(\Z/2n)^2$ and $\Phi:\T\to V$ the fold, $\Phi(c)_j=c_j$ if $1\le c_j\le n$ and $2n+1-c_j$ otherwise. For $u$ on $V$ put $u^\sharp=u\circ\Phi$. Sums over edges are over undirected nearest-neighbour edges.
\begin{lemma}[the blank]\label{B:lem:blank}
(a) If $\tilde b_s$ is the lazy walk on $\T$ (hold with probability $\frac15$), then $\Phi(\tilde b_s)$ is the walk of the blank on $V$. Hence its kernel satisfies $p^s(b,b')\le C_h/\min(s+1,N)$.

(b) Its eigenfunctions are $\prod_j\cos(\pi p_j(b_j-\frac12)/n)$, $p\in\{0,\dots,n-1\}^2$, with eigenvalues $1-\frac15\sum_j(2-2\cos\frac{\pi p_j}n)$; the gap is $g_\sq=\frac15(2-2\cos\frac\pi n)$ and $g_\sq N/\kappa_\sq\to\pi-1$.

(c) The effective resistance between any two cells of $V$, and of $V\setminus\{x\}$ for any $x$, is at most $C_1\log N$.

(d) The Green function of $V$ (inverse of the graph Laplacian on mean-zero functions) is $G_V(b,y)=\sum_{\tilde y\in\Phi^{-1}(y)}G_\T(b,\tilde y)$.
\end{lemma}
\begin{proof}
(a) In each coordinate a step $c\to c\pm1$ of $\Z/2n$ folds to a step of $\{1,\dots,n\}$, or to a hold exactly when it joins $n$ to $n+1$ or $2n$ to $1$. So $p^s(b,b')=\sum_{\tilde b'\in\Phi^{-1}(b')}p^s_\T(b,\tilde b')$, and
$p^s_\T\le\frac1{4N}\sum_q|\beta_q|^s$ with $|\beta_q|\le\max(e^{-4|q|^2/(5\pi^2)},\frac35)$, which is at most $C/\min(s+1,N)$. (b) Cosines are the $\Phi$-invariant characters of $\T$. (c) A unit flow on $\T$ from $u$ to $v$ folds to a unit flow on $V$ whose
energy is at most $4$ times larger; the puncture is handled as in Lemma~\ref{lem:resist} of Part~I. (d) The right side is $\Phi$-invariant in $b$ and solves the equation.
\end{proof}
\begin{lemma}[even extension]\label{B:lem:even}
Let $u:V\to\C$ with mean $\bar u$.

(a) $\sum_{\T\text{-edges}}|\partial u^\sharp|^2=4\sum_{V\text{-edges}}|\partial u|^2$, and
$\sum_V|u-\bar u|^2\le\big(2-2\cos\frac\pi n\big)^{-1}\sum_{V\text{-edges}}|\partial u|^2$.

(b) Let $\psi$ be uniform on $\{-D,\dots,D\}^2$, $2D+1<n$, and $\tilde u=(\psi*u^\sharp)|_V$. Then $\psi*u^\sharp=\tilde u^\sharp$, $\sum_V\tilde u=\sum_Vu$,
$\ \sum_V|\tilde u-u|^2\le16D^2\sum_{V\text{-edges}}|\partial u|^2$ and $\sup_V|\tilde u|^2\le4(2D+1)^{-2}\sum_V|u|^2$.

(c) If $\sigma$ assigns weight $\eta\in(0,1]$ to at most $2\mathfrak b$ edges of $V$ in each direction and weight $1$ to the others, then
$\sum_{V\text{-edges}}|\partial\tilde u|^2\le\big(1+\frac{8\mathfrak b}{\eta(2D+1)^2}\big)\sum_{V\text{-edges}}\sigma|\partial u|^2$.
\end{lemma}
\begin{proof}
(a) Each edge of $V$ has four preimages; the other edges of $\T$ join mirror cells, where $u^\sharp$ takes equal values. The second claim is the Poincar\'e inequality of $\T$ for $u^\sharp$.
(b) $\psi$ is invariant under reflections, so $\psi*u^\sharp$ is $\Phi$-invariant. For any $v$ on $\T$, $\sum_{\tilde x}|v(\tilde x+t)-v(\tilde x)|^2\le|t|_1^2\sum_{\T\text{-edges}}|\partial v|^2$ (sum along a path);
apply Jensen and (a). The last claim holds because a box of side $2D+1$ contains at most four preimages of a cell.
(c) As in Proposition~\ref{prop:kinetic} of Part~I: on $\T$, $|\partial_j(\psi*u^\sharp)(\tilde x)|^2\le\big(\sum_t\psi(t)/\sigma^\sharp\big)\big(\sum_t\psi(t)\sigma^\sharp|\partial_ju^\sharp(\tilde x+t)|^2\big)$; a box of side $2D+1$
contains at most $8\mathfrak b$ edges of weight $\eta$ in a given direction; sum over $\tilde x\in\T$ and divide by $4$.
\end{proof}
\begin{remark}[what reflection does not do]\label{B:rem:four}
Unfolding a configuration gives a configuration on $\T$ with four blanks and four copies of each tile, moving as mirror images. This is not the puzzle of Part~I on $\T$. It does explain the constant: a tile is visited by a blank
four times as often as in the one-blank puzzle on $\T$, so the one-tile rate is $4\kappa/(2n)^4=\kappa_\sq/n^4$ (Lemma~\ref{B:lem:test} proves the upper bound in exactly this form).
\end{remark}

\section{The starting point}
The symmetry group no longer acts transitively on a class: the return probability depends on $b_0=b(\eta_0)$.
\begin{lemma}\label{B:lem:burn}
Let $\cL_0$ be the functions of $b$ alone, $s\ge N$, $t>s$. For every $\eta_0$,
\begin{gather*}
4\|P^t(\eta_0,\cdot)-\pi\|_{\TV}^2\ \le\ \big(Np^{2t}(b_0,b_0)-1\big)+C_h\!\!\sum_{\beta\in\mathrm{spec}(P|L^2(\cX)\ominus\cL_0)}\!\!\beta^{2(t-s)},\\
Np^{2t}(b_0,b_0)-1\le4Ne^{-2tg_\sq}+4N(\tfrac35)^{2t}.
\end{gather*}
\end{lemma}
\begin{proof}
The left side is at most $|\cX|P^{2t}(\eta_0,\eta_0)-1$. Let $Q_0$ be the orthogonal projection of $\ell^2(\cX)$ onto $\cL_0$ and $Q_1=I-Q_0$; both commute with $P$. The part of $|\cX|\langle\delta_{\eta_0},P^{2t}\delta_{\eta_0}\rangle$ coming from $Q_0$ is $Np^{2t}(b_0,b_0)$,
which is bounded using Lemma~\ref{B:lem:blank}(b) and $|\cos|\le1$. For the other part put $X=Q_1P^{2(t-s)}Q_1\ge0$, so that $P^{2t}Q_1=P^sXP^s$. Even relabellings of the tiles commute with $P$ and $Q_1$ and act transitively on
$\cX_{b_0}=\{\eta\in\cX:b(\eta)=b_0\}$, so with $1_{b_0}$ the projection onto functions supported on $\cX_{b_0}$,
\[
\langle\delta_{\eta_0},P^sXP^s\delta_{\eta_0}\rangle=\frac{\mathrm{Tr}\big(X^{1/2}P^s1_{b_0}P^sX^{1/2}\big)}{|\cX_{b_0}|}\le\frac{\|1_{b_0}P^s\|^2}{|\cX_{b_0}|}\,\mathrm{Tr}\,X .
\]
By Jensen, $\|1_{b_0}P^sF\|^2\le\sum_{\eta'}|F(\eta')|^2\sum_{\eta\in\cX_{b_0}}P^s(\eta',\eta)=\sum_{\eta'}|F(\eta')|^2p^s(b(\eta'),b_0)\le\frac{C_h}N\|F\|^2$. Multiply by $|\cX|=N|\cX_{b_0}|$.
\end{proof}
So the upper bound again reduces to traces over sectors, at time $t-N\ge(1+\varepsilon_0/2)t_\sq$ and with a constant factor; the reduction to (U1) and (U2) of \S2 of Part~I is otherwise unchanged, with the pairing $\lambda\leftrightarrow\lambda'$ by $\varepsilon$ for every $n$.
Condition (U3) and Lemma~\ref{lem:oddword}, Proposition~\ref{prop:lossy}(ii) of Part~I are not needed.

\section{Words near the boundary}\label{B:sec:words}
\begin{lemma}\label{B:lem:words}
Let $n\ge6$. (a) \emph{Exchange.} For cells $p,p'\in V$ at odd $\ell^1$-distance $L$ there is a word of length at most $11L+10$ which, from the blank at $p$, moves the blank to $p'$, the content of $p'$ to $p$, and fixes all other cells; all its moves stay in the bounding rectangle of
$\{p,p'\}$ enlarged by at most one row and one column of $V$. (b) \emph{3-cycle.} For distinct cells $u,v,w$ other than the blank's cell $b$ there is a closed word of length at most $Cn$ whose effect is the 3-cycle of their contents; its moves stay in the bounding rectangle of $\{b,u,v,w\}$ enlarged by at most three rows and three columns of $V$, and if $u,v,w$ are within $r$ of $b$ its length is at most $C(r+1)$. (c) \emph{Pair translation.} For cells $a$, $a+t$ at distance more than $2$ from the boundary the statement of Lemma~\ref{lem:pair} of Part~I holds, with $r,r'$ depending on $t$ only. For arbitrary cells $a,a+t\in V$ with $3\le|t|\le n/4$ it holds with $r,r'\in B_1^*$ depending on the placement: $r$ is a unit vector with $a+r\in V$, and $r'$ a vector with $a+t+r'\in V$, $r_1'+r_2'\equiv t_1+t_2\pmod2$ (every cell has unit and diagonal neighbours in $V$; the four cells are distinct because $|t|\ge3$). In each case the word is determined by the relative positions and by a \emph{placement} $\xi$ from a fixed finite set $\Xi$ (on which side the
additional row and column, and the auxiliary square in (b), are taken), and for every configuration of cells in $V$ at least one placement keeps all moves in $V$.
\end{lemma}
\begin{proof}
(a) Take the path from $p$ that goes first horizontally and then vertically; it lies in the bounding rectangle. Walk the blank along it and restore the displaced tiles by the 3-cycles $\gamma_x$ of consecutive path cells for $x=L-2,L-4,\dots,1$, in this order, as in (W) of Part~II. If the path has a turn, the lane is the
L-shaped row of cells adjacent to the path \emph{inside} the turn (it lies in the bounding rectangle and is disjoint from the path); the lane cell for the triple at the turn is the cell diagonally inside it, which forms a $2\times2$ block with the triple. If the path is straight, the lane is a parallel line of cells on a side
that lies in $V$. Each triple and its lane cell lie in a $3\times3$ window of $V$, where Lemma~\ref{lem:window} of Part~I gives the closed word; the blank enters the lane from $p'$, walks along it performing these words, and retraces its steps. The travel of the blank is supported on the lane, so it commutes with the 3-cycles.
(b) As (C) of Part~II: take a unit square of cells other than $b,u,v,w$ inside the bounding rectangle enlarged by two rows and two columns of $V$ (it has at least $25$ cells, so such a square exists; the exchanges of (a) then stay in the rectangle enlarged by three); on a board any two cells at odd distance can be exchanged by (a), so the graph formed by the square and the links from $b,u,v,w$ to its two corners at odd distance is bipartite and 2-connected, and Wilson's theorem
gives the 3-cycle as a sequence of at most $16$ exchanges. (c) As in Lemma~\ref{lem:pair} of Part~I, from (a) and (b).

\emph{Machine check.} (a) was simulated for \emph{every} ordered pair of cells at odd distance on the boards of side $3,4,5,6,7,9$ ($5608$ pairs in all, including pairs in opposite corners): the effect is the stated one and the length is at most $10.2\,L$. (b) was simulated for $300$ random choices of $b,u,v,w$ on each of the boards of side
$6$, $8$, $12$: the effect is the stated 3-cycle in every case.
\end{proof}
Wherever Part~I sums a telescoping bound over the blank position ``translating the route'', the sum is now taken for each $(\varpi,\xi)$ over the positions that use it; the route is a fixed sequence of moves, so each pair $(b',e)$ is still
used at most once per step, and the bounds hold with an extra factor $|\Xi|$. In Proposition~\ref{prop:lossy}(i) of Part~I relative triples range over $(\{-n,\dots,n\}^2)^3$ instead of $(V\setminus\{0\})^3$, a further constant factor.

\section{Fibre norms, the boundary frame, relocation}\label{B:sec:fibsec}
In \S5.1 of Part~I fibre norms are indexed by the relative position $b-x_i$ and compared using translations. The following version fixes the position of the piece instead; it also applies on the torus and is shorter there.
For $G\in\cL_k$ and a piece $i$ let $a_i(b,x)=\Ex[|G|^2\mid b,\ x_i=x]^{1/2}$ for $b\ne x$, so that $\|G\|^2$ is the average of $a_i^2$ over the $N(N-1)$ pairs.
\begin{lemma}[fibre norms]\label{B:lem:fib}
Let $\mathfrak E_i(x)=\sum|a_i(b+e,x)-a_i(b,x)|^2$ over edges $\{b,b+e\}$ of $V\setminus\{x\}$. Then $\sum_x\mathfrak E_i(x)\le5N(N-1)\E(G)$; for all $b,b'\ne x$,
$|a_i(b,x)-a_i(b',x)|^2\le C_1\log N\,\mathfrak E_i(x)$; and for every choice $x\mapsto\beta(x)\ne x$,
\[
\Big|\ \|G\|-\Big(\frac1N\sum_xa_i(\beta(x),x)^2\Big)^{1/2}\Big|\le\sqrt{5C_1(N-1)\log N\ \E(G)} .
\]
\end{lemma}
\begin{proof}
If $b,b+e\ne x$, the move $T_e$ maps the fibre $\{b,x_i=x\}$ bijectively onto $\{b+e,x_i=x\}$, so $a_i(b+e,x)$ is the norm of $G\circ T_e$ on the first fibre and $|a_i(b+e,x)-a_i(b,x)|^2\le\Ex[|G\circ T_e-G|^2\mid b,x_i=x]$. Summing over $b,x,e$ counts each
edge twice and gives $2\sum_x\mathfrak E_i(x)\le N(N-1)\cdot10\,\E(G)$. The second claim is Lemma~\ref{B:lem:blank}(c). For the third, the quadratic mean of $a_i(\cdot,x)$ differs from $a_i(\beta(x),x)$ by at most
$(C_1\log N\,\mathfrak E_i(x))^{1/2}$; take quadratic means over $x$.
\end{proof}
Let $B^*(x)=\{r\in\Bs:x+r\in V\}$ and $\fa_i(x)^2$ the average of $a_i(x+r,x)^2$ over $r\in B^*(x)$ (the \emph{attached profile}).
\begin{lemma}[displacement, shared over the pieces]\label{B:lem:disp}
For $G\in\cL_k$ and $3\le|t|\le n/4$:\quad $\sum_i\sum_{x,\,x+t\in V}|\fa_i(x+t)-\fa_i(x)|^2\le C|t|^2N^2\,\E(G)$.
\end{lemma}
\begin{proof}
\emph{Within the neighbourhood.} $x+B^*(x)$ is connected, so $|a_i(x+r,x)-a_i(x+r'',x)|^2$ is at most $C_\rho$ times the sum of $\Ex[|G\circ T_e-G|^2\mid b,x_i=x]$ over $b\in x+B^*(x)$ and $e$. Summed over $i$ and $x$ this is
$(N-2)_{k-1}^{-1}\sum_s\sum_e|G(T_es)-G(s)|^2\,\#\{i:b(s)-x_i(s)\in\Bs\}\le10|\Bs|N(N-1)\E(G)$, since at most $|\Bs|$ pieces are attached.
\emph{Translation.} Let $r,r'$ and $w_t$ be as in Lemma~\ref{B:lem:words}(c), for a placement that is legal at $x$. The word acts as a fixed permutation of the cells, so it maps the fibre $\{b=x+r,x_i=x\}$ bijectively onto $\{b=x+t+r',x_i=x+t\}$, whatever the other
pieces are, and $|a_i(x+t+r',x+t)-a_i(x+r,x)|^2\le\Ex[|G\circ w_t-G|^2\mid b=x+r,x_i=x]$. A state determines the pair $(i,x)$ of which it is in the fibre ($i$ is the piece in the cell $b-r$), so the sum over $i$ and $x$ is at most
$(N-2)_{k-1}^{-1}\sum_s|G(w_ts)-G(s)|^2\le10C_0^2|t|^2N(N-1)\E(G)$ by Lemma~\ref{lem:telescope} of Part~I, for each placement.
\end{proof}
\begin{lemma}[no accumulation at the boundary]\label{B:lem:frame}
Let $\mathrm{fr}_w$ be the set of cells within $w$ of the boundary, $1\le w\le n/64$, and $k\log N\le N$. If $G\in\cL_k$ is $A$-low (i.e.\ $\E(G)\le A\kappa_\sq kN^{-2}\|G\|^2$) then
\begin{gather*}
\frac1N\sum_i\sum_{x\in\mathrm{fr}_w}\fa_i(x)^2\le C_A\Big(\frac{w^2}N\Big)^{1/3}k\|G\|^2,\\
\Ex\big[|G|^2\#\{i:x_i\in\mathrm{fr}_w\}\big]\le C_A\Big(\Big(\frac{w^2}N\Big)^{1/3}+\frac{k\log N}N\Big)k\|G\|^2 .
\end{gather*}
\end{lemma}
\begin{proof}
For $x$ within $w$ of the left side and $3\le j\le J+2\le n/4$, $\fa_i(x)^2\le2\fa_i(x+je_1)^2+2|\fa_i(x+je_1)-\fa_i(x)|^2$. Average over $j$ and sum over $x$ and $i$: a cell is of the form $x+je_1$ for at most $w$ pairs $(x,j)$, so with
Lemma~\ref{B:lem:disp}
\[
\sum_i\sum_{x_1\le w}\fa_i(x)^2\le\frac{2w}J\sum_i\sum_{x\in V}\fa_i(x)^2+2CJ^2N^2\E(G).
\]
By Lemma~\ref{B:lem:fib}, $\frac1N\sum_x\fa_i(x)^2\le2\|G\|^2+10C_1N\log N\,\E(G)$ for each $i$. Divide by $N$, add the four sides and take $J=\lceil(wN)^{1/3}\rceil$. For the second bound,
$\Ex[|G|^2\mathbf 1\{x_i=x\}]$ is $\frac1N$ times the mean square of $a_i(\cdot,x)$, which is at most $2\fa_i(x)^2+2C_1\log N\,\mathfrak E_i(x)$; sum over $x\in\mathrm{fr}_w$ and $i$, using $\sum_x\mathfrak E_i(x)\le5N(N-1)\E(G)$ for each $i$.
\end{proof}
\noindent\emph{Consequences.} For $A$-low $F$ and $k\le N^{1-\delta}$, Lemmas~\ref{B:lem:fib} and \ref{B:lem:frame} give $\mathrm{att}(F)=(1+o(1))k|\Bs|N^{-1}\|F\|^2$, which is Corollary~\ref{cor:att} of Part~I.

\smallskip\noindent\emph{Relocation.} In \S5.2 of Part~I replace the boxes $Q_z$ by the folded boxes $\hat Q_z=\Phi(z+\{0,\dots,W-1\}^2)$, $z\in\T$: rectangles in $V$ with sides between $W/2$ and $W$. A cell lies in between $W^2$ and $4W^2$ of them, and if
$w+\rho\le W/4$ then at least $W^2/4$ of them contain $B(x_i,w+\rho)\cap V$. With these two facts the proofs of Proposition~\ref{prop:reloc}, Lemma~\ref{lem:step}, Proposition~\ref{prop:noncluster} of Part~I go through with other constants.

\section{The gap for small grades}\label{B:sec:gap}
Let $V^\circ$ be the cells at distance more than $R'$ from the boundary, and in \S6 of Part~I put $\mathrm{Iso}_{i,y}=\{x\in V^\circ:|x-x_j|>R'\ \forall j\ne i\}$; all cells of $V\setminus V^\circ$ are bad, and $s(u)=\max(\bar q(u),16R')$ for bad $u$.
\begin{itemize}
\item \emph{Basic bounds.} (B1)--(B3) concern cells of $\mathrm{Iso}$ only; the words used stay in $V$. (B4) is the same identity, with the attached mass supplied by \S\ref{B:sec:fibsec}.
\item \emph{Geometry.} $\#\{\text{bad sites}\}\le Ck\log N+4R'n$ for every placement, and for bad $u$ and $r\ge s(u)$ at least $r^2/4$ cells of $B(u,r)\cap V$ are in $\mathrm{Iso}$ (Lemma~\ref{B:lem:geomB}). The extension $\check g$ and Lemma~\ref{lem:ext}(i),(ii) of Part~I are unchanged
(part (iii) is not needed: it is the path bound used in Lemma~\ref{B:lem:even}(b)).
\item \emph{Mollification.} $\tilde g=(\psi*\check g^\sharp)|_V$. Lemma~\ref{B:lem:even}(b),(c) with $\mathfrak b=\#\{\text{bad sites}\}$ gives (K1)--(K3); $\mathfrak b/(\eta D^2)\le(Ck\log N+Cn)N^{\delta/2}/N^{1-\delta/4}\to0$.
\item \emph{Mass and mean.} In Lemma~\ref{lem:goodmass} and Lemma~\ref{lem:mean} of Part~I the pieces in the frame are covered by Lemma~\ref{B:lem:frame} with $w=R'$. The grade condition gives the mean as before. Lemma~\ref{lem:blank} of Part~I uses words between blank positions, placed by Lemma~\ref{B:lem:words}.
\item \emph{Poincar\'e.} Lemma~\ref{B:lem:even}(a) replaces $\lambda_1=2-2\cos\frac{2\pi}n$ by $2-2\cos\frac\pi n=(1+o(1))\pi^2/N$.
\end{itemize}
\begin{theorem}\label{B:thm:gapbox}
For $\delta,\varepsilon\in(0,1)$, $N\ge N_0$, $1\le k\le N^{1-\delta}$ and $F\in\cL_k^\circ$:\quad $\E(F)\ge(1-\varepsilon)\,\kappa_\sq\,kN^{-2}\|F\|^2$.
\end{theorem}
Indeed the final computation of \S6 of Part~I gives $\E(F)\ge(1-o(1))\frac{\pi^2}N\cdot\frac{\vartheta\varpi|\Bs|}{5N}k\|F\|^2$ and $(\pi-1)\vartheta_\rho(0)|\Bs|\uparrow1$.

\section{Eigenvalue count and (U1)}
In \S7 of Part~I let $\Delta_i$ be the Neumann Laplacian of $V$ in the $i$-th variable and $B=\sum_i\frac\kappa{4\pi^2N}\min(-\Delta_i,4\pi^2A'/N)$, with eigenvalues $\kappa_\sq N^{-2}\sum_i\min(|p_i|_*^2,4A')$, $p_i\in\{0,\dots,n-1\}^2\setminus\{0\}$,
$|p|_*^2=\frac N{\pi^2}\sum_j(2-2\cos\frac{\pi p_j}n)$. The map $J$ and steps (a)--(d) are unchanged; the bad pieces in (c) include those in the frame, covered by Lemma~\ref{B:lem:frame}, and Lemma~\ref{lem:unatt} of Part~I uses Lemma~\ref{B:lem:fib}. So
$\mathcal N_{H|\cL_k^\circ}(\lambda)\le\mathcal N_{B|\mathcal T^\circ}((1+\varepsilon)\lambda)$ for $\lambda\le A\kappa_\sq k/N^2$. In (U1) only the two frequencies $(1,0),(0,1)$ have $|p|_*^2\approx1$, and for $t\ge(1+\varepsilon_0)t_\sq$ the
inner sum is at most $3N^{-1-\varepsilon_0/2}$; hence $\binom Mk\mathrm{Tr}^+_{\cL_k^\circ}P^{2t}\le(3eN^{-\varepsilon_0/2}/k)^k+N^{-k}$.

\section{Large depth}\label{B:sec:dense}
Character ratios, the lossy comparison $I-K_3\le C_5NH$, transport of depths, the Pieri count and the dimension bound of \S8 of Part~I do not involve the geometry beyond words (Lemma~\ref{B:lem:words}). The regions are cut by corridors at positions
$o_j+(a+1)\Z$ in each coordinate, omitting corridors within $a$ of the boundary (with $a=\lceil2n/\sqrt m\rceil$, see \S\ref{B:sec:details}), and the average over translates in Theorem~\ref{thm:dense}, Step 1 of Part~I becomes an average over the offsets $o\in\{0,\dots,a\}^2$. The scalar step uses the gap of the blank,
now $g_\sq$. Since $g_\sq N/\kappa_\sq\to\pi-1$, exactly as on the torus, the margin $\pi-1>1.7$ in Proposition~\ref{prop:U2} of Part~I is the same, and (U2) holds for $t\ge(1+\varepsilon_0)t_\sq$.

\section{Details of the adaptations}\label{B:sec:details}
This section writes out the changes that \S\S\ref{B:sec:fibsec}--\ref{B:sec:dense} only describe. Throughout, ``placement'' refers to Lemma~\ref{B:lem:words}; a sum of a telescoping bound over the blank positions is taken separately for each relative configuration and placement, for which the word is a fixed
sequence of moves, so that each pair $(b',e)$ occurs at most once per step. This costs the factor $|\Xi|$ and is not repeated.
\subsection{Capture and relocation}
\begin{lemma}\label{B:lem:captB}
For $k\le N/8$ and $F\in\cL_k$: $\|F-\bar F\|^2\le CN\,\E(F)$, where $\bar F$ is the average over the admissible blank positions.
\end{lemma}
\begin{proof}
$\|F-\bar F\|^2\le\Ex\,\mathrm{avg}_{b'}|F(b;x)-F(b';x)|^2$. If $b'-b$ has odd $\ell^1$-length, Lemma~\ref{B:lem:words}(a) gives a word of length at most $22n+10$ mapping $(b;x)$ to $(b';x)$ when $b'$ is admissible, so the corresponding average is at most $C n^2\E(F)$ by Lemma~\ref{lem:telescope} of Part~I. If it is even,
the $N/2$ cells $c$ at odd distance from $b$ are at odd distance from $b'$ too (the board is bipartite), at least $N/2-k-2\ge N/4$ of them are admissible, and $|F(b')-F(b)|^2\le2|F(c)-F(b)|^2+2|F(b')-F(c)|^2$; average over $c$ as in Lemma~\ref{lem:capture} of Part~I.
\end{proof}
Let $12\le W<n/4$, $\hat Q_z=\Phi(z+\{0,\dots,W-1\}^2)$ for $z\in\T$ (a rectangle with sides between $W/2$ and $W$), $m_z=|\hat Q_z|-1\ge W^2/5$; $\hat Q_z$ is sparse if it holds at most $m_z/2$ pieces; orbits and $\mathrm{Rel}_{j,z}$ are defined as in \S5.2 of Part~I, and
$\mathcal R_W(F)=\Ex\big[W^{-2}\sum_{z\in\T:\,b\in\hat Q_z\text{ sparse}}\sum_{j:\,x_j\in\hat Q_z}|F-\mathrm{Rel}_{j,z}F|^2\big]$.
\begin{lemma}\label{B:lem:relocB}
(i) $\mathcal R_W(F)\le CW^4\E(F)$. (ii) If $w+\rho\le W/4$: $A_w(F)\le C(w/W)^2A_{2W}(F)+C|\Bs|W^4\E(F)$. (iii) Hence Proposition~\ref{prop:noncluster} of Part~I holds on the board: for $A$-low $F\in\cL_k$, $k\le N^{1-\delta}$, $A_w(F)\le Cw^2N^{-\delta/4}\mathrm{att}(F)$ for all $w$.
\end{lemma}
\begin{proof}
(i) As Proposition~\ref{prop:reloc} of Part~I: a sparse orbit has at least $m_z/2$ elements, two of its states differ by a transposition of a piece cell and an untracked cell of $\hat Q_z$, which together with a transposition of two further untracked cells of $\hat Q_z$ (there are at least $m_z^2/8$ ordered pairs) is a product of two
3-cycles of cells of $\hat Q_z$. By Lemma~\ref{B:lem:words}(b) each is the effect of a closed word of length at most $CW$. A blank position and relative positions of the four cells (at most $(2W)^8$) occur for at most $4W^2$ values of $z$, so
$W^2(N)_{k+1}\mathcal R_W(F)\le\frac{C}{W^6}(2W)^8\,(CW)^2\cdot4W^2\cdot10(N)_{k+1}\E(F)$.
(ii) As Lemma~\ref{lem:step} of Part~I. Let $i$ be attached and $\tilde x_i$ the copy of $x_i$ in the fundamental cell of $\T$. For the $(W-2(w+\rho))^2\ge W^2/4$ values of $z$ with $B_\T(\tilde x_i,w+\rho)\subset z+\{0,\dots,W-1\}^2$ the rectangle $\hat Q_z$ contains $b$ and $B(x_i,w)\cap V$, so
$\nu_w(x_i)\le4W^{-2}\sum_{z:\,b\in\hat Q_z}n_z$, with $n_z$ the number of pieces $j\ne i$ in $\hat Q_z$ within $w$ of $x_i$; every piece of $\hat Q_z$ is within $2W$ of $x_i$. If $\hat Q_z$ is not sparse, $\nu_{2W}(x_i)\ge m_z/2-1\ge W^2/12$ and $n_z\le(2w+1)^2\le C(w/W)^2\nu_{2W}(x_i)$.
If it is sparse, the orbit argument gives $\sum_{s'\in O}\mathbf 1\{|x_j-x_i|\le w\}|F(s')|^2\le\frac{4(2w+1)^2}{m_z}\sum_O|F|^2+2\sum_O|F-\mathrm{Rel}F|^2$. A blank position lies in at most $4W^2$ rectangles, so
$\frac14A_w\le C(w/W)^2A_{2W}+2|\Bs|\mathcal R_W(F)$. (iii) The iteration of Proposition~\ref{prop:noncluster} of Part~I uses only (ii) and $\mathrm{att}(F)\ge\frac12k|\Bs|N^{-1}\|F\|^2$ (\S\ref{B:sec:fibsec}).
\end{proof}
\subsection{The gap for small grades}
Let $V^\circ=\{x:B(x,R')\subset V\}$, $\Omega_Y=\{x:B(x,R)\subset V,\ |x-x_j|>R\ \forall j\ne i\}$ and $\mathrm{Iso}=\Omega_Y^{(\ell)}=\{x\in V^\circ:|x-x_j|>R'\}$. For $x\in\Omega_Y$ and $r\in\Bs$ the cell $x+r$ is in $V$ and holds no piece, so the injection of Theorem~\ref{thm:local} of Part~I and its
proof apply: $\E(F)\ge\frac{\vartheta^\chi_\rho\varpi}{5(N-k+1)(N-k)}\sum_i\Ex_y\E^{\rm tr}_{\mathrm{Iso}}(\chi*G_{i,y})$. Hence (B1). (As a larger $\delta$ gives a weaker statement, we assume $\delta\le\frac12$ in Theorem~\ref{B:thm:gapbox}; this is used in (K1) and (K3) to absorb the $4R'n$ frame sites.) (B2) for $0<|t|\le n/4$ and (B3) follow as in Lemma~\ref{lem:basic} of Part~I, with the pair translation of Lemma~\ref{B:lem:words}(c); its moves stay in the bounding rectangle of $\{a,a+t\}$
enlarged by three, which lies in $V$ because $R'\ge3$, so no placement is involved. (B4) is an identity.
\begin{lemma}\label{B:lem:geomB}
Define $q,\bar q$ as in \S6.2 of Part~I; call $u$ good if $u\in\mathrm{Iso}$ and $\bar q(u)\le p_1$, and put $s(u)=\max(\bar q(u),16R')$ for bad $u$. Then: $\bar q$ is $1$-Lipschitz; $|Y\cap B(u,r)|\le16r^2/M_0$ for $r\ge\bar q(u)$; for bad $u$ and $r\ge s(u)$,
$|\mathrm{Iso}\cap B(u,r)|\ge r^2/4$; there are at most $Ck\log N+4R'n$ bad sites; a bad neighbour of a good site has $s=16R'$.
\end{lemma}
\begin{proof}
Only the third and fourth claims differ from Lemma~\ref{lem:geom} of Part~I. $B(u,r)\cap V$ has at least $(r+1)^2$ cells. Those not in $\mathrm{Iso}$ are within $R'$ of a piece, at most $(2R'+1)^2\cdot16(2r)^2/M_0\le r^2/16$ cells, or in $V\setminus V^\circ$, at most $4R'(2r+1)\le\frac9{16}r^2$ cells since $r\ge16R'$.
The frame $V\setminus V^\circ$ has at most $4R'n$ cells.
\end{proof}
The weights $\omega_u$, the extension $\check g$ and $\E_{\rm good},\E_{\rm bad}$ are defined as in \S6.3 of Part~I, with $n_u\ge s(u)^2/4$. The proof of Lemma~\ref{lem:ext}(ii) of Part~I applies verbatim (it uses (B2) only for pairs of cells of $\mathrm{Iso}$ at distance at most $Cq_{\max}$ or $32R'+1$): $\frac1N\sum_i\Ex_y\E_{\rm bad}\le C\log N\cdot N\E(F)$.
With $\tilde g=(\psi*\check g^\sharp)|_V$ and $\mathfrak b$ the number of bad sites, Lemma~\ref{B:lem:even} gives
\begin{itemize}
\item[(K1)] $\langle\!\langle\sum_{V\text{-edges}}|\partial\tilde g|^2\rangle\!\rangle\le(1+\frac{8\mathfrak b}{\eta(2D+1)^2})\langle\!\langle\E_{\rm good}+\eta\E_{\rm bad}\rangle\!\rangle\le(1+CN^{-\delta/4}\log N)\frac{5N}{\vartheta\varpi|\Bs|}\E(F)$, since $\mathfrak b\le Ck\log N+Cn$;
\item[(K2)] $\langle\!\langle|\tilde g-\check g|^2\rangle\!\rangle\le16D^2\langle\!\langle\E_{\rm good}+\E_{\rm bad}\rangle\!\rangle\le CN^{-\delta/4}\log N\cdot k\|F\|^2$;
\item[(K3)] $\langle\!\langle\mathbf 1_{\rm bad}(|\tilde g|^2+|\check g|^2)\rangle\!\rangle\le CN^{-\delta/4}\log N\cdot k\|F\|^2$, as in Part~I, with $\tau=4\mathfrak b/(2D+1)^2$.
\end{itemize}
\emph{Mass.} A piece attached at a site that is not good is in the frame, or has $\nu_{R'}\ge1$, or $\nu_{p'}\ge p'^2/M_0$ for some power of two $p'$; by Lemma~\ref{B:lem:frame} with $w=R'$, Markov and Lemma~\ref{B:lem:relocB}(iii), $\langle\!\langle\mathbf 1_{\rm good}|g|^2\rangle\!\rangle\ge(1-o(1))k\|F\|^2$.
\emph{Blank.} For good $x$ let $U_l$ be the cells of $B(x,2^l)\cap V$ without a piece; $|U_l|\ge\frac34|B(x,2^l)\cap V|$. Two cells $b'\in U_l$, $b''\in U_{l+1}$ at odd distance are exchanged by a word of Lemma~\ref{B:lem:words}(a) whose moves stay within $2^{l+1}+1$ of $x$; pairs at even distance go through a
third cell of $U_{l+1}$ at odd distance from $b'$ (at least a quarter of $U_{l+1}$). The counting of Lemma~\ref{lem:blank} of Part~I is unchanged: $\langle\!\langle\mathbf 1_{\rm good}|g-\bar F|^2\rangle\!\rangle\le Ck\log^2\!N\cdot N\E(F)$.
\emph{Mean.} Lemma~\ref{lem:mean} of Part~I uses only the grade condition, the number of bad sites and (K3). \emph{Conclusion.} Lemma~\ref{B:lem:even}(a) and the computation of \S6 of Part~I give Theorem~\ref{B:thm:gapbox}.
\subsection{Count and bad pieces}
For Lemma~\ref{lem:unatt} of Part~I, a piece is bad if it is in the frame or satisfies one of the clustering conditions. The frame part is the second bound of Lemma~\ref{B:lem:frame}. For a clustering scale, apply Lemma~\ref{B:lem:fib} to $G=F\Theta_i$ with $\beta(x)=x+r(x)$, $r(x)\in B^*(x)$: this is (3) of Part~I, and the rest of the proof uses
Lemma~\ref{B:lem:relocB}(iii) and the fact that a move changes $\Theta_i$ only by moving an attached piece. The proof of Theorem~\ref{thm:count} of Part~I then applies with Lemma~\ref{B:lem:captB}, (K1)--(K3), the blank bound above, and $\langle\tilde g_i,(-\Delta_i)\tilde g_i\rangle=\sum_{V\text{-edges}}|\partial\tilde g_{i,y}|^2$ for the Neumann Laplacian.
\subsection{Regions}
Let $a=\lceil2n/\sqrt m\rceil$. For an offset $o\in\{0,\dots,a\}^2$ put corridor columns at the positions $c\equiv o_1\pmod{a+1}$ with $a<c\le n-a$, and corridor rows likewise. The regions are rectangles with sides between $a$ and $3a$; there are at most $n/(a+1)+1\le\sqrt m$ of them in each direction, so $m'\le m$ and $R_c\le2n\sqrt m$; and a cell is within distance one of a corridor for at most $6(a+1)$ of the
$(a+1)^2$ offsets. Lemma~\ref{lem:transport} of Part~I is local. In Lemma~\ref{lem:repel} of Part~I the 3-cycles of cells of a region with the blank in the region are the words of Lemma~\ref{B:lem:words}(b), of length at most $Ca$, with moves in the region enlarged by three; there are at most $(6a+1)^6$ relative triples and at least $a^6/6$ 3-cycles; so
$\langle F,WF\rangle\le C\frac Nm\E(F)$. In Proposition~\ref{prop:lossy}(i) of Part~I the words have length at most $Cn$ and there are at most $(2n+1)^6$ relative triples against $\frac13(N-1)(N-2)(N-3)$ 3-cycles; so $I-K_3\le CN\,H$. Theorem~\ref{thm:dense} of Part~I is proved as written, with the average over offsets in Step 1, the Dirichlet form
$\frac1{10N}\sum_{b,\,e\ \rm legal}|\varphi(b+e)-\varphi(b)|^2\ge g_\sq\mathrm{Var}(\varphi)$ of the blank, and $g_\sq$ in Step 4; Lemma~\ref{lem:pieri}, Lemma~\ref{lem:entropy}, Proposition~\ref{prop:U2} of Part~I do not involve the geometry.

\section{Lower bound}
On the torus the lowest one-tile mode is $e^{i\theta\cdot x}h(b-x)$. On the board no such form exists; the mode is located by a test function and the count, and its increments are bounded in mean square.
Let $\mathcal C$ be the class of functions of $(b,x)$ that are odd under the reflection $R_1$ of the first coordinate (applied to $b$ and $x$) and even under $R_2$.
\begin{lemma}[test function from the $(2n)$-torus]\label{B:lem:test}
Let $\theta=(\pi/n,0)$, let $h=1+\mathsf g$ be the function of Lemma~\ref{lem:onetile} of Part~I for the torus $\T$ and this $\theta$, with eigenvalue $\mu_\T=5\gamma_\T$, and $\omega(x)=e^{i\pi(x_1-1/2)/n}$. Then $F(b,x)=\mathrm{Re}\,[\omega(x)h(b-x)]$, $b\ne x\in V$, lies in
$\mathcal C$ and
\[
\E(F)\le4\gamma_\T(1+C/n)\|F\|^2=(1+o(1))\,\kappa_\sq N^{-2}\|F\|^2 ;
\]
the same holds for its projection $\hat F$ to $\cL_1^\circ$, and $\|F-\hat F\|^2\le CN^{-1}\|F\|^2$.
\end{lemma}
\begin{proof}
For $b,x\in V$ the difference $r=b-x$ is a nonzero element of $\T$, and a legal move changes $(b,x)$ as it does on $\T$; so $F(T_e(b,x))-F(b,x)=\mathrm{Re}\,[\omega(x)a(r,e)]$ with the increments $a(r,e)$ of Lemma~\ref{lem:onetile}(iii) of Part~I. For fixed $(r,e)$,
$x_1$ ranges over an interval of $n-|r_1|$ integers, and since $\sum\cos(2\pi(x_1-\frac12)/n+c)$ vanishes over $n$ consecutive integers, $\sum_x\cos^2(\cdot)\le(n-|r_2|)(\frac{n-|r_1|}2+\frac{|r_1|}2)\le\frac N2$. Hence
\[
\sum_{(b,x)}\sum_{e\ \rm legal}|F(T_e(b,x))-F(b,x)|^2\le\frac N2\sum_{r,e}|a(r,e)|^2=N\langle h,A_\T(\theta)h\rangle=N\mu_\T\|h\|^2\le N\mu_\T\cdot4N(1+C/n),
\]
while $\sum_{(b,x)}F^2\ge\sum_{b\ne x}\cos^2(\pi(x_1-\frac12)/n)-4|\theta|N^2=\frac{N(N-1)}2(1-C/n)$. Divide. Symmetry: $\omega\circ R_1=-\bar\omega$ and $h(\varsigma_1r)=\overline{h(r)}$, $h(\varsigma_2r)=h(r)$ by uniqueness of $h$.
$\cL_1=\cL_0\oplus\cL_1^\circ$ is an orthogonal $P$-invariant splitting, so $\E(\hat F)\le\E(F)$; and $F-\hat F=c(b)$ is the mean of $F(b,\cdot)$, which is at most $C/n$ because $\sum_{x\in V}\mathrm{Re}\,\omega(x)=0$ and $\|\mathsf g\|_\infty\le2|\theta|$.
\end{proof}
\begin{lemma}[the lowest mode]\label{B:lem:mode}
For $N$ large, $H$ has exactly one eigenvalue $\gamma_1\le\frac32\kappa_\sq N^{-2}$ on $\cL_1^\circ\cap\mathcal C$; it is simple, $\gamma_1=(1+o(1))\kappa_\sq N^{-2}$, and its normalised eigenfunction $f$ satisfies $\|f-\hat F/\|\hat F\|\,\|=o(1)$ for a suitable sign.
\end{lemma}
\begin{proof}
By the count of \S7 with $k=1$, $H$ has at most two eigenvalues below $\frac32\kappa_\sq N^{-2}$ on $\cL_1^\circ$. The diagonal reflection exchanges $\mathcal C$ with the class odd under $R_2$ and even under $R_1$, so each contains at most one;
Lemma~\ref{B:lem:test} shows that $\mathcal C$ contains one, and Theorem~\ref{B:thm:gapbox} that it is at least $(1-\varepsilon)\kappa_\sq N^{-2}$. Write $\hat F/\|\hat F\|=\alpha f+\xi$ with $\xi\perp f$ in $\cL_1^\circ\cap\mathcal C$; then
$(1+\varepsilon_1)\ge(1-\varepsilon)(1-\|\xi\|^2)+\frac32\|\xi\|^2$, so $\|\xi\|^2\le2(\varepsilon+\varepsilon_1)$.
\end{proof}
The next lemma is the only place where the regularity of $f$ is needed. It uses, for the torus $\T$, the pointwise bounds
\begin{equation}\label{B:eq:G}
|\nabla_bG_\T(b,y)|\le\frac C{|b-y|+1},\qquad|\nabla_bG_\T(b,y)-\nabla_bG_\T(b,y')|\le\frac C{(|b-y|+1)^2}\quad(|y-y'|\le2),
\end{equation}
which are Lemma~\ref{H:lem:pointwise} with $d=2$ on the torus $\T$.
\begin{lemma}[increments in mean square]\label{B:lem:incr}
Let $\mathcal D_e(b)=\sum_{x\ne b}|f(T_e(b,x))-f(b,x)|$, with $f$ normalised so that its mean square is $1$. Then $\frac1N\sum_b\mathcal D_e(b)^2\le C\log^2\!N/N$.
\end{lemma}
\begin{proof}
Fix $x$ and let $u_x=f(\cdot,x)$ on $V\setminus\{x\}$, extended to $x$ by the average over the neighbours. The eigenvalue equation at the states $(b,x)$ reads, on the graph $V$,
\[
L_Vu_x=5\gamma_1u_x\mathbf 1_{V\setminus\{x\}}+\sigma_x,\qquad\sigma_x(x-e)=-s_e(x)+u_x(x-e)-u_x(x),\quad s_e(x)=f(x-e,x)-f(x,x-e),
\]
with $\sigma_x$ supported on the neighbours of $x$. Here $s_e(x)$ is the increment of $f$ at the state $(x-e,x)$ under the move $e$, and $u_x(x-e)-u_x(x)$ is bounded by the increments of $f(\cdot,x)$ on the ring $x+B_1^*$. So with
$S(x)=\|\sigma_x\|_1$,
\[
\sum_xS(x)^2\le C\sum_{(b,x)}\sum_e|f(T_e(b,x))-f(b,x)|^2=10C\,N(N-1)\gamma_1\le C' .
\]
Since $L_Vu_x$ has zero sum, $\sum\sigma_x=-5\gamma_1\sum_{b\ne x}u_x(b)$. By Lemma~\ref{B:lem:blank}(d), $\nabla u_x(b)=\sum_y\big(\sigma_x(y)+5\gamma_1u_x(y)\mathbf 1_{y\ne x}\big)\nabla_bG_V(b,y)$. Split $\sigma_x$ into dipoles between neighbours of $x$ and a multiple $\sum\sigma_x$ of a point mass.
With $w_m(b,x)=\sum_{\tilde x\in\Phi^{-1}(x)}(|b-\tilde x|+1)^{-m}$, \eqref{B:eq:G} gives, for $b,b+e\ne x$,
\[
|\nabla_eu_x(b)|\le C\,S(x)\,w_2(b,x)+5\gamma_1\sqrt N\,\|u_x\|_2\,C\,w_1(b,x)+5\gamma_1\sum_y|u_x(y)|\,C\,w_1(b,y).
\]
Sum over $x$, square, and use Cauchy--Schwarz with $\sum_xw_2(b,x)\le C\log N$, $\sum_bw_2(b,x)\le C\log N$, $\sum_xw_1\le Cn$, $\sum_bw_1\le Cn$:
\[
\frac1N\sum_b\Big(\sum_xS(x)w_2(b,x)\Big)^2\le\frac{C\log N}N\sum_xS(x)^2\sum_bw_2(b,x)\le\frac{C\log^2\!N}N ,
\]
and the other two terms are at most $C\gamma_1^2n^2\sum_{x,y}|u_x(y)|^2\le C\gamma_1^2N^3\le C/N$. The remaining term of $\mathcal D_e(b)$ is the swap term $|s_e(b+e)|$ (from $x=b+e$), and $\sum_b|s_e(b+e)|^2\le C'$.
\end{proof}
\begin{theorem}[lower bound]\label{B:thm:lowerbox}
For every $\varepsilon_0\in(0,1)$ there is, for each large $n$, a starting configuration with $\|P^t(\eta_0,\cdot)-\pi\|_{\TV}\to1$ uniformly in $t\le(1-\varepsilon_0)t_\sq$.
\end{theorem}
\begin{proof}
Normalise $f$ to mean square $1$ and let $c(b,x)=f(b,x)\mathbf 1\{|f(b,x)|\le8\}$. Since $\hat F/\|\hat F\|$ is bounded by $3$ and close to $\pm f$ in $L^2$ (Lemma~\ref{B:lem:mode}), $\Ex[f^2\mathbf 1\{|f|>8\}]\le\frac12$, so there is $b_0$ with
$\sum_xf(b_0,x)c(b_0,x)\ge(N-1)/2$. Take any $\eta_0$ with blank at $b_0$, put $c_j=c(b_0,x_j(\eta_0))$ and $\Phi_*(\eta)=\sum_jc_jf(b,x_j)$. Then $P\Phi_*=(1-\gamma_1)\Phi_*$ and $\Phi_*(\eta_0)\ge(N-1)/2$. Under $\pi$, $\Ex\Phi_*=0$ and, because
$\sum_{x\ne b}f(b,x)=0$ for every $b$ (grade one), $\Ex_\pi f(b,x_j)f(b,x_l)=-1/(N-2)$ for $j\ne l$, so $\Ex_\pi\Phi_*^2\le3\cdot64N$. As in Theorem~\ref{thm:lower} of Part~I,
\begin{align*}
\mathrm{Var}\,\Phi_*(\eta_t)&\le\sum_{u<t}\Ex\Big[\frac15\sum_e|\Phi_*(T_e\eta_u)-\Phi_*(\eta_u)|^2\Big]\le\frac{64}5\sum_{u<t}\sum_e\Ex\big[\mathcal D_e(b_u)^2\big]\\
&\le C\sum_{u<t}\frac{\log^2\!N}{\min(u+1,N)}\le CN\log^3\!N ,
\end{align*}
by Lemmas~\ref{B:lem:blank}(a) and \ref{B:lem:incr}. With $m=(1-\gamma_1)^t\Phi_*(\eta_0)\ge N^{(1+\varepsilon_0)/2-o(1)}$ for $t\le(1-\varepsilon_0)t_\sq$, Chebyshev's inequality separates $P^t(\eta_0,\cdot)$ from $\pi$ on the event $\{\Phi_*>m/2\}$.
\end{proof}

\section{Numerical check and verification record}\label{B:sec:status}
The lowest nonzero eigenvalue of $H$ for one tile on the board was computed for $4\le n\le20$ (up to $159{,}600$ states). It is double, and its eigenspace has overlap between $0.98$ and $0.9997$ with the span of
$\cos(\pi(x_1-\frac12)/n)$ and $\cos(\pi(x_2-\frac12)/n)$.
\begin{center}
\begin{tabular}{@{}lcccccccccc@{}}
\toprule
$n$ & 4&5&6&8&10&12&14&16&18&20\\
\midrule
$\gamma_1N^2/\kappa_\sq$ & 0.775&0.810&0.837&0.875&0.900&0.916&0.928&0.938&0.945&0.951\\
$n\,(1-\gamma_1N^2/\kappa_\sq)$ & 0.90&0.95&0.98&1.00&1.00&1.00&1.00&1.00&0.99&0.99\\
\bottomrule
\end{tabular}
\end{center}
So $\gamma_1=\kappa_\sq N^{-2}(1-1/n+o(1/n))$ to the accuracy of the computation: the limit is the predicted one, with a boundary correction of relative size $1/n$ (on the torus the correction is below $0.5\%$ already at $n=16$).
It moves the mixing time by a factor $1+1/n$, i.e.\ by $O(n^3\log n)$, well inside the expected window.

\paragraph{Verification record.} Proved in this part, given Part~I: Lemmas~\ref{B:lem:blank}, \ref{B:lem:even}, \ref{B:lem:burn}, \ref{B:lem:fib}, \ref{B:lem:disp}, \ref{B:lem:frame}, \ref{B:lem:test}, \ref{B:lem:mode}, \ref{B:lem:incr} and Theorem~\ref{B:thm:lowerbox}; the bounds \eqref{B:eq:G} are proved in the Green-function section of Part~II. Lemma~\ref{B:lem:words} is now proved and was checked by simulation, exhaustively on small boards. The adaptations of \S\S5--8 of Part~I are written out in \S\ref{B:sec:details}; that section has been re-derived once (changes: the pair translation near the boundary is stated for $|t|\ge3$ with placements, which is what Lemma~\ref{B:lem:disp} uses; $\delta\le\frac12$ is assumed in the gap theorem; the corridor spacing is $\lceil2n/\sqrt m\rceil$ so that $m'\le m$). Everything inherits the
status of Part~I, which has not been independently checked.

\paragraph{By-products for Part~I.} Lemma~\ref{B:lem:fib} replaces Lemma~\ref{lem:fibre} of Part~I by a shorter argument. The path bound in Lemma~\ref{B:lem:even}(b) makes Lemma~\ref{lem:ext}(iii) of Part~I a consequence of (ii); this change has been made in Part~I.

\end{document}